\pdfoutput=1
\documentclass[a4paper, reqno, 12pt]{amsart}
\usepackage[margin=0.8in]{geometry}
\usepackage[utf8]{inputenc}
\usepackage[T1]{fontenc}
\usepackage{lmodern, csquotes, graphicx}
\usepackage{amssymb, physics, bm}
\usepackage{hyperref}
\usepackage[bbsets]{jkmath}
\usepackage[toc,page]{appendix}
\usepackage{comment}
\usepackage{enumitem} 
\usepackage[makeroom]{cancel}
\usepackage[backend=bibtex,style=alphabetic,giveninits=true,url=false,doi=false,isbn=false]{biblatex}
\usepackage{dynkin-diagrams}
\numberwithin{equation}{section}

\newcommand{\Addresses}{{
		\bigskip
        \footnotesize
        \textsc{School of Mathematics, Statistics and Physics, Newcastle University, Newcastle upon
Tyne NE1 7RU, United Kingdom
}\par\nopagebreak
		\textit{E-mail address}: \texttt{stefan.kolb@newcastle.ac.uk}\\	
		\textsc{Max-Planck-Institut für Mathematik,
Vivatsgasse 7,
53111 Bonn,
Germany}\par\nopagebreak
		\textit{E-mail address}: \texttt{meereboer@mpim-bonn.mpg.de}
        \par\nopagebreak	
}}

\usepackage{tikz}
\usepackage{tikz-cd}
\usepackage{mathrsfs}
\usetikzlibrary{cd}
\usepackage{float}

\newtheorem{theorem}{Theorem}[section]
\newtheorem{definition}[theorem]{Definition}
\newtheorem{lemma}[theorem]{Lemma}
\newtheorem{proposition}[theorem]{Proposition}
\newtheorem{conjecture}[theorem]{Conjecture}
\newtheorem{corollary}[theorem]{Corollary}
\newtheorem{assumption}[theorem]{Assumption}
\newtheorem{example}[theorem]{Example}

\newtheorem{remark}[theorem]{Remark}

\newtheorem{introthm}{Theorem}

\newtheorem{introprop}[introthm]{Proposition}

\newtheorem{introconj}[introthm]{Conjecture}

\newcommand{\ba}{\mathbf{a}}
\newcommand{\bc}{\mathbf{c}}
\newcommand{\be}{\mathbf{e}}
\newcommand{\bs}{\mathbf{s}}
\newcommand{\bd}{\mathbf{d}}
\newcommand{\bT}{\mathbf{T}}
\newcommand{\bt}{\mathbf{t}}
\newcommand{\bq}{\mathbf{q}}
\newcommand{\bB}{\mathbf{B}}
\newcommand{\cB}{\mathcal{B}}
\newcommand{\cC}{\mathcal{C}}
\newcommand{\cH}{\mathcal{H}}
\newcommand{\cI}{\mathcal{I}}
\newcommand{\cL}{\mathcal{L}}
\newcommand{\cS}{\mathcal{S}}
\newcommand{\cW}{\mathcal{W}}
\newcommand{\cX}{\mathcal{X}}
\newcommand{\cY}{\mathcal{Y}}
\newcommand{\ot}{\otimes}
\newcommand{\kow}{\varDelta}
\newcommand{\scrU}{\mathscr{U}}
\newcommand{\tw}{\mathrm{tw}}
\newcommand{\vep}{\varepsilon}
\newcommand{\cO}{\mathcal{O}}

\DeclareMathOperator{\id}{id}

\DeclareMathOperator{\Ad}{Ad}
\DeclareMathOperator{\End}{End}
\DeclareMathOperator{\Hom}{Hom}

\newcommand{\uq}{\mathbf {U}}
\newcommand{\A}{\mathbf {A}}
\newcommand{\Fi}{\mathbf{F}}
\newcommand{\K}{\mathbf{K}}
\newcommand{\J}{\mathbf {J}}

\newcommand{\cBs}{\cB_{\bc,\bs}}
\newcommand{\hght}{\mathrm{ht}}
\newcommand{\uqdt}{\cB_{\bd,\bt}}

\newcommand{\hw}{\mathrm{HW}_\bullet}
\newcommand{\Int}{\mathrm{Int}}
\newcommand{\vect}{\mathcal{V}}

\newcommand{\gfrak}{\mathfrak{g}}
\newcommand{\hfrak}{\mathfrak{h}}
\newcommand{\kfrak}{\mathfrak{k}}
\newcommand{\mfrak}{\mathfrak{m}}
\newcommand{\tfrak}{\mathfrak{t}}


\author{Stefan Kolb and Stein Meereboer}

\title{Integrability, Branching and Specialization for Quantum Symmetric Pairs                                                                                     }
\begin{document}
	\maketitle
    \begin{abstract}
For quantum symmetric pairs $(\uq,\cB)$ corresponding to symmetric pairs of Lie algebras $(\gfrak,\kfrak)$ with semisimple $\gfrak$, we develop a theory of specialization for integrable $\cB$-modules. Under suitable assumptions, we show that specialization provides an isomorphism between the Grothendieck group of the category of integrable $\cB$-modules and the Grothendieck group of the category of $\kfrak$-submodules of integrable $\gfrak$-modules. The proof of this result has several ingredients that are of interest in their own right. As a main tool, we prove quantum group analogs of a branching law due to Kostant and of an asymptotic stability result due to Sato. Our arguments also reprove the classical statements and extend Kostant's and Sato's results from semisimple complex Lie algebras $\gfrak$ to split Lie algebras over an arbitrary field of characteristic zero and also to the Kac-Moody setting. Moreover, we show that for integrable $\cB$-modules the corresponding weight grading is uniquely determined. This implies that the category of integrable $\cB$-modules is equivalent to the category of $\cB$-submodules of integrable $\uq$-modules. Finally, we discuss absolute simplicity of simple integrable $\cB$-modules and the corresponding $\kfrak$-modules over fields which are not algebraically closed. We show that the involutive automorphism of $\gfrak$ with fixed Lie subalgebra $\kfrak$ can be chosen in such a way that all simple $\kfrak$-submodules of $\gfrak$-modules are absolutely simple. The corresponding absolute simplicity of simple integrable $\cB$-modules is verified for some Satake types, but remains conjectural in general.     
    \end{abstract}

    \section{Introduction}
\subsection{Background}
Let $\gfrak$ be a complex semisimple Lie algebra with Cartan matrix $A=(a_{ij})_{i,j\in I}$ for some index set $I$. Involutive automorphisms $\theta:\gfrak\rightarrow \gfrak$ are classified up to conjugation in terms of Satake diagrams $(I_\bullet, \tau)$ consisting of a subset $I_\bullet\subset I$ and a diagram automorphism $\tau:I\rightarrow I$ satisfying certain compatibility conditions; see \cite{Araki}. Hence, to each Satake diagram $(I_\bullet,\tau)$ we associate a symmetric pair of Lie algebras $(\gfrak, \kfrak)$ where $\kfrak=\{x\in \gfrak: \theta(x)=x\}$.

A quantum symmetric pair $(\uq,\cB_{\bc,\bs})$ consists of a Drinfeld-Jimbo quantized enveloping algebra $\uq$ associated to a Cartan matrix $A=(a_{ij})_{i,j\in I}$ and a coideal subalgebra $\cB_{\bc,\bs}\subset \uq$ associated to a Satake diagram $(I_\bullet,\tau)$ for $A$. Let $\uq$ be defined over a field $\Fi$. The subalgebra $\cB_{\bc,\bs}$ depends on two families of parameters $\bc=(c_i)_{i\in I_\circ}\in (\Fi^\times)^{I_\circ}$ and $\bs=(s_i)_{i\in I_\circ}\in \Fi^{I_\circ}$ where $I_\circ=I\setminus I_\bullet$. The coideal subalgebra $\cB_{\bc,\bs}$ is a quantization of the universal enveloping algebra $U(\kfrak)$. We refer to $\cBs\subset \uq$ as a quantum symmetric pair coideal subalgebra, or QSP-subalgebra for short. A comprehensive construction of quantum symmetric pairs for all Satake diagrams was first established by Letzter in \cite{Le99}.

Over the past fifteen years, the theory of quantum symmetric pairs has seen rapid progress, providing analogs of many important constructions for quantum groups. Finite-dimensional representations of QSP-subalgebras have been classified for several families of quantum symmetric pairs; see, for instance, \cite{a-IorgovKlimyk05}, \cite{Mol06}, \cite{Ald17}, \cite{Wenzl20}, \cite{Wat20}, \cite{Wat21}, \cite{Kol25}, \cite{Str26}, \cite{Wang2026}, \cite{HW26}. However, there is still no general classification of finite-dimensional $\cB_{\bc,\bs}$-modules. This is surprising since $\kfrak$ is a reductive Lie algebra.
\subsubsection{Specializable $\cB_{\bc,\bs}$-modules}\label{sec:Letzter-specializable}
An early attempt to address this problem was made by Letzter. In \cite{Let00} she defined a class of \textit{specializable modules} over $\cB=\cB_{\bc,\bs}$ for a specific choice of parameters $\bc,\bs$. As the name suggests, specializable modules allow for a classical limit as $q\rightarrow 1$. In \cite[Section 7]{Let00}, Letzter makes the following remarkable statements about specializable $\cB$-modules:
\begin{enumerate}
  \item \cite[Theorem 7.6]{Let00} Let $N$ be a finite-dimensional simple specializable $\cB$-module. Then $N$ specializes to a finite dimensional simple $U(\kfrak)$-module of the same dimension.
  \item  \cite[Corollary 7.10]{Let00} If $\kfrak$ is semisimple then there exists a one-to-one correspondence between finite-dimensional specializable simple $\cB$-modules and finite-dimensional simple $\kfrak$-modules. 
\end{enumerate}
Letzter's theory of specializable modules has not been widely recognized. In part, this may be due to the technical nature of \cite[Sections 6 \& 7]{Let00}. However, we also see a conceptual issue, which is illustrated by the following example.
\begin{example}\label{eg:Let00}
  Let $A$ be the smallest subring of the algebraic closure of $\C(q)$ containing $q$ such that every element in $A$ which is not contained in the ideal generated by $(q-1)$ has a square root and is
invertible. The field of definition in \cite{Let00} is the quotient field $K$ of $A$ which is not algebraically closed. Consider the split QSP-subalgebra $\cB=K[B]$ of rank one inside $U_q(\mathfrak{sl}_2)$. Consider the $\cB$-module $N=K[B]/(B^2-(1-q))$ which is two-dimensional over $K$. We note that $N$ is a simple $\cB$-module as $K$ does not contain a square root of $1-q$. Moreover $\mathrm{span}_A\{1,B\}$ is stable under multiplication by $A[B]$, and hence $N$ is specializable in the sense of \cite[Section 7]{Let00}. However, the specialization of $N$ is
\begin{align*}
  \overline{N}=  \mathrm{span}_A\{1,B\}\ot_A \C\cong \C[B]/B^2
\end{align*}
which is not a simple module over $\C[B]\cong U(\kfrak)$. This contradicts the statement of \cite[Theorem 7.6]{Let00}.
\end{example}
 One issue in Example \ref{eg:Let00} is that the $\cB$-module $N$ is not absolutely simple, that is, $N$ has $\cB$-module automorphisms which are not multiples of the identity. For this reason, \cite[Corollary 6.3]{Let00} cannot be deduced from \cite[Theorem 6.2]{Let00} by replacing dimensions of intertwiner spaces by multiplicities. Another issue in Example \ref{eg:Let00} lies in the fact that over a field extension the operator $B$ diagonalizes with two distinct eigenvalues; however, in the classical limit both eigenvalues go to zero. Hence, distinct simple modules can have the same specialization and the specialization depends on the field.  Nevertheless, it is desirable to describe a class of $\cB_{\bc,\bs}$-modules which have a well-defined classical limit. Moreover, one would like any module in this class to be uniquely determined by its specialization.
\subsubsection{Integrable $\cB_{\bc,\bs}$-modules}\label{sec:intro-integrable}
A natural approach to overcome the issue illustrated in Example \ref{eg:Let00} is to replace Letzter's family of specializable $\cB_{\bc,\bs}$-modules by the family of integrable $\cB_{\bc,\bs}$-modules recently introduced by Watanabe \cite{Wat25}. Watanabe's notion of integrability has two essential ingredients. Firstly, integrable $\cB_{\bc,\bs}$-modules are $X_\imath$-weight modules where $X_\imath=X/\breve{X}$ is the quotient of the weight lattice $X$ by the lattice of spherical weights; see Section \ref{sec:spherical} and Definition \ref{def:weightmod} for details. 
Secondly, integrable $\cB_{\bc,\bs}$-modules are locally quotients of certain integrable $\uq$-modules, considered as $\cB_{\bc,\bs}$-modules; see \cite[Definition 3.3.4]{Wat25}. For a suitable choice of parameters, it was shown in \cite{Let00} and \cite{Bao18} that QSP-subalgebras are invariant under an involutive algebra anti-automorphism $\varrho$ of $\uq$. This implies that any integrable $\uq$-module is semisimple as a $\cB_{\bc,\bs}$-module; see \cite[Theorem 3.3]{Let00}, \cite[Section 5.1]{Wat25}. By Watanabe's definition of integrability, this in turn implies that any integrable $\cB_{\bc,\bs}$-module is semisimple and isomorphic to a $\cB_{\bc,\bs}$-submodule of an integrable $\uq$-module. This means that the question of specialization for integrable $\cB_{\bc,\bs}$-modules can be addressed by comparing branching rules in the classical and quantum case.

Somewhat hidden in his paper, Watanabe gives a second, equivalent description of integrability for $\cB_{\bc,\bs}$-modules. To formulate this description, recall that the QSP-subalgebra $\cB_{\bc,\bs}$ is generated by a Hopf subalgebra $\cH_{\bullet,\tau}$ and additional generators $B_i$ for $i\in I_\circ$. Watanabe shows in \cite[Corollary 4.2.7, Proposition 4.2.8]{Wat25} that an $X_\imath$-weight module $V$ is integrable if and only if for every weight vector $v\in V_\gamma$ with $\gamma\in X_\imath$ the following two conditions hold:
\begin{enumerate}
    \item For all $j\in I_\bullet$ there exist $a_j,b_j\in \N$ such that $E_j^{a_j}v=0=F_j^{b_j}$.
    \item For all $i\in I_\circ$ there exists $\lambda\in X$ with $\overline{\lambda}=\gamma$ and $\langle h_i,\lambda\rangle\ge 0$ such that $q_{\lambda,i}(B_i)v=0$.
\end{enumerate}
Here, $\overline{\lambda}$ denotes the class of $\lambda\in X$ in $X_\imath=X/\breve{X}$, and $h_i$ is the coroot corresponding to the simple root $\alpha_i$ for $i\in I$; moreover, $q_{\lambda,i}(B_i)$ is a polynomial in  $B_i$ which we refer to as \textit{modified power}. To define it, set $I_1=\{i\in I_\circ\,:\,\tau(i)=i, \langle h_j,\alpha_i\rangle=0 \mbox{ for all $j\in I_\bullet$}\}$. For $i\in I_\circ$ and $\lambda\in X$ with $\langle h_i,\lambda\rangle=0$, the modified power $q_{\lambda,i}(B_i)$ is defined by
\begin{align}\label{eq:qlambdaiBi-def}
	q_{\lambda,i}(B_i)=\begin{cases}
	B_i^{\langle h_i,\lambda\rangle+1}&\text{if }i\in I_\circ\setminus I_1,\\
    (B_i-[\langle h_i,\lambda\rangle]_i)(B_i-[\langle h_i,\lambda\rangle-2]_i)\dots (B_i+[\langle h_i,\lambda\rangle]_i)&\text{if }i\in I_1.\\
	\end{cases} 
	\end{align}
Here we assume for simplicity that $s_i=0$ and $c_i=q_i^{-1}$ for all $i\in I_1$, see Definition \ref{def-modifiedpowers} for the general case, and $[l]_i$ denotes a $q_i$-integer for $l\in \N_0$, see Equation \eqref{eq:projection-def}. Up to division by a $q$-factorial, the polynomials \eqref{eq:qlambdaiBi-def} appeared in Bao and Wang's theory of $\imath$canonical bases for quantum symmetric pairs \cite[Conjecture 4.1.3]{a-BW18a} and were later referred to as $\imath$divided powers, see e.g.~\cite[Section 3.1]{a-CLW21}. We choose the name \textit{modified powers} as we do not divide by the $q$-factorial.

For a suitable choice of parameters $c_i,s_i\in \Q(q)$, the generators $B_i$ for $i\in I_1$ act diagonally on integrable $\uq$-modules with eigenvalues in $\Q(q)$. Indeed, M\"uller and Schneider showed in \cite{Mul99} that the polynomial $q_{\lambda,i}(B_i)$ is the minimal polynomial of the action of $B_i$ on a $(\langle h_i,\lambda\rangle +1)$-dimensional $U_{q_i}(\mathfrak{sl}_2)$-module. Hence, the assumption of integrability will preclude $\cB_{\bc,\bs}$-modules such as the module $N$ discussed in Example \ref{eg:Let00}.

Various questions arise naturally in the context of specialization of integrable $\cB_{\bc,\bs}$-modules. In particular, we will need to define a notion of specialization which is independent of an embedding into an integrable $\uq$-module. To this end, it is natural to ask if the $X_\imath$-weight grading of integrable $\cB_{\bc,\bs}$-modules is uniquely determined by the $\cB_{\bc,\bs}$-module structure.

\subsubsection{Kostant's branching law for symmetric pairs} In the classical case, Kostant formulated a branching law for symmetric pairs of Lie algebras $(\gfrak,\kfrak)$, see \cite{Kos04}. Kostant's results can be seen as a vast generalization of the Cartan-Helgason theorem. One of the interesting features of Kostant's branching law is that it implies that branching coefficients for fixed simple $\kfrak$-modules increase along the positive cone of spherical weights \cite[Theorem 3.4]{Kos04}. In a similar vein, \cite{Sat93} Sato has shown prior to Kostant that branching coefficients for fixed simple $\kfrak$-modules are bounded along the positive cone of spherical weights. We refer to this boundedness of branching coefficients as \emph{asymptotic stability}, see also \cite[Section 1]{Sat93}.
In the following, we briefly recall Kostant's branching law and highlight the feature of asymptotic stability. While Kostant's discussion in \cite{Kos04} involves some reference to real Lie groups and Sato \cite{Sat93} works in a setting of algebraic groups, we formulate the relevant results solely in terms of the complex Lie algebra $\gfrak$ and the underlying Satake diagram $(I_\bullet, \tau)$.

Let $e_i, f_i,h_i$ for $i\in I$ denote the Chevalley generators for $\gfrak$ and let $\gfrak=\mathfrak{n}^+\oplus \hfrak\oplus \mathfrak{n}^-$ be the corresponding triangular decomposition. By conjugation, the maximally split involutive automorphism $\theta:\gfrak\rightarrow \gfrak$ corresponding to $(I_\bullet, \tau)$ can be chosen to leave $\hfrak$ invariant and satisfy
\begin{align*}
  \theta(x_i)&=x_i, \qquad \mbox{if } x_i\in\{e_i,f_i,h_i\} \mbox{ for some $i\in I_\bullet$,}\\
  \theta(e_i)&\in \mathfrak{n}^- \,\,\qquad \mbox{if } i\in I_\circ=I\setminus I_\bullet.
\end{align*}
Moreover, we may assume that $\theta(e_i)=f_i$ if $i\in I_1$. Let $\gfrak_\bullet\subset \gfrak$ be the Lie subalgebra generated by $\{e_i,f_i,h_i\,:\,i\in I_\bullet\}$ and set $\hfrak^\theta=\hfrak\cap \kfrak$ and $\mfrak=\gfrak_\bullet + \hfrak^\theta$. The Lie algebra $\kfrak$ is generated by $\mfrak$ and the elements
\begin{align*}
  b_i:=f_i+\theta(f_i) \qquad \mbox{for $i\in I_\circ$.}
\end{align*}
Let $X^+\subset X$ denote the set of dominant integral weights. For any $\lambda\in X^+$ let $L(\lambda)^1$ denote the irreducible $\gfrak$-module with highest weight $\lambda$ and let $v_\lambda\in L(\lambda)^1$ be a highest weight vector. For any $\lambda\in X^+$, $i\in I_\circ$, Kostant \cite[Section 1.10]{Kos04} considers the polynomial
\begin{align*}
    \overline{q_{\lambda,i}}(t)=\begin{cases} 
                                  t^{\langle h_i,\lambda\rangle +1} & \mbox{if } i\in I_\circ\setminus I_1,\\
                                  (t-\langle h_i,\lambda\rangle)(t-\langle h_i,\lambda\rangle)+2)\dots (t+\langle h_i,\lambda\rangle) & \mbox{if } i\in I_1.
                                \end{cases}
\end{align*}
Note that $\overline{q_{\lambda,i}}(b_i)$ is the classical limit of the polynomial $q_{\lambda,i}(B_i)$ defined by \eqref{eq:qlambdaiBi-def}. For any $i\in I$ let $\gfrak_i\subset \gfrak$ be the Lie subalgebra generated by $e_i,f_i,h_i$. Then $\overline{q_{\lambda,i}}(t)$ is the minimal polynomial of $b_i$ acting on the irreducible $\gfrak_i$-module $U(\gfrak_i)v_\lambda$. This observation allows Kostant to give a presentation of the $\kfrak$-module $L(\lambda)^1|_\kfrak$, see \cite[Theorem 1.24]{Kos04}.

Let $V$ denote a simple $\kfrak$-module. For any $\lambda\in X$ let $V|_{\lambda|_{\hfrak^\theta}}$ denote the $\lambda|_{\hfrak^\theta}$-weight space of $V$. To state the desired branching law, we use the notation 
\begin{align}\label{eq:HWbullet-classical}
(V_{\lambda|_{\hfrak^\theta}})^{\mfrak^+}=\{v\in V|_{\lambda|_{\hfrak^\theta}}\,: e_i v=0 \text{ for all } i\in I_\bullet\}
\end{align}
for the space of $\mfrak$-highest weight vectors in $V$ of weight $\lambda|_{\hfrak^\theta}$. Kostant's branching law \cite[Theorems 0.5, 2.3]{Kos04} states that the multiplicity of the $\kfrak$-module $V$ in $L(\lambda)^1$ is given by
\begin{align}\label{eq:kosbranch}
[L(\lambda)^1|_{\kfrak}:V]
=\dim_\C \{v\in (V_{\lambda|_{\hfrak^\theta}})^{\mfrak^+}: \overline{q_{\lambda,i}}(b_i)v=0\text{ for all }i\in I_\circ\}.
\end{align}
For the trivial $\kfrak$-module $\C_{\mathrm{triv}}$ Equation \eqref{eq:kosbranch} implies that \begin{align*}
    [L(\lambda)|_{\kfrak}:\C_{\mathrm{triv}}] \leq 1\qquad \text{for all }\lambda\in X^+.
\end{align*}
Moreover, $[L(\lambda)|_\kfrak: \C_{\mathrm{triv}}]=1$ if and only if $\lambda\in \breve{X}^+:=\breve{X}\cap X^+$ is a spherical dominant integral weight, which is the Cartan-Helgason theorem \cite[Theorem 8.49, p.717]{Knap02}. 
Spherical weights satisfy $\langle h_i,\lambda\rangle \in 2 \N_0$ for all $i\in I_1$. Hence, $\overline{q_{\lambda,i}}(t)$ divides $\overline{q_{\lambda+\mu,i}}(t)$ for all $\lambda\in X^+, \mu\in \breve{X}^+$ and
Equation \eqref{eq:kosbranch} implies
\begin{align}\label{eq:cone}
 [L(\lambda)|_{\kfrak}:V]\leq [L(\lambda+\mu)|_{\kfrak}:V]\qquad \text{for all }\lambda\in X^+,\mu\in \breve{X}^+,  
\end{align}
see \cite[Theorem 3.4]{Kos04}. Moreover, as $\mu|_{\hfrak^\theta}=0$ for all $\mu\in \breve{X}^+$, Equation \eqref{eq:kosbranch} implies that
\begin{align}\label{eq:upper-bound}
    [L(\lambda+\mu)|_{\kfrak}:V]\le \dim_\C((V_\lambda|_{\hfrak^\theta})^{\mfrak^+}) \qquad \mbox{for all $\mu\in \breve{X}^+$, $\lambda\in X^+$.}
\end{align}
Sato showed in \cite{Sat93} that for fixed $\lambda\in X^+$ the upper bound on the right hand side of Equation \eqref{eq:upper-bound} is attained for a suitable $\mu\in \breve{X}^+$. 
 
\subsection{Goal}\label{sec:goal}
We aim to develop a theory of specialization for integrable $\cB_{\bc,\bs}$-modules. For simplicity, we suppress the parameters $\bc, \bs$ and write $\cB=\cB_{\bc,\bs}$. Our overarching goal is to establish a rigorous version of statements (i) and (ii) in Section \ref{sec:Letzter-specializable} in the setting of integrable $\cB$-modules. 

As a main tool, we develop an analog of Kostant's branching law and Sato's asymptotic stability for quantum symmetric pairs. We develop this part of the theory in a general Kac-Moody setting where branching multiplicities are replaced by dimensions of spaces of intertwiners $\Hom_{\cB,X_\imath}(L(\lambda),V)$, respecting the $X_\imath$-weight grading; here $L(\lambda)$ denotes the integrable highest weight $\uq$-module of highest weight $\lambda\in X^+$.

We revisit Watanabe's theory of integrability for quantum symmetric pairs from scratch. In the finite case, for suitable parameters $\bc$ and $\bs$, we show in particular that the $X_\imath$-weight grading of an integrable $\cB$-module is uniquely determined by the module structure. This allows us to show that in this case the category of integrable $\cB$-modules is equivalent to the category of $\cB$-submodules of integrable $\uq$-modules. This in turn allows us to define a notion of specialization for integrable $\cB$-modules via embeddings into integrable $\uq$-modules. We aim to show that the specialization of integrable $\cB$-modules is independent of the embedding. The interplay of Kostant's branching law in the quantum and the classical case provides a key ingredient in these arguments.

To allow specialization, we work with $\uq$ defined over $\K(q)$ where $\K$ is a field of characteristic zero. In the classical case, this means that we work with a split form of $\gfrak$ defined over $\K$. In analogy to Watanabe's notion in the quantum case, we introduce the notion of a (strongly) integrable $\kfrak$-module. Our arguments in the quantum case for branching and asymptotic stability translate into the classical case and extend Kostant's and Sato's result to general fields of characteristic zero. To translate dimensions of spaces of intertwiners into branching multiplicities, however, we require a version of the involution $\theta$ for which $\kfrak$ is split with a suitable Cartan subalgebra. We establish the existence of a suitable $\theta$ for all Satake diagrams $(I_\bullet, \tau)$ by casework, using Lusztig's canonical basis of $\gfrak$. This means in particular that for a suitable choice of $\theta$ all simple $\kfrak$-modules are absolutely simple. This classical observation may be of interest in its own right.

In the quantum case, to translate the dimensions of intertwiner spaces 
$\Hom_{\cB,X_\imath}(L(\lambda),V)$ into branching multiplicities $[L(\lambda)|_{\cB}:V]$, we 
need to know that any simple integrable $\cB$-module $V$ defined over $\Q(q)$ is absolutely simple. For suitable parameters, we check this for those Satake diagrams where the representation theory of $\cB$ is known. However, the general case remains a conjecture. This conjecture provides additional motivation for several ongoing projects on the representation theory of $\cB$.

Under the assumption of absolute simplicity of simple, integrable $\cB$-modules, we then establish a one-to-one correspondence between simple, integrable $\cB$-modules and simple (strongly) integrable $\kfrak$-modules (up to isomorphism) via specialization.

\subsection{Results}
In the following, we describe the main results of the present paper in more detail. We start out in the most general setting where  $(Y,X, \langle, \rangle)$ is a root datum of Cartan type $(I,\cdot)$ as in \cite[]{Lus10} and $(I_\bullet, \tau)$ is a generalized Satake diagram as in \cite{RV20}. We consider the quantized enveloping algebra $\uq$ defined over a field extension $\Fi$ of $\Q(q)$ with the usual generators $E_i, F_i, K_h$ for $i\in I, h\in Y$. Suppressing the parameters $\bc,\bs$, we keep the notation $\cB$ for the quantum symmetric pair coideal subalgebra of $\uq$ corresponding to $(I_\bullet,\tau)$.

Associated to $(I_\bullet, \tau)$ are involutive automorphisms of $Y$ and $X$ also denoted by $\theta$. We have $\breve{X}=\{\mu-\theta(\mu):\mu\in X\}$ and $X_\imath=X/\breve{X}$. Let $\overline{\phantom{a}}:X\rightarrow X_\imath$, $\lambda\mapsto \overline{\lambda}$ denote the canonical projection. Let $V$ be an $X_\imath$-weight module and $\lambda\in X^+$. Define
	\begin{align*}
		\mathrm{Int}(V,\lambda)=\{v\in V_{\overline{\lambda}}: E_jv=F_j^{\langle h_j \lambda\rangle +1 }v=q_{\lambda,i}(B_i)v=0 \quad \mbox{for all $j\in I_\bullet$, $i\in I_\circ$}\};
	\end{align*}
see also Definition \ref{def:integrable-vector}. The following proposition provides an analog of Kostant's branching law \cite[Theorems 0.5, 2.3]{Kos04} in the setting of quantum symmetric pairs. As in Kostant's case, the proof relies on an explicit description of $L(\lambda)$ as a cyclic $\cB$-module, which for QSP-subalgebras was first observed by Watanabe \cite[Proposition 3.4.3]{Wat24a}; see also Proposition \ref{prop:presentation}.
\begin{introprop}[Proposition \ref{prop:spaceofintertwiner}]\label{introprop:inter}
	Let $V$ be an $X_\imath$-weight module and $\lambda\in X^+$. Then the map 
	\begin{align*}
		\pi: \Hom _{\cB, X_\imath}(L(\lambda),V)\to \mathrm{Int}(V,\lambda),\qquad f\mapsto f(v_\lambda)
	\end{align*}
	is an isomorphism of vector spaces.
\end{introprop}
Proposition \ref{introprop:inter} allows us to establish asymptotic stability. A quantum group analog of the space defined by Equation \eqref{eq:HWbullet-classical} is given by
\begin{align*}
    \hw(V,\gamma)=\{v\in V_\gamma : E_iv=0 \mbox{ for all $i\in I_\bullet$}\}\qquad \mbox{for $\gamma\in X_\imath$.}
\end{align*}
Using the fact that the polynomial $q_{\lambda,i}(B_i)$ divides the polynomial $q_{\lambda+\mu,i}(B_i)$ for all $\lambda\in X^+$, $\mu\in \breve{X}^+$ and $i\in I_\circ$, see Lemma \ref{lem:assymweight}, we obtain the following result.
\begin{introthm}[Theorem \ref{thm:asymtotic}]\label{inthm:asym}
	Let $V$ be an integrable $\cB$-module and let $\lambda\in X^+$. Then the following hold:
	\begin{enumerate}
		\item For all $\mu \in \breve{X}^+$ we have 
		\begin{align}\label{introeq:asymptotic-bound}
			\dim \big(\Hom_{\cB,X_\imath}(L(\lambda),V)\big)\leq \dim \big(\Hom_{\cB,X_\imath}(L(\lambda+\mu),V)\big)\leq \dim \big(\hw(V,\overline{\lambda})\big).
		\end{align}
		\item If  $q_{\lambda+\mu,i}(B_i)V_{\overline{\lambda}}=\{0\}$ for some $\mu\in \breve{X}^+$ and all $i\in I_\circ$, then
		\begin{align}\label{introeq:max}
			\dim\big(\Hom_{\cB,X_\imath}(L(\lambda+\mu),V)\big)= \dim \big(\hw(V,\overline{\lambda})\big).
		\end{align}
		\item For each $\lambda\in X^+$ there exists $\mu\in \breve{X}^+$ such that $q_{\lambda+\mu,i}(B_i)V_{\overline{\lambda}}=\{0\}$ for all $i\in I_\circ$ and hence Equation \eqref{introeq:max} holds.
	\end{enumerate}
\end{introthm}
The first inequality in \eqref{eq:asymptotic-bound} is a quantum group generalization of \cite[Theorem 3.4]{Kos04}. A combination of parts (ii) and (iii) of Theorem \ref{inthm:asym} provides a quantum group generalization of the stability observed in \cite[Theorems 1, 3]{Sat93}.

For the remainder of the paper, we mostly make the following assumptions:
\begin{enumerate}
    \item We assume that the Cartan datum $(I,\cdot)$ is of finite type. For suitably chosen parameters $\bc$ and $\bs$, this assumption allows us to use the fact that integrable $\uq$-modules are semisimple as $\cB$-modules; see Propositions \ref{prop:semisimplicity} and \ref{prop:semisimplestd}. Note that this argument is already present in \cite[Theorem 3.3]{Let00}. If the Cartan datum $(I,\cdot)$ is of infinite type, then semisimplicity of $L(\lambda)$ fails in general; see Remark \ref{rem-nosemisimpleinf}.
    \item We assume that the root datum $(Y,X,\langle,\rangle)$ is simply connected. This allows us to use Watanabe's explicit description of $X_\imath$; see Lemma \ref{lem:perfectpairing}.
    \item We assume that $(I_\bullet,\tau)$ is a Satake diagram. Indeed, for generalized Satake diagrams that are not Satake diagrams, the proof of the semisimplicity of $L(\lambda)$ as a $\cB$-module fails; see Remark \ref{rem:gensatake-novarrho}.
\end{enumerate}
For the rest of this summary of results, we make the three assumptions stated above.
The semisimplicity of integrable $\uq$-modules as $\cB$-modules implies that every integrable $\cB$-module is a direct sum of simple $\cB$-modules. This follows directly from Watanabe's initial definition of integrability. However, as we work with his second formulation of integrability given by properties (i) and (ii) in Section \ref{sec:intro-integrable}, we provide an alternative proof that relies on the asymptotic stability of Theorem \ref{inthm:asym}; see Theorem \ref{thm:semisimple}.

In any case, every integrable $\cB$-module is a homomorphic image of an integrable $\uq$-module. Let $\cO_{\mathrm{int}}^\cB$ denote the category of integrable $\cB$-modules. By definition, morphisms in $\cO_{\mathrm{int}}^\cB$ are $\cB$-module homomorphisms that respect the $X_\imath$-weight grading. However, the latter property holds by default.
\begin{introthm}[Theorem \ref{thm:uniquegrading}]\label{intthm:graded}
	Let $V,W$ be integrable $\cB$-modules and let $\phi: V\to W$ be a homomorphism of $\cB$-modules. Then $\phi(V_\gamma)= W_\gamma$ for all $\gamma\in X_\imath$ and hence $\Hom_{\cB,X_\imath}(V,W)=\Hom_{\cB}(V,W)$. 
\end{introthm}
The proof of Theorem \ref{intthm:graded} makes use of explicit operators $Q_{\lambda,i}$ for $i\in I_1$, $\lambda\in X^+$, which act as scalars on $X_\imath$-weight spaces; see Lemma \ref{lem:projections}. These operators require the parameters to satisfy the strongest conditions yet; see Assumptions \ref{ass:ss} and \ref{asum:diagonal2}. Crucially, under these assumptions, the operators $Q_{\lambda, i}$ are given by the action of elements in $\cB$.

Theorem \ref{intthm:graded} implies in particular that we may drop the subscript $X_\imath$ in Equations \eqref{introeq:asymptotic-bound} and \eqref{introeq:max}. Moreover, Theorem \ref{intthm:graded} allows us to give an alternative description of the category $\cO_{\mathrm{int}}^\cB$. Let $\cC'_\cB$ be the category of $\cB$-sumodules of integrable $\uq$-modules. Morphisms in $\cC'_\cB$ are $\cB$-module homomorphisms.
\begin{introthm}[Theorem \ref{thm:quant-equivalence}]\label{intthm:cat}
	The categories $\mathcal O_{\mathrm{int}}^\cB$ and $\mathcal C'_\cB$ are equivalent.
\end{introthm}
The proofs of Proposition \ref{introprop:inter} and Theorem \ref{inthm:asym} are not inherently quantum. As indicated in Section \ref{sec:goal}, a classical analog of Watanabe's notion of integrability is useful to conceptualize the arguments in \cite{Kos04}. We call such $\kfrak$-modules \textit{strongly integrable} to distinguish them from integrable modules for the reductive Lie algebra $\kfrak$; see Definition \ref{def:strongint}. Similarly to Theorem \ref{intthm:cat}, it turns out that strongly integrable $\kfrak$-modules are precisely the $\kfrak$-submodules of integrable $\gfrak$-modules. Theorem \ref{inthm:asym} then has a classical analog for strongly integrable $\kfrak$-modules which extends Konstant's and Sato's results from $\C$ to arbitrary fields $\K$ of characteristic zero; see Section \ref{sec:branch}, in particular Proposition \ref{prop:asymclassical}.

Remarkably, using Proposition \ref{introprop:inter} and Theorem \ref{inthm:asym} and their classical analogs, we can control specialization of integrable $\cB$-modules defined over the field $\K(q)$. To translate dimensions of intertwiner spaces into branching multiplicities we need to know that integrable simple $\cB$-modules (and strongly integrable simple $\kfrak$-modules) are absolutely simple. This is a delicate question, both in the classical and the quantum case. 

Recall that Satake diagrams classify involutive automorphisms of $\gfrak$ up to conjugation, for $\gfrak$ defined over $\C$. The involution corresponding to the Satake diagram $(I_\bullet, \tau)$ can be written as 
\begin{align}\label{introeq:theta-def}
  \theta=\Ad(\eta)\circ \Ad(w_\bullet) \circ \omega\circ \tau
\end{align}
where $\omega$ is the Chevalley involution, $w_\bullet$ is a longest element in the parabolic subgroup $W_{I_\bullet}$ of the Weyl group, and $\eta:Q\rightarrow \C^\times$ is a group homomorphism from the root lattice to the multiplicative group satisfying certain properties; see Section \ref{sec:sym-pair-classical} for details. Crucially, there is some freedom to choose the homomorphism $\eta$. If $\gfrak$ is a split semisimple Lie algebra over the field $\K$ and $\eta$ takes values in $\K^\times$ then $\theta$ defined by \eqref{introeq:theta-def} defines an involutive automorphism of the split form $\gfrak$. We show that there exists a particularly good choice for $\eta$.
\begin{introthm}[Proposition \ref{prop:k-split-absolutely-simple}, Proposition \ref{prop:exist-eta}]\label{inthm:introabsolute}
There exists a homomorphism $\eta: Q\to \{\pm1\}$ such that each strongly integrable module over the corresponding fixed Lie subalgebra $\kfrak\subset \gfrak$ is absolutely simple over $\K$.
\end{introthm}
The proof of Theorem \ref{inthm:introabsolute} relies on Letzter's explicit description of a Cartan subalgebra of $\kfrak$ in \cite{Let19}. Using Geck's exposition of Lusztig's canonical basis of $\gfrak$, \cite{Lus17}, \cite{Geck2025}, we show that $\eta$ can be chosen in such a way that all elements of Letzter's Cartan subalgebra act diagonally on integrable $\gfrak$-modules.

In the quantum case, we need to assume that $\cB$ specializes to the universal enveloping algebra $U(\kfrak)$ for $\kfrak$ determined by the choice of $\eta$ in Theorem \ref{inthm:introabsolute}. Moreover, the parameters need to satisfy our previous assumptions on complete reducibility (Assumption \ref{ass:ss}) and on pairwise distinct eigenvalues (Assumption \ref{asum:diagonal2}) which additionally need to lie in $\Q(q)$. This latter requirement leads to an additional Assumption \ref{ass:cs}, which subsumes Assumptions \ref{ass:ss} and \ref{asum:diagonal2}. In this setting we conjecture absolute simplicity in the quantum case. 
\begin{introconj}[Conjecture \ref{conj:absolutely}]\label{conj:intro}
    Let $\Fi=\Q(q)$ and suppose that the parameters for $\cB=\cB_{\bc,\bs}$ satisfy Assumption \ref{ass:cs}. Then any simple, integrable $\cB$-module is absolutely simple.
\end{introconj}
The strategy to verify Conjecture \ref{conj:intro} for a given Satake diagram $(I_\bullet, \tau)$ consists of showing that every simple, integrable $\cB$-module can be realized as a quotient of a Verma module with a uniquely determined one-dimensional highest weight space, which needs to be preserved under automorphisms. We are able to establish Conjecture \ref{conj:intro} in the cases where Verma module constructions of simple $\cB$-modules are known. Recall Cartan's nomenclature of Satake diagrams; see \cite[pp. 32/33]{Araki}.
\begin{introthm}[Proposition \ref{prop:absimple}]
		Suppose that Assumption \ref{ass:cs} holds. Let $(I_\bullet, \tau)$ be of type $\mathsf{AI}$, $\mathsf{AII}$, quasi-split $\mathsf{AIII/IV}$ or $\mathsf{DII}$, and let $\Fi=\Q(q)$. Then any simple integrable $\cB$-module is absolutely simple and hence Conjecture \ref{conj:intro} holds in these cases.
\end{introthm}
We are now ready to address the question of specialization of integrable $\cB$-modules, following \cite[Section 1.5]{Con99} and \cite[Section 3.4]{HK02}.
Consider the local ring $\A=\{f\in \K(q)\,:\,f\text{ is regular at }q=1\}$ with maximal ideal $\J=(q-1)$. Recall, for any $\lambda\in X^+$, that $L(\lambda)_\A=\uq_\A v_\lambda$ where $v_\lambda\in L(\lambda)$ is a highest weight vector and $\uq_\A$ is the $\A$-subalgebra of $\uq$ generated by $E_i, F_i$ and $\frac{K_h-1}{q-1}$ for all $i\in I$, $h\in Y$. 

Let $V$ be a simple integrable $\cB$-module. For any embedding $\phi:V\to  L(\lambda)$ we set $V^\phi_\A=\phi^{-1}(\phi(V)\cap L(\lambda)_\A)$ and define  
	\begin{align}\label{inteq:Mbar}
		\overline{V^\phi}=V^\phi_\A\big/\J V^\phi_\A .
	\end{align}
We assume that the parameters $\bc,\bs$ for $\cB$ are specializable, see Definition \ref{def:specializable}. 
For specializable parameters, the specialization $\overline{V^\phi}$ naturally inherits a $\kfrak$-module structure. By definition, parameters satisfying Assumption \ref{ass:cs} are always specializable. If Assumption \ref{ass:cs} and Conjecture \ref{conj:intro} hold then we can show that $\overline{V^\phi}$ is simple and independent of the embedding.    
\begin{introthm}[Theorem \ref{thm:mainthm}]\label{inthm:simpletosimple}
    Assume that Conjecture \ref{conj:intro} holds and that the parameters $\bc,\bs$ for $\cB=\cB_{\bc, \bs}$ are chosen to satisfy Assumption \ref{ass:cs}. Let $V$ be simple integrable $\cB$-module and let $\phi: V\to L(\mu)$ be an embedding for some $\mu\in X^+$. Then the following two statements hold:
		\begin{enumerate}
			\item The $U(\mathfrak{k})$-module $\overline{V^\phi}$ is simple.
			\item The $U(\mathfrak{k})$-module $\overline{V^\phi}$ is up to isomorphism independent of the embedding $\phi$.
		\end{enumerate}
\end{introthm}
To prove Theorem \ref{inthm:simpletosimple}, we first consider the case that $[L(\lambda)|_\cB:V]$ attains the asymptotic value from Theorem \ref{inthm:asym}; see Lemma \ref{lem:simplemod}. The general case follows as specialization preserves rank. Theorem \ref{inthm:simpletosimple} allows us to define 
\begin{align*}
  \overline{V}:=\overline{V^\phi} \qquad \mbox{for any embedding $\phi:V\rightarrow L(\lambda)$.}
\end{align*}  
Another application of asymptotic stability shows that specialization also preserves multiplicities, that is
\begin{align}\label{introeq:multiplicity}
    [L(\mu)|_\cB:V] = [L(\mu)^1|_\kfrak: \overline{V}];
\end{align}
see Proposition \ref{prop:brancq=1}. Let $\cO_{\mathrm{int},\kfrak}$ denote the category of strongly integrable $\kfrak$-modules, or equivalently, the category of $\kfrak$-submodules of integrable $\gfrak$-modules. By Proposition \ref{prop:k-split-absolutely-simple} any $\kfrak$-module in $\cO_{\mathrm{int},\kfrak}$ is completely reducible. 

Theorem \ref{inthm:simpletosimple} gives rise to a well-defined map $Ob(\cO^\cB_{\mathrm{int}})\rightarrow Ob(\cO_{\mathrm{int},\kfrak})$, $V\mapsto \overline{V}$ which induces a homomorphism
\begin{align*}
  \Psi:  K_0( \mathcal O_{\mathrm{int}}^\cB)\to K_0(\mathcal O_{\mathrm{int},\mathfrak{k}}),\qquad[V]\mapsto [\overline{V}]
\end{align*}
of the corresponding Grothendieck groups. Theorem \ref{inthm:simpletosimple} and Equation \eqref{introeq:multiplicity} give us the following result.
\begin{introthm}[Theorem \ref{thm:Grothendieck}]\label{inthm:grot}
		Assume that Conjecture \ref{conj:intro} holds and that the parameters $\bc,\bs$ for $\cB=\cB_{\bc, \bs}$ are chosen to satisfy Assumption \ref{ass:cs}.
		Then the map $\Psi$ is an isomorphism of abelian groups.
\end{introthm}
Theorem \ref{inthm:grot} provides the desired version of statements (i) and (ii) in Section \ref{sec:Letzter-specializable} for integrable $\cB$-modules.

\subsection{Organization}
In Section \ref{sec:qea} we fix notation for quantum groups. In Section \ref{sec:qsp} we do the same for quantum symmetric pairs. We recall the invariance of QSP-subalgebras under an algebra antiautomorphism $\rho$ of $\uq$ following \cite{Bao18} in the setting of generalized Satake diagrams of arbitrary type, and we discuss semisimplicity of integrable $\uq$-modules considered as $\cB$-modules following \cite{Wat23}. We illustrate more general parameters which assure semisimplicity and point out cases where semisimplicity fails. This is mainly known content, however, we are not aware of a single source which discusses these questions in the same detail. 

The core material of the paper is presented from Section \ref{sec:intmodule} onward. We revisit Watanabe's notion of integrability, starting from his second formulation. Here we highlight the relation to M\"uller and Schneider's discussion of the action of Koornwinder's twisted primitive elements \cite{Koorn} on finite dimensional $U_q(\mathfrak{sl}_2)$-modules from \cite{Mul99}. We work with a slightly modified definition of integrability which is required for $\cB$-modules with infinite dimensional $X_\imath$-weight spaces. In Section \ref{sec:stability} we prove Kostant's branching law and asymptotic stability for quantum symmetric pairs.

From Section \ref{sec:fintype} onward, we restrict to quantum symmetric pairs of finite type.  
We prove the uniqueness of the $X_\imath$-weight grading for integrable $\cB$-modules, which allows us to prove equivalence of the categories $\cO^\cB_{\mathrm{int}}$ and $\cC'_\cB$.

The classical case is discussed in Section \ref{sec:branch}, extending Kostant's and Sato's results to arbitrary fields of characteristic zero and to the Kac-Moody case.

In Section \ref{sec:cartansub} we first discuss how to use Lusztig's canonical basis of $\gfrak$ to obtain a splitting Cartan subalgebra for $\kfrak$. This is achieved by casework building on Letzter's description of maximum strongly orthogonal systems of positive roots in \cite{Let19}. We then show absolute simplicity of integrable $\cB$-modules over $\Q(q)$ in certain quantum cases. 

In the final Section \ref{sec:specialization}, we define the specialization of integrable $\cB$-modules. We show, under the assumption of Conjecture \ref{conj:absolutely}, that specialization defines an isomorphism between the Grotendieck groups of the respective categories of modules.

\subsection{Acknowledgments}
This work started out in June 2025 when both authors visited MPIM Bonn. The authors are grateful for the support and the excellent working conditions.
The project progressed steeply when Meereboer visited Newcastle University 
in March 2026. 
The results were announced at the conference  `Q-SPHERE' in Nijmegen in June 2026 and the conference `Quantum Groups and Cluster Algebras II' at ICMS Sofia in August 2026. 
We thank Maarten van Pruijssen for useful discussions. 
Special thanks go to Erik Koelink who suggested this collaboration.
Meereboer's work is partially funded by grant number \texttt{OCENW.M20.108} of the
Dutch Research Council.
\subsection{Disclosure of AI use}
We used the free version of ChatGPT in August 2026 to search the literature on braid group actions on Chevalley bases. It directed us to Geck's lecture notes \cite{Geck2025} and assisted us to identify the compatibility in Lemma \ref{lem:simplylaced}. Beyond that, we did not make use of AI tools in any meaningful way in the creation of this manuscript.
	\section{Background on quantum groups}
    In this preliminary section we fix notation for quantized enveloping algebras and their integrable modules. 
	\subsection{The root datum}
	Let $(I,\cdot)$ be a Cartan datum and let $(Y,X,\langle,\rangle)$ be a root datum of type $(I,\cdot)$. Hence, $Y$ and $X$ are finitely generated free abelian groups and
	\begin{align*}
		\langle,\rangle:Y\times X\rightarrow \Z
	\end{align*}
	is a perfect pairing satisfying the properties of \cite[{}2.2.1]{Lus10}. In particular, we have embeddings $I\subset X$, $i\mapsto \alpha_i$, and $I\subset Y$, $i\mapsto h_i$, such that
	\begin{align*}
		\langle h_i, \alpha_j\rangle = 2 \frac{i\cdot j}{i\cdot i} \qquad \mbox{for all $i,j\in I$.}
	\end{align*}
	The matrix $A=(a_{ij})_{i,j\in I}$ with $a_{ij}= \langle h_i, \alpha_j\rangle$ is a symmetrizable generalized Cartan matrix. Indeed, for $d_i=\frac{i\cdot i}{2}$ the matrix $(d_ia_{ij})_{i,j\in I}$ is symmetric. We will assume that the root datum is $X$-regular and $Y$-regular, that is, the sets $\{\alpha_i\,:\,i\in I\}$ and $\{h_i\,:\,i\in I\}$ are linearly independent in $X$ and $Y$, respectively.
	We refer to $Q=\sum_{i\in I}\Z\alpha_i$ and $Q^\vee=\sum_{i\in I}\Z h_i$ as the root lattice and the coroot lattice, respectively. 
	
	Via the isomorphism $\Z[I]\rightarrow Q$, $i\mapsto \alpha_i$ of abelian groups we obtain a bilinear pairing
	\begin{align}\label{eq:pairing}
		(,):Q\times Q\rightarrow \Z \qquad \mbox{with $(\alpha_i,\alpha_j)=i\cdot j$ for all $i,j\in I$}.
	\end{align}
	As $(\alpha_i,\alpha_j)=\langle d_ih_i,\alpha_j\rangle$ we may extend \eqref{eq:pairing} to a bilinear map $(,):Q\times X \rightarrow \Z$.
	We define $\rho\in \Hom_\Z(Q^\vee,\Z)$ and $\rho^\vee\in \Hom_\Z(Q,\Z)$ by
	\begin{align}\label{eq:rho-rhovee}
		\rho(h_i)=1, \qquad \rho^\vee(\alpha_i)=1 \qquad \mbox{for all $i\in I$.}
	\end{align}
	We also consider $\rho$ as an element of $\Hom_\Z(Q,\Z)$ under the embedding $Q\rightarrow Q^\vee$ given by $\alpha_i\mapsto d_ih_i$ for all $i\in I$. Then we have
	\begin{align}\label{eq:rho}
		\rho(\alpha_i)=d_i \qquad \mbox{for all $i\in I$}.
	\end{align}
	If $(I,\cdot)$ is of finite type then we may use the pairing \eqref{eq:pairing} to identify $2\rho\in \Hom_\Z(Q,\Z)$ with the sum of positive roots of the corresponding root system.
	
	Let $W$ denote the Weyl group associated to the Cartan datum $(I,\cdot)$ with generators $s_i$ for $i\in I$. Recall that $W$ acts on $Y$ and $X$ via
	\begin{align*}
		s_i(h) &= h-\langle h, \alpha_i\rangle h_i \qquad \mbox{for all $i\in I$, $h\in Y$,}\\
		s_i(\alpha) &= \alpha-\langle h_i, \alpha\rangle \alpha_i \qquad \mbox{for all $i\in I$, $\alpha\in X$,}
	\end{align*}
	and that $\langle wh, w\alpha\rangle = \langle h, \alpha\rangle$ for all $h\in Y$, $\alpha\in X$, $w\in W$, see \cite[{}2.2.6]{Lus10}.
	
	\subsection{The quantized enveloping algebra}\label{sec:qea}
	Fix an indeterminate $q$ and let $\Fi$ be a field extension of $\Q(q)$. Let $\uq$ be the quantized enveloping algebra over $\Fi$ corresponding to the root datum $(Y,X,\langle,\rangle)$ as defined in \cite[{}3.1.1]{Lus10}. In particular, $\uq$ is generated by elements $E_i, F_i, K_h$ for $i\in I$, $h\in Y$. We write $\uq_\Fi$ instead of $\uq$ if we need to specify the field. Note that \begin{align}\label{eq:extendscalar-qg}
	\uq_\Fi=\Fi\ot_{\Q(q)}\uq_{\Q(q)}.
	\end{align}
	
	For all $i\in I$ we write $K_i=K_{d_ih_i}$ and for $\beta=\sum_{i\in I}n_i\alpha_i\in Q$ we write $K_\beta=\prod_{i\in I}K_i^{n_i}$. The algebra $\uq$ is a Hopf algebra with coproduct $\kow$ given by
	\begin{align}\label{eq:kow}
		\kow(E_i)=E_i\ot 1 + K_i\ot E_i, \quad
		\kow(F_i)=F_i\ot K_i^{-1} + 1 \ot F_i, \quad \kow(K_h)=K_h\ot K_h 
	\end{align}
    for all $i\in I$, $h\in Y$. We denote the counit by $\vep$ and the antipode by $S$. We will make use of Sweedler notation in the form $\kow(u)=u_{(1)}\ot u_{(2)}$. The algebra $\uq$ is $Q$-graded by
	\begin{align*}
		\uq_\alpha=\{u\in \uq\,:\,K_h u K_{-h}=q^{\langle h,\alpha\rangle} u, \quad\mbox{for all $h\in Y$}\} \qquad \mbox{for any $\alpha\in Q$.}
	\end{align*}
    Let $\uq^+, \uq^-$ and $\uq^0$ denote the subalgebras of $\uq$ generated by the sets $\{E_i:i\in I\}, \{F_i:i\in I\}$ and $\{K_h:h\in Y\}$, respectively.
	We recall various algebra automorphisms and anti-automorphisms of $\uq$ from \cite{Lus10}. Here, by an algebra anti-automorphism we mean a linear map $\varphi:\uq\rightarrow\uq$ such that $\varphi(u u')=\varphi(u')\varphi(u)$ for all $u,u'\in \uq$.
	\begin{enumerate}
		\item Let $\sigma:\uq\rightarrow \uq$ be the algebra anti-automorphism of $\uq$ defined by
		\begin{align*}
			\sigma(E_i)=E_i,\qquad \sigma(F_i)=F_i, \qquad \sigma(K_h)=K_{-h} \qquad \mbox{for all $i\in I$, $h\in Y$.}
		\end{align*}  
		\item Let $\omega:\uq\rightarrow \uq$ be the algebra automorphism of $\uq$ defined by
		\begin{align}\label{eq:chev}
			\omega(E_i)=F_i,\qquad \omega(F_i)=E_i, \qquad \omega(K_h)=K_{-h} \qquad \mbox{for all $i\in I$, $h\in Y$.}
		\end{align}  
		By definition of the coproduct in \eqref{eq:kow}, the map $\omega$ is a coalgebra anti-automorphism of $\uq$, that is, $\kow(\omega(u))=\omega(u_{(2)})\ot \omega(u_{(1)})$ for all $u\in \uq$. 
		\item  For any $\varphi\in \Hom(Q,\Fi^\times)$ let $\Phi_\varphi:\uq\rightarrow \uq$ denote the Hopf algebra automorphism defined by
		\begin{align}\label{Phia}
			\Phi_{\varphi}(u)=\varphi(\alpha)u \qquad \mbox{for all $u\in \uq_\alpha$, $\alpha\in Q$.}
		\end{align}
		Moreover, for any $\ba=(a_i)_{i\in I}\in (\Fi^\times)^I$ we write $\Phi_\ba$ to denote the Hopf algebra automorphism corresponding to the group homomorphism $\varphi_\ba\in \Hom(Q,\Fi^\times)$ defined by $\varphi_\ba(\alpha_i)=a_i$ for all $i\in I$. 
		\item Let $\tw:\uq\rightarrow \uq$ denote the algebra automorphism defined by
		\begin{align*}
			\tw(E_i)=-F_iK_i, \quad \tw(F_i)=-K_i^{-1}E_i, \quad \tw(K_h)=K_{-h} \quad \mbox{for all $i\in I$, $h\in Y$.}
		\end{align*}
	\end{enumerate}
	Also recall Lusztig's braid group operators $T'_{i,e}$ and $T''_{i,e}$ defined for $e\in \{\pm 1\}$ in \cite[{}37.1.2]{Lus10}. To shorten notation, we sometimes write $T_i=T''_{i,1}$ and note that $T_i^{-1}=T'_{i,-1}$. The operators  $T'_{i,e}$ and $T''_{i,e}$ satisfy the braid relations of the Weyl group $W$. Hence, for any reduced expression $w=s_{i_1}\dots s_{i_k}\in W$ the operators
	$T'_{w,e}=T'_{i_1,e}\dots T'_{i_k,e}$ and $T''_{w,e}=T''_{i_1,e}\dots T''_{i_k,e}$ are well defined. We will make use of the following relations
	\begin{align}
		\sigma \circ T''_{i,e} \circ \sigma &= T'_{i,-e},\label{eq:sigma-Ti}\\
		\omega \circ T''_{i,e} \circ \omega &= T'_{i,e} \label{eq:omega-Ti}
	\end{align}
	which hold for all $i\in I$, $e\in \{\pm 1\}$, see \cite[{}37.2.4]{Lus10}. Moreover, recall from \cite[Lemma 7.1]{Ko19} that
	\begin{align}\label{eq:tw-Ti}
		T_i \circ \tw =\tw \circ T_i \qquad \mbox{for all $i\in I$.}
	\end{align}
	Recall $\rho$ defined by \eqref{eq:rho} and $\rho^\vee$ defined by \eqref{eq:rho-rhovee}. Let $\varphi_{-\bq}\in \Hom(Q,\Fi^\times)$ be the group homomorphism defined by
	\begin{align}\label{eq:varphi-q}
		\varphi_{-\bq}(\mu) = (-1)^{\rho^\vee(\mu)} q^{\rho(\mu)}.
	\end{align}
	Define $q_i=q^{d_i}$ for all $i\in I$ and observe that
	\begin{align*}
		\varphi_{-\bq}(\alpha_i)=-q_i.
	\end{align*}
	For $\bq=(q_i)_{i\in I}\in (\Fi^\times)^I$ consider the automorphism $\Phi_{-\bq}$ defined in (iii). We define an algebra anti-automorphism $\varrho$ of $\uq$ by
	\begin{align}\label{eq:varrho-def}
		\varrho=\Phi_{-\bq}\circ \tw\circ \sigma.
	\end{align}
	Observe that
	\begin{align*}
		\varrho(E_i)=q_i^{-1} F_i K_i, \quad \varrho(F_i)=q_i K_i^{-1}E_i,\quad \varrho(K_h)=K_h \quad \mbox{for all $i\in I$, $h\in Y$}
	\end{align*}
	and hence $\varrho$ coincides with the algebra anti-automorphism denoted by $\rho$ in \cite[{}19.1.1]{Lus10}.
	\subsection{Integrable highest weight modules}\label{sec:U-integrable}
    Recall that a $\uq$-module $V$ is called integrable if $V=\bigoplus_{\mu\in X}V_\mu$ is a direct sum of weight spaces and the generators $E_i, F_i$ for $i\in I$ act locally nilpotently on $V$. Let $\uq{-}\mathrm{mod}_\Int$ denote the category of integrable $\uq$-modules and let $\vect$ denote the category of $\Fi$-vector spaces. Let 
    \begin{align*}
        F:\uq{-}\mathrm{mod}_\Int \rightarrow \vect
    \end{align*}    
    be the forgetful functor, and let $\scrU=\End(F)$ be the algebra of natural endomorphisms of $F$. By \cite[Proposition 3.5.4]{Lus10} the natural map $\uq \rightarrow \scrU$, sending $x\in \uq$ to the corresponding multiplication operator by $x$, is injective. We will make use of the overalgebra $\scrU\supset \uq$ only in Section \ref{sec:abs-simplicity}.
    
	For any $\lambda\in X$ set
	\begin{align*}
		J(\lambda)=\sum_{i\in I} \uq E_i + \sum_{h\in Y} \uq(K_h - q^{\langle h,\lambda\rangle})
	\end{align*}
	and let
	\begin{align*}
		M(\lambda)=\uq/J(\lambda)
	\end{align*}
	be the corresponding Verma module. Let $m_\lambda\in M(\lambda)$ denote the image of $1\in \uq$. Let
	\begin{align*}
		X^+=\{\lambda\in X\,:\, \langle h_i,\lambda\rangle \in \N_0 \text{ for all }i\in I\}
	\end{align*}
	be the set of dominant integral weights. For any $\lambda\in X^+$ let $L(\lambda)$ denote the integrable highest weight $\uq$-module with highest weight $\lambda$. Recall that
	\begin{align*}
		L(\lambda) = M(\lambda)/\cI(\lambda)
	\end{align*}
	where $\cI(\lambda)=\sum_{i\in I}\uq F_i^{\langle h_i,\lambda\rangle +1}m_\lambda$. We write $L(\lambda)_\Fi$ if we need to specify the field. Note that
	\begin{align}\label{eq:extenscalar-mod}
		L(\lambda)_\Fi=\Fi\ot_{\Q(q)}L(\lambda)_{\Q(q)}.
	\end{align}
	Let $v_\lambda\in L(\lambda)$ denote the image of $m_\lambda$ in $L(\lambda)$. Recall from \cite[{}19.1.2]{Lus10} that there exists a unique bilinear form
	\begin{align} \label{eq:bilinear}
		(\cdot,\cdot): L(\lambda)\ot L(\lambda) \rightarrow \Fi
	\end{align}
	such that
	\begin{align}\label{eq:varro-equivariant}
		(v_\lambda,v_\lambda)&=1,\nonumber\\
		(uv,w)&=(v,\varrho(u)w) \qquad \mbox{for all $v,w\in L(\lambda)$, $u\in \uq$.}
	\end{align}
	Moreover, the form $(\cdot,\cdot)$ is symmetric and weight spaces for different weights are orthogonal.
	For any $\lambda\in X^+$ let $\bB(L(\lambda))$ denote the canonical basis of $L(\lambda)$, see \cite[Definition 14.4.12]{Lus10}. By \cite[Theorem 19.3.5]{Lus10} we have
	\begin{align}\label{eq:bilinform-atinfty}
		(b,b') &\in q^{-1}\Z[q^{-1}],\\
		(b,b)&\in 1+  q^{-1}\Z[q^{-1}]
	\end{align}
	for all $b,b'\in \bB(L(\lambda))$ with $b\neq b'$.
	\section{Quantum symmetric pairs}\label{sec:qsp}
	We recall the definition of quantum symmetric pairs as introduced for finite-dimensional semisimple Lie algebras by Letzter \cite{Le99} and generalized to the Kac-Moody case in \cite{Kol14}. We initially work in the slightly more general setting of generalized Satake diagrams proposed by Regelskis and Vaar in \cite{RV20}.
	\subsection{Generalized Satake diagrams}\label{sec:gen-Satake}
	Recall that a generalized Satake diagram $(I_\bullet,\tau)$ consists of a subset $I_\bullet\subset I$ of finite type and an involution $\tau:I\rightarrow I$ satisfying the following three properties:
	\begin{enumerate}
		\item $a_{\tau(i) \tau(j)}=a_{ij}$ for all $i,j\in I$.
		\item $w_\bullet(\alpha_i)=-\alpha_{\tau(i)}$ for all $i\in I_\bullet$.
		\item for all $i\in I\setminus I_\bullet$, $j\in I_\bullet$ the following implication holds:
		\begin{align*}
			(\mbox{$\tau(i)=i$ and $a_{ji}=-1$})\quad \Longrightarrow \quad w_\bullet(\alpha_i)\neq \alpha_i+\alpha_j,
		\end{align*}
	\end{enumerate}  
	where $w_\bullet$ denotes the longest element in the finite parabolic subgroup $W_\bullet \subset W$ generated by all $s_i$ for $i\in I_\bullet$. Given a generalized Satake diagram $(I_\bullet, \tau)$ we write $I_\circ=I\setminus I_\bullet$. Let $\rho_\bullet^\vee$ denote the half sum of positive coroots for the finite type root system corresponding to $I_\bullet$. We extend the pairing $\langle,\rangle$ to $\frac{1}{2}Y\times X$ taking values in $\frac{1}{2}\Z$. We recall that $(I_\bullet, \tau)$ is called a Satake diagram if condition (iii) is replaced by the stronger condition
	
	\begin{enumerate}
		\item[(iii')] if $i\in I_\circ$ and $\tau(i)=i$ then $\langle \rho_\bullet^\vee,\alpha_i\rangle\in \Z$.
	\end{enumerate}
	We assume that $\tau$ extends to involutions on $X$ and on $Y$, respectively, such that the perfect pairing $\langle,\rangle$ is invariant under $\tau$. Define
	\begin{align}\label{eq:theta-def}
		\theta=-w_\bullet \circ \tau
	\end{align}
	on $X$ and on $Y$, and note that $\theta^2=\id$ as $\langle,\rangle$ is $\tau$-invariant. For indecomposable $(I,\cdot)$ of finite type, a list of Satake diagrams can be found in \cite[pp.~32/33]{Araki} and a list of additional generalized Satake diagrams can be found in \cite[Table 1]{RV20}.
	
	We define the rank of a generalized Satake diagram $(I_\bullet, \tau)$ to be the number of $\tau$-orbits in $I_\circ$. 
    For any $i\in I_\circ$ let $J_{\bullet,i}$ denote the connected component of $i$ in $\{i,\tau(i)\}\cup I_\bullet$ and define $I_{\bullet,i}=J_{\bullet,i}\cup J_{\bullet,\tau(i)}$.
    For any $i\in I_\circ$ the pair $(I_{\bullet,i}, \tau|_{I_{\bullet,i}})$ is a generalized Satake diagram of rank 1 for the Cartan datum $(I_{\bullet,i},\cdot)$. We call any such generalized Satake diagram a rank 1 subdiagram of $(I_\bullet, \tau)$. We say that the generalized Satake diagram $(I_\bullet, \tau)$ is locally finite if $(I_{\bullet,i},\cdot)$ is a finite type Cartan datum for all $i\in I_\circ$.
	
	\subsection{Quantum symmetric pair coideal subalgebras}\label{sec:defqsp}
	For the remainder of this section we fix a generalized Satake diagram $(I_\bullet,\tau)$. Recall the definition \eqref{eq:theta-def} of the involution $\theta$ and define
	\begin{align*}
		Y^\theta=\{h\in Y\,:\,\theta(h)=h\}.
	\end{align*}  
	Let $\cH_{\bullet,\tau}\subset \uq$ denote the subalgebra generated by all $E_i$, $F_i$, $K_h$ for $i\in I_\bullet$, $h\in Y^\theta$. Note that $\cH_{\bullet,\tau}$ is a Hopf subalgebra of $\uq$. Define a set of parameters
	\begin{align}\label{eq:C-def}
		\cC=\{\bc=(c_i)_{i\in I_\circ}\in (\Fi^\times)^{I_\circ}\,:\, c_i=c_{\tau(i)} \mbox{ if } \langle h_i,\theta(\alpha_i)\rangle=0 \mbox{ for } i\in I_\circ\}.
	\end{align}
	For any $\bc\in \cC$ define $\cB_\bc$ to be the subalgebra of $\uq$ generated by $\cH_{\bullet,\tau}$ and the elements
	\begin{align*}
		B_i=F_i + c_i T_{w_\bullet}(E_{\tau(i)})K_i^{-1} \qquad \mbox{for all $i\in I_\circ$.}
	\end{align*}
	By \cite[Corollary 4.2]{Le99}, \cite[Proposition 5.2]{Kol14} the subalgebra $\cB_\bc$ is a right coideal subalgebra of $\uq$, that is,
	\begin{align*}
		\kow(\cB_\bc)\subset \cB_\bc\ot \uq.
	\end{align*}
	We refer to $\cB_\bc$ as the (standard) quantum symmetric pair coideal subalgebra (or QSP-subalgebra) of $\uq$ corresponding to the generalized Satake diagram $(I_\bullet, \tau)$. The condition \eqref{eq:C-def} on the parameters $\bc$ ensures that $\cB_\bc$ has many desirable properties, see \cite[Theorem 7.2]{Ko23}.
	
	More generally, let $\chi:\cB_\bc\rightarrow \Fi$ be a character, that is, a unital $\Fi$-algebra homomorphism, and consider the subalgebra
	\begin{align*}
		\cB_{\bc,\chi}=\{\chi(b_{(1)})b_{(2)}\,:\,b\in \cB_\bc\}.
	\end{align*}
	By coassociativity of the coproduct, the subalgebra $\cB_{\bc,\chi}\subset \uq$ is a right coideal subalgebra. For any $\bc\in \cC$ define
	\begin{align}\label{eq:S-def}
		\cS_{\bc} = \{\bs=(s_i)_{i\in I_\circ}\in \Fi^{I_\circ}\,:\,\,&\mbox{there exists a character } \, \chi^\bc_\bs:\cB_\bc\rightarrow \Fi \mbox{ such that }\\ &\chi|_{\cH_{\bullet, \tau}}=\vep|_{\cH_{\bullet,\tau}} \,\mathrm{ and }\,
		\chi(B_i)=s_i \mbox{ for all $i\in I_\circ$}\}. \nonumber
	\end{align}
	Note that if $\bs\in \cS_\bc$ for some $\bc\in \cC$ then the character $\chi^\bc_\bs$ is uniquely determined by $\bs$. Moreover, if $\bs\in \cS_{\bc}$ and $i\in I_\circ$ then $s_i\neq 0$ implies that $\tau(i)=i$ and that $a_{ij}=0$ for all $j\in I_\bullet$. Hence, $\cB_{\bc,\bs}:=\cB_{\bc,\chi^\bc_\bs}$ is generated by $\cH_{\bullet,\tau}$ and the elements
	\begin{align*}
		B_i=\begin{cases}
			F_i+c_i T_{w_\bullet}(E_{\tau(i)})K_i^{-1} & \mbox{if $s_i=0$,}\\
			F_i + c_i E_i K_i^{-1} + s_i K_i^{-1} & \mbox{if $s_i\neq 0$}
		\end{cases}
	\end{align*}
	for all $i\in I_\circ$. If $\bs\neq \mathbf{0}$ then we refer to the subalgebra $\cB_{\bc,\bs}\subset \uq$ as a nonstandard QSP-subalgebra. Note that the construction of $\cB_{\bc,\bs}$ in terms of characters allows for a slightly more general class of nonstandard QSP-subalgebras than those considered in \cite[Definition 5.6]{Kol14}.
	\subsection{Invariance of $\cB_{\bc,\bs}$ under $\varrho$}\label{sec:invvaro}
	Recall the algebra anti-automorphism $\varrho$ of $\uq$ defined by \eqref{eq:varrho-def}. Let $\rho_\bullet$ denote the half sum of positive roots for the finite type root system corresponding to $I_\bullet$. The following result was proved in finite type for Satake diagrams in \cite[Proposition 4.6, Remark 4.7]{Bao18}. We recall the proof in the setting of generalized Satake diagrams of arbitrary type for the convenience of the reader.
	\begin{proposition}\label{prop:varrho-invariance}
		Let $\bc\in \cC$ and $\bs\in \cS_\bc$. The following two statements are equivalent:
		\begin{enumerate}
			\item The parameters $\mathbf{c}$ satisfy the relation
			$c_ic_{\tau i}=(-1)^{\langle 2\rho_\bullet^\vee, \alpha_i\rangle}q_i^{-\langle h_i,2\rho_\bullet+ w_\bullet (\alpha_{\tau (i)})\rangle}$ for all $i\in I_\circ$, and additionally $c_i=q_i^{-1}$ for all $i\in I_\circ$ with $s_i\neq 0$.
			\item $\varrho(\cB_{\mathbf{c},\mathbf{s}})=\cB_{\mathbf{c},\mathbf{s}}$.
		\end{enumerate} 
	\end{proposition}
	\begin{proof}
		For $i\in I_\circ$ we calculate
		\begin{align*}
			\varrho(T_{w_\bullet}(E_i)) & \stackrel{\phantom{\eqref{eq:sigma-Ti}}}{=} \Phi_{-\bq}\circ \tw\circ \sigma(T''_{w_\bullet,1}(E_i))\\
			&\stackrel{\eqref{eq:sigma-Ti}}{=} \Phi_{-\bq}\circ \tw(T'_{w_\bullet,-1}(E_i))\\
			&\stackrel{\eqref{eq:tw-Ti}}{=} -\Phi_{-\bq} \circ T^{-1}_{w_\bullet}(F_iK_i))\\
			&\stackrel{\eqref{eq:varphi-q}}{=} - (-1)^{\rho^\vee(-w_\bullet(\alpha_i))} q^{\rho(-w_\bullet(\alpha_i))} T_{w_\bullet}^{-1}(F_i K_i).
		\end{align*}
		Hence, in the case $s_i=0$, we obtain
		\begin{align*}
			\varrho(B_{\tau(i)}) &= \varrho(F_{\tau(i)} + c_{\tau(i)} T_{w_\bullet}(E_i)K^{-1}_{\tau(i)})\\
			&=q_{\tau(i)} K_{\tau(i)}^{-1} E_{\tau(i)} - c_{\tau(i)} (-1)^{\rho^\vee(-w_\bullet(\alpha_i))} q^{\rho(-w_\bullet(\alpha_i))} K_{\tau(i)}^{-1} T_{w_\bullet}^{-1} (F_iK_i)\\
			&=T_{w_\bullet}^{-1}\Big(q_{\tau(i)}^{-1} T_{w_\bullet} (E_{\tau(i)})K_i^{-1} - \underbrace{c_{\tau(i)}
				(-1)^{\rho^\vee(-w_\bullet(\alpha_i))} q^{\rho(-w_\bullet(\alpha_i))} q^{(\alpha_{\tau(i)},w_\bullet(\alpha_i))}}_{=: a_i} F_i \Big)K_{w_\bullet(\alpha_i)-\alpha_{\tau(i)}}\\
			&=-a_i T_{w_\bullet}^{-1}\Big(F_i - q_i^{-1} a_i^{-1} T_{w_\bullet}(E_{\tau(i)})K_i^{-1}\Big)K_{w_\bullet(\alpha_i)-\alpha_{\tau(i)}}.
		\end{align*}
		By \cite[Theorem 4.2]{Bao18} the subalgebra $\cB_{\bc,\bs}$ is invariant under $T_{w_\bullet}$. Moreover, $w_\bullet(\alpha_i)-\alpha_{\tau(i)}\in Q^\theta$ and hence $K_{w_\bullet(\alpha_i)-\alpha_{\tau(i)}}\in \cH_{\bullet, \tau}$. Hence, in view of \cite[Proposition 6.2]{Kol14}, we obtain that $\varrho(B_{\tau(i)})\in \cB_{\bc,\bs}$ if and only if $c_i=-q_i^{-1}a_i^{-1}$. We simplify
		\begin{align}\label{eq:condition}
			-q_i^{-1} a_i^{-1}&= c_{\tau(i)}^{-1}
			(-1)^{\rho^\vee(w_\bullet(\alpha_i)-\alpha_i)} q^{\rho(w_\bullet(\alpha_i)-\alpha_i)} q^{-(\alpha_{\tau(i)},w_\bullet(\alpha_i))}.
		\end{align}
		As $w_\bullet(\alpha_i)-\alpha_i\in Q_\bullet=\sum_{i\in I_\bullet}\Z\alpha_i$ we get from $w_\bullet(\rho_\bullet^\vee)=-\rho_\bullet^\vee$ that
		\begin{align*}
			\rho^\vee(w_\bullet(\alpha_i)-\alpha_i)=\langle\rho_\bullet^\vee,w_\bullet(\alpha_i)- \alpha_i\rangle=-\langle 2\rho_\bullet^\vee,\alpha_i\rangle.
		\end{align*}
Similarly, from $w_\bullet(\rho_\bullet)=-\rho_\bullet$ we get that
		\begin{align*}
			\rho(w_\bullet(\alpha_i)-\alpha_i) -(\alpha_{\tau(i)},w_\bullet(\alpha_i)) = -\langle d_i h_i,2\rho_\bullet + w_\bullet(\alpha_{\tau(i)})\rangle.
		\end{align*}
		Inserting this into \eqref{eq:condition} we obtain that $\varrho(B_{\tau(i)})\in \cB_{\bc,\bs}$ if and only if
		\begin{align*}
			c_i = (-1)^{\langle 2\rho_\bullet^\vee,\alpha_i\rangle}q_i^{-\langle h_i,2\rho_\bullet + w_\bullet(\alpha_{\tau(i)})\rangle}c_{\tau(i)}^{-1},
		\end{align*}
		which is exactly the condition given in (i). This proves the equivalence of (i) and (ii) in the case $\bs=\mathbf{0}$.
		
		If $s_i\neq 0$ for some $i\in I_\circ$ then we have $B_i=F_i+c_iE_iK_i^{-1}+s_i K_i^{-1}$ and hence
		\begin{align*}
			\varrho(B_i) &= q_i K_i^{-1} E_i + q_i c_i F_i + s_i K_i^{-1}\\
			&= q_i c_i (F_i + c_i^{-1} q_i^{-2} E_i K_i^{-1} + s_i c_i^{-1} q_i^{-1 } K_i^{-1})  
		\end{align*}
		which equals $q_i c_i B_i$ if and only if $c_i=q_i^{-1}$. This proves the equivalence of (i) and (ii) also in the case $\bs\neq \mathbf{0}$.
	\end{proof}
    \begin{remark}
       In different conventions and for specific parameters, statement (ii) of Proposition \ref{prop:varrho-invariance} was already established in \cite[Section 3]{Let00} for Satake diagrams of finite type. 
    \end{remark}
	\begin{remark}\label{rem:gensatake-novarrho}
		Assume that $(I_\bullet,\tau)$ is a generalized Satake diagram that is not Satake. Recall from condition (iii') in Section \ref{sec:gen-Satake} that in this case there exists $i\in I_\circ$ such that $\langle 2\rho_\bullet^\vee,\alpha_i\rangle$ is an odd integer and $\tau(i)=i$. For this $i\in I_\circ$ the condition from Proposition \ref{prop:varrho-invariance} becomes $c_i^2=- q_i^{-\langle h_i,2\rho_\bullet +\alpha_{\tau(i)}\rangle}$, which has no solution in $\Q(q)$. Hence, there is no choice of parameters for which the $\cB_{\bc,\bs}$ is $\varrho$-invariant if $\Fi=\Q(q)$.
	\end{remark}
    \begin{remark}\label{rem:invvarrho2}
        If $(I_\bullet, \tau)$ is locally finite then there exist parameters $\bc=(c_i)_{i\in I_\circ}\in (\Q(q)^\times)^{I_\circ}$ satisfying the conditions of Proposition \ref{prop:varrho-invariance}.(1), see \cite[Section 3.4]{Bao18}. In type $\mathsf{AIV}$, $n\ge 2$, we only require the condition $c_1c_n=(-1)^n q^{n-1}$, in all other rank one cases the possible values for $c_i$ are given as $\varsigma_i$ in \cite[Table 3]{Bao18}.
    \end{remark}
	Let $\cC_{\varrho}\subset \cC$ and $\cS_{\bc,\varrho}\subset \cS_{\bc}$ denote the sets of parameters satisfying the conditions of Proposition \ref{prop:varrho-invariance} (i).
	\subsection{Semisimplicity of $L(\lambda)$ as a $\cBs$-module}\label{sec:semisimple}
	Let $\A_\infty\subset \Q(q)$ be the ring of rational functions regular at $q=\infty$, that is
	\begin{align*}
		\A_\infty=\{\frac{f}{g}\,:\, f,g\in \Q[q]\text{ coprime, }f\notin q \Q[q]\}.	\end{align*}
	The ring $\A_\infty$ has a maximal ideal generated by $q^{-1}$ and we have
	\begin{align}
		\A_\infty/q^{-1}\A_\infty\cong \Q.
	\end{align}
    The statement of the following proposition for $\Fi=\Q(q)$ is contained in \cite[Corollary 3.2.4]{Wat24a}. We include a proof for the convenience of the reader. The proof for $\Fi=\Q(q)$ has been explained to us by Watanabe, see also \cite[Proposition 2.4.2]{Wat23} for a similar argument in a Hermitian setting.
	\begin{proposition}\label{prop:semisimplicity}
		Let the Cartan datum $(I,\cdot)$ be of finite type, let $\lambda \in X^+$ and assume that $\bc\in \cC_\varrho\cap (\Q(q)^\times)^{I_\circ}$ and $\bs\in \cS_{\bc,\varrho}\cap \Q(q)^{I_\circ}$. Then $L(\lambda)$ is a semisimple $\cB_{\bc,\bs}$-module.
	\end{proposition}
	\begin{proof}
		First consider the case $\Fi=\Q(q)$. Let $M\subset L(\lambda)$ be a semisimple $\cB_{\bc,\bs}$-submodule and define 
		\begin{align*}
			M^\perp=\{ v\in L(\lambda) \,:\, (v,m)=0\, \text{ for all } \,m\in M\}
		\end{align*}
		where $(\, ,\,)$ is the pairing defined by \eqref{eq:bilinear}. By Proposition \ref{prop:varrho-invariance} the complement $M^\perp$ is a $\cB_{\bc,\bs}$-module, indeed
		\begin{align*}
		(xv,m)\stackrel{\eqref{eq:varro-equivariant}}{=}(v,\underbrace{\varrho(x)m}_{\in M})=0\qquad \text{for all\,} v\in M^\perp, m\in M, x\in \cB_{\bc,\bs}.
		\end{align*}
		We claim that $M\cap M^\perp=\{0\}$. Assume that $v\in (M\cap M^\perp)\setminus\{0\}$, that is $(v,v)=0$. After rescaling we can write $v=\sum_{b\in \bB(L(\lambda))}a_b b$ for some $a_b\in \A_\infty$ such that $a_b\notin q^{-1}\A_\infty$ for at least one $b\in \mathbf{B}(L(\lambda))$. By \eqref{eq:bilinform-atinfty} we obtain
		\begin{align*}
			(v,v)=\sum_{\bB(L(\lambda))}a_b^2 \mod q^{-1}\A_\infty
		\end{align*}
		which contradicts $(v,v)=0$. Hence $M\cap M^\perp=\{0\}$ and therefore $L(\lambda)=M\oplus M^\perp.$ This proves the proposition in the case that $\Fi=\Q(q)$. If $\Fi$ is a field extension of $\Q(q)$ then the proposition follows from \eqref{eq:extendscalar-qg}, \eqref{eq:extenscalar-mod}, \cite[{}12.8 Cor 1a)]{Bour05} and $\mathrm{char}(\Fi)=0$.
	\end{proof}
\begin{remark}
    In different conventions, a version of Proposition \ref{prop:semisimplicity} was first proved in \cite[Theorem 3.3]{Let00}. Instead of canonical bases, Letzter uses specialization and the positivity of the bilinear form \eqref{eq:bilinear} in the classical case.
\end{remark}
\begin{remark}
	If $(I_\bullet,\tau)$ is a generalized Satake diagram of finite type which is not Satake, then by Remark \ref{rem:gensatake-novarrho} we cannot apply Proposition \ref{prop:varrho-invariance} to deduce semisimplicity of the $\cB_{\bc,\bs}$-module $L(\lambda)$ for $\lambda\in X^+$. This is not too surprising as the classical analog of $\cBs$ is the universal enveloping algebra of a non-reductive Lie subalgebra of $\mathfrak{g}$, in all but one case, see \cite[Example 2 (ii), p. 105]{RV20}.
\end{remark}
For $\ba\in (\Fi^\times)^{I}$, recall the Hopf algebra automorphism $\Phi_\ba=\Phi_{\varphi_\ba}$ from \eqref{Phia}. Following \cite[{}9.1]{Kol14} we write $\cBs\stackrel{\tilde{H}}{\sim}\uqdt$ if there exists $\ba=(a_i)_{i\in I}\in (\Fi^\times)^{I}$ such that $\Phi_\ba(\cBs)=\uqdt$. In this case $d_i=\varphi_{\ba}(\alpha_i+w_\bullet(\alpha_{\tau(i)}))c_i$ and $t_i=a_is_i$ for all $i\in I_\circ$. If we assume $a_i=1$ for all $i\in I_\bullet$, then we get
\begin{align*}
	d_i=a_ia_{\tau(i)}c_i,\qquad t_i=a_is_i\qquad \text{for all }i\in I_\circ.
\end{align*}
For any $\ba\in (\Fi^\times)^{I}$ and $\lambda \in X^+$ let $L(\lambda)^{\Phi_\ba}$ denote the $\uq$-module with underlying vector space $L(\lambda)$ and action defined by 
\begin{align*}
x\cdot v=\Phi_\ba (x)v\qquad \text{for all }x\in \uq,v\in L(\lambda).
\end{align*}
Note that $L(\lambda)^{\Phi_\ba}$ is isomorphic to $L(\lambda)$ via the $\uq$-module homomorphism mapping the highest weight vector $v_\lambda$ to itself. Hence we obtain the following result.
\begin{lemma}\label{lem:equiv-mod}
Let $\lambda\in X^+$ and let  $L(\lambda)$ be a semisimple $\cBs$-module. Then for each $\ba\in (\Fi^\times)^I$ the highest weight module $L(\lambda)$ is a semisimple $\Phi_{\ba}(\cBs)$-module.
\end{lemma}
Combining Proposition \ref{prop:semisimplicity} and Lemma \ref{lem:equiv-mod} we obtain the following result.
\begin{proposition}\label{prop:semisimplestd}
    Assume that the Cartan datum $(I,\cdot)$ is of finite type. 
	Let $\lambda\in X^+$, let $\bc\in \cC_\varrho\cap \Q(q)^{I_\circ}$ and $\bs\in \cS_{\bc,\varrho}\cap \Q(q)^{I_\circ}$. Assume that $\bd\in (\Fi^\times)^{I_\circ}$ and $\bt\in \Fi^{I_\circ}$ satisfy the following properties:
\begin{enumerate}
	\item If $\tau(i)\neq i$ then $\frac{c_i}{c_{\tau(i)}}=\frac{d_i}{d_{\tau(i)}}$.
	\item If $\tau(i)=i$ then $
	d_i=a_i^2c_i,$ {and} $t_i=a_is_i$
	for some $a_i\in \Fi^\times$. 
\end{enumerate} 
Then $\bd\in \cC$ and $\bt\in \cS_{\bd}$ and $L(\lambda)_\Fi$ is a semisimple $\uqdt$-module.
\end{proposition}
\begin{corollary}\label{cor:semisimplestd}
	Assume that the Cartan datum $(I,\cdot)$ is of finite type and that $(I_\bullet,\tau)$ satisfy $\langle h_i,\theta(\alpha_i)\rangle=0$ for all $i\in I_\circ $ with $\tau(i)\neq i$. Assume moreover that $\Fi$ is closed under taking square roots. Then every $L(\lambda)_\Fi$ for $\lambda\in X^+$ is a semisimple $\cB_{\bd}$-module for all $\bd\in \cC$.
\end{corollary}
\begin{proof}
  In this case, if $\bc\in \cC$ then $c_i=c_{\tau(i)}$ for all $i\in I_0$ and hence condition (i) of Proposition \ref{prop:semisimplestd} is satisfied for all $\bd\in \cC$. Moreover, as $\Fi$ is closed under taking square roots, we can choose $a_i\in \Fi^\times$ such that condition (ii) of the proposition holds for $\bt=\bs=\mathbf{0}$.
\end{proof}
In the sequel we will often make the following assumption.
\begin{assumption}\label{ass:ss}
    The Cartan datum $(I,\cdot)$ is of finite type and the parameters $\bc\in \cC$ and $\bs\in \cS_\bc$ are chosen such that all $L(\lambda)$ for $\lambda\in X^+$ are semisimple $\cB_{\bc,\bs}$-modules. 
\end{assumption}
Propositions \ref{prop:semisimplicity}, \ref{prop:semisimplestd}, Lemma \ref{lem:equiv-mod} and Corollary \ref{cor:semisimplestd} give sufficient conditions for Assumption \ref{ass:ss} to hold. In the following remarks, we discuss examples where Assumption \ref{ass:ss} does not hold.
\begin{remark}
For the split Satake diagram of rank one the QSP-subalgebra $\cBs\subset \uq_q(\mathfrak{sl}_2)$ is generated by a single element
$
B=F+cEK^{-1}+sK^{-1}.
$
By \cite[Theorem 5.2]{Mul99} the element $B$ acts semisimply on finite-dimensional weight $\uq_q(\mathfrak{sl}_2)$-modules if and only if
\begin{align}\label{eq:B-is-diagonal}
	-s^2\neq q c\big(\frac{q^m+q^{-m}}{q-q^{-1}}\big)^2\qquad \text{for all }m\in \N_0.
\end{align}
In particular, there exist values for $s$ such that some $L(\lambda)_\Fi$ are not completely reducible $\cBs$-modules over an algebraically closed field $\Fi$.
\end{remark}
\begin{remark}\label{rem:AKR}
	For the quasi-split Satake diagram of type $\mathsf{AIV}$ it is shown in \cite[Remark 4.3]{Ald17} that the $\uq_q(\mathfrak{sl}_3)$-module $L(\omega_1)$ is not a semisimple $\cB_{\bc}$-module if $\frac{c_1}{c_2}=-q^{-1}$. On the other hand, Proposition \ref{prop:semisimplicity} gives semisimplicity if $c_1c_2=q$. Note that in this case $\theta(\alpha_1)=-\alpha_2$, so the assumptions of Corollary \ref{cor:semisimplestd} do not hold.
\end{remark}
\begin{remark}
  Consider Satake diagrams of type $\mathsf{AIII/IV}$ where $(I, \cdot)$ is of Dynkin type $\mathsf{A}_N$ and $I_\bullet=\{r+1,\dots, N-r\}$. In the case $N=2r$ or $I_\bullet\neq \emptyset$, Hoshino and Watanabe very recently showed that all $L(\lambda)$ for $\lambda\in X^+$ are semisimple $\cB_{\bc}$-modules if and only if 
  \begin{align*}
     \frac{c_r}{c_{N+1-r}}\notin (-1)^{N+1}q^{N+1+2\Z},
  \end{align*}
 see \cite[Proposition 2.5, Theorem 6.1]{HW26}. This generalizes Remark \ref{rem:AKR}. The paper \cite{HW26} also covers the case that $N$ is odd and $I_\bullet=\emptyset$.
\end{remark}
\section{Integrable $\cBs$-modules}\label{sec:intmodule}
The notion of integrability for $\cB_{\bc,\bs}$-modules was introduced by Watanabe in \cite{Wat25}. In this section, we revisit this notion in view of M\"uller and Schneider's diagonalization of the twisted primitive element $B=F+cEK^{-1}+s(K^{-1}-1)$ acting on finite-dimensional $\uq_q(\mathfrak{sl}_2)$-modules, see \cite[Section 4]{Mul99}. This puts us in a position to establish the desired asymptotic stability of the space of intertwiners, see Theorem \ref{thm:asymtotic}. In Theorem \ref{thm:semisimple} we apply asymptotic stability to establish semisimplicity of integrable $\cB_{\bc,\bs}$-modules in finite type.

Throughout the remainder of this paper we will use the notation 
\begin{align*}
I=I_\bullet\sqcup I_1\sqcup I_2\sqcup I_3
\end{align*}
where 
\begin{align*}
I_1&=\{i\in I_\circ\,:\, \tau(i)=i,\, w_\bullet(\alpha_i)=\alpha_i\}\\
I_2&=\{i\in I_\circ\,:\, \tau(i)=i,\, w_\bullet(\alpha_i)\neq\alpha_i\}\\
I_3&=\{i\in I_\circ\,:\, \tau(i)\neq i\}.
\end{align*}
In \cite[Section 2.1]{Kos04} Kostant denotes $I_\bullet$, $I_1$, $I_2\sqcup I_3$, $I_1\sqcup I_2 \sqcup I_3$ by $I_\mathfrak{m}$, $I_s$, $I_{\mathrm{nil} }$, $I_{\mathfrak{n}}$, respectively. 
\subsection{Spherical weights}\label{sec:spherical}
Define $\breve{X}=\{\mu-\theta(\mu)\,:\, \mu \in X\}$ and set $\breve{X}^+=\breve{X}\cap X^+$. The elements of $\breve{X}^+$ are referred to as spherical weights, see Remark \ref{rem:spherical}. 
Let $\overline{\,\cdot\,}: X\to X/ \breve{X}$ denote the quotient map. The perfect pairing $\langle\,,\,\rangle:Y\times X\to \Z$ descends to a pairing between the abelian groups $X_\imath =X/ \breve{X}$ and $Y^\theta$ via
\begin{align}\label{eq:pairingXY-def}
	\langle h,\overline{\lambda}\rangle:=\langle h,\lambda\rangle,\qquad\text{for all }h\in Y^\theta,\lambda \in X.
\end{align}
The pairing \eqref{eq:pairingXY-def} is well-defined as $\langle h,\mu\rangle=0$ for all $h\in Y^\theta$ and $\mu \in \breve{X}$. 
We list some properties of spherical weights.
\begin{lemma}\label{lem:assymweight}
The following two statements hold:
\begin{enumerate}
    \item For all $\mu\in \breve{X}^+$ and $i\in I_1$ we have $\langle h_i,\mu\rangle\in 2\N_0$.
    \item For all $i\in I_\circ$, $N\in \N$ there exists $\mu\in \breve{X}^+$ such that $\langle h_i,\mu\rangle\geq N$.
\end{enumerate}
\end{lemma}
\begin{proof}
(i) Write $\mu=\lambda-\theta(\lambda)$ for some $\lambda\in X$. As $i\in I_1$ we have $\theta(h_i)=-h_i$ and hence
\begin{align*}
    \langle h_i, \mu\rangle&=\langle h_i, \lambda-\theta(\lambda)\rangle=\langle h_i, \lambda\rangle- \langle h_i, \theta(\lambda)\rangle=\langle h_i, \lambda\rangle- \langle \theta(h_i), \lambda\rangle =2\langle h_i, \lambda \rangle \in 2 \N_0.
\end{align*}
(ii) Set $X_\Q=\Q\otimes_\Z X$ and $Y_\Q=\Q\otimes _\Z Y$. The pairing $\langle \,,\rangle: Y\times X\to \Z$ gives rise to a perfect pairing $\langle \,,\rangle_\Q: Y_\Q\times X_\Q\to \Q$. We can extend $\{h_i:i\in I\}$ to a basis $\{h_i:i\in I\}\cup \{d_l: l\in L\}$ of $Y_\Q$ for some finite set $\{d_l: l\in L\}$. Note that the involution $\theta=-w_\bullet\tau$ extends to $X_\Q$ and $Y_\Q$. For all $i\in I$ choose $\varpi_i\in X_\Q$ such that
\begin{align*}
    \langle h_j,\varpi_i\rangle_\Q=\delta_{i,j}\quad \text{and}\quad \langle d_l,\varpi_i\rangle_\Q=0\quad \text{for all }i,j\in I,l\in L.
\end{align*}
Observe that
\begin{align*}
\langle h_j, \varpi_i-\theta(\varpi_i)\rangle_\Q
&=\langle h_j, \varpi_i\rangle_\Q +\langle w_\bullet h_{\tau(j)},\varpi_i\rangle_\Q=\langle h_j, \varpi_i+\varpi_{\tau(i)}\rangle_\Q \quad \text{for all } j\in I.
\end{align*}
Multiplying $\varpi_i-\theta(\varpi_i)$ by a suitable positive integer, we obtain an element $\mu\in \breve{X}^+$ with the desired property.
\end{proof}
Recall that $h_i\in Y^\theta$ for all $i\in I_\bullet$ and define $X_\imath^{\bullet,+}=\{\gamma\in X_\imath:\langle h_i,\gamma\rangle\ge 0 \text{ for all } i\in I_\bullet\}$. Lemma \ref{lem:assymweight} implies in particular that the map
\begin{align}\label{eq:Xi-lift}
    X^+\rightarrow X_\imath^{\bullet,+}, \qquad \lambda \mapsto \overline{\lambda}
\end{align}
is surjective.
\subsection{The diagonalization of $B$ on finite-dimensional $\uq_q(\mathfrak{sl}_2)$-modules}
For the convenience of the reader, we recall the decomposition of finite-dimensional $\uq_q(\mathfrak{sl}_2)$-modules into eigenspaces for the element
$
	B=F+cEK^{-1}+sK^{-1}
$
where $c$ and $s$ satisfy the conditions \eqref{eq:B-is-diagonal} and $\sqrt{s^2(q-q^{-1})^2+4qc}\in \Fi$.  For any $l\in \N_0$ define a character $\chi_l=\chi_{l,c,s,q}$ on the polynomial ring $\Fi[B]$ by
\begin{align}\label{eq:character-def}
	\chi_l(B)=\frac{q^l-q^{-l}}{2}\sqrt{s^2+\frac{4qc}{(q-q^{-1})^2}}+\frac{s}{2}(q^l+q^{-l}).
\end{align}
For any $i\in I_1$, we write $\chi_{l,i}=\chi_{l,c_i,s_i,q_i}$.
\begin{lemma}\label{lem:diagonalizable}{\upshape \cite[Proposition 4.2, Theorem 4.4]{Mul99}}
Assume that $-s^2\neq q c\big(\frac{q^m+q^{-m}}{q-q^{-1}}\big)^2$ for all $m\in \N_0$ and that $\sqrt{s^2(q-q^{-1})^2+4qc}\in \Fi$. Then for any $n\in \N_0$ the action of $B$ on the $\uq_q(\mathfrak{sl}_2)$-module $L(n)$
is diagonalizable with $n+1$ eigenvalues
\begin{align*}
	\chi_l(B)\qquad \text{for }l\in \{-n,-n+2,\dots n-2,n\}.
\end{align*}
\end{lemma}
\begin{remark}
   The matrix $M_n$ in \cite[p.~177]{Mul99} is the transpose of the matrix that represents the action of the element $x=\alpha(K^{-1}-1) + \beta q^{-2} E K^{-1} +\gamma F$ on the $(n+1)$-dimensional $\uq_q(\mathfrak{sl}_2)$-module $L(n)$. Hence, the correspondence between the parameters $\alpha, \beta, \gamma$ in \cite[Proposition 4.2]{Mul99} and $s,c$ is given by $\alpha=s$, $\beta=q^2c$, $\gamma=1$. 
\end{remark}
\begin{lemma}\label{lem:spectrum}
Assume that $\sqrt{s^2(q-q^{-1})^2+4qc}\in\Fi$ and that $-s^2\neq q c\big(\frac{q^m+q^{-m}}{q-q^{-1}}\big)^2$ for all $m\in \N_0$. Then the following hold.
\begin{enumerate}
    \item All the values $\chi_l(B)$ for $l\in p+2\Z$ are pairwise distinct for a fixed $p=0,1$. 
    \item If $-s^2\neq q c\big(\frac{q^m+q^{-m}}{q-q^{-1}}\big)^2$ for all $m\in \N_0/2$, then all the values $\chi_l(B)$ for $l\in \Z$ are pairwise distinct.
\end{enumerate}
\end{lemma}
\begin{proof}
Let $R=\sqrt{s^2+\frac{4qc}{(q-q^{-1})^2}}$. Assume that
$\chi_l(B)=\chi_k(B)$ for some $k,l\in\Z$. By Equation
\eqref{eq:character-def}, we have
\begin{align*}
0=\chi_l(B)-\chi_k(B)
=\frac{(q^l-q^k)(R+s)-(q^{-l}-q^{-k})(R-s)}{2}
=\frac{q^l-q^k}{2}\bigl(R+s-q^{-l-k}(s-R)\bigr).
\end{align*}
Let us suppose that $l\neq k$. Then $q^l\neq q^k$, so
\begin{equation}\label{eq:s-r}
    s-R=q^{l+k}(R+s).
\end{equation}
Adding $R+s$ in Equation \eqref{eq:s-r} gives $2s=(R+s)(1+q^{l+k})$.
Multiplying Equation \eqref{eq:s-r} by $R+s$ gives
$
s^2-R^2=q^{l+k}(R+s)^2.$
Combining these two relations yields
\begin{align}\label{eq:excluded}
4s^2
&=(R+s)^2(1+q^{l+k})^2\nonumber\\\nonumber
&=(s^2-R^2)\bigl(q^{-(l+k)/2}+q^{(l+k)/2}\bigr)^2\\
&=-\frac{4qc}{(q-q^{-1})^2}
  \bigl(q^{-(l+k)/2}+q^{(l+k)/2}\bigr)^2.
\end{align}
The equality of Equation \eqref{eq:excluded} is excluded in the setting of $(i)$ as then $k+l\in 2\Z$. Moreover, the equality from Equation \eqref{eq:excluded} is excluded for all $k,l\in \Z$ in part $(ii)$.
\end{proof}
\begin{remark}
Let $s=\sqrt{-1}\frac{q^{1/2}+q^{-1/2}}{q-q^{-1}}$. Then $s$ does not satisfy the assumption of Lemma \ref{lem:spectrum} (ii), but it satisfies the assumption of Lemma \ref{lem:diagonalizable}. This value occurs in the evaluation of non-specializable characters of $\cB$, see \cite[Example 7.13]{Let00}. Moreover, the eigenvalues $\sqrt{-1}\frac{q^{1/2+m}+q^{-1/2-m}}{q-q^{-1}}$ for $m\in \N_0$,
of the generators $B_i$ acting on nonstandard modules as discussed in \cite[Theorem 5.9]{Wenzl20}, are precisely the values that do not satisfy the assumption of Lemma \ref{lem:spectrum}. 
The phenomenon also occurs in \cite{Str26}, where these are the eigenvalues of the unique $B_i$ with $i\in I_1$ mentioned there acting on the exceptional modules, see \cite[Remark 4.28]{Str26}.
These parameter values are also discussed in \cite[p. 184]{Mul99}.
\end{remark}
\subsection{Integrable $\cB$-modules}\label{sec:intgrable} 
To unify notation we write $B_j=F_j$ for $j\in I_\bullet$. Moreover, for the remainder of Section \ref{sec:intmodule} we write $\cB=\cBs$ for $\bc\in \cC$ and $\bs\in \cS_\bc$. We recall the notion of a $X_\imath$-weight module from \cite[Definition {3.3.2}]{Wat23}, see also \cite[p.~1122]{Bao18}.
\begin{definition}[Weight module]\label{def:weightmod}
	A $\cB$-module $V$ is called an $X_\imath$-\emph{weight module} if 
	\[V=\bigoplus_{\gamma \in X_\imath}V_\gamma\]
	with \emph{weight spaces} $V_\gamma\subset \{v\in V\,:\, K_h v=q^{\langle h,\gamma\rangle}v\,\text{ for all } h\in Y^\theta\}$ such that
	\[E_i V_\gamma\subset V_{\gamma+\overline{\alpha_i}},\qquad \text{and}\qquad B_jV_\gamma\subset V_{\gamma-\overline{\alpha_j}},\qquad \text{for all } \gamma\in X_\imath, i\in I_\bullet, j\in I.\]
    For any $X_\imath$-weight modules $V, W$ we write $\Hom_{\cB,X_\imath}(V,W)$ to denote the set of $\cB$-module homomorphisms $f:V\rightarrow W$ such that $f(V_\gamma)\subseteq W_\gamma$ for all $\gamma\in X_\imath$.
\end{definition}
\begin{example}\label{eg:U-mod-integrable}
Let $V=\bigoplus_{\mu\in X}V_\mu$ be a weight $\uq$-module. Then $V$ is canonically an $X_\imath$-weight module via
\begin{align*}
	V=\bigoplus_{\gamma\in X_\imath}V_\gamma,\qquad \text{where}\qquad V_\gamma=\bigoplus_{\mu\in X,\, \overline{\mu}=\gamma}V_\mu.
	\end{align*}
\end{example}
We recall some elements in $\cB$ that were formulated by \cite[{}4.1.1]{Wat25} and that generalize the $\imath$divided powers from \cite{a-BW18a}, \cite{a-CLW21} to the general non-standard case. 
As a preparation we set for all $i\in I_1$ and $l\in \N_0$
\begin{align}\label{eq:projection-def}
P_{i,l}=P_{i,l}^{c_i,s_i}=\begin{cases}
    B_i^2-(q_i^l+q_i^{-l})s_iB_i+s_i^2-[l]_i^2c_iq_i&\text{if }l\neq 0,\\
    B_i-s_i&\text{if }l= 0
\end{cases}\qquad 
\end{align}
where $[l]_i=\frac{q_i^l-q_i^{-l}}{q_i-q_i^{-1}}$.
\begin{definition}[Modified powers]\label{def-modifiedpowers}
	For $i\in I_\circ$ and $\lambda \in X$ with $\langle h_i,\lambda\rangle\geq0$ the \emph{modified power $q_{\lambda,i}(B_i)$} is the polynomial in $B_i$ defined by
	\begin{align*}
	q_{\lambda,i}(B_i)=\begin{cases}
	B_i^{\langle h_i,\lambda\rangle+1}&\text{if }i\in I_2\sqcup I_3,\\
    P_{i,\langle h_i,\lambda\rangle}P_{i,\langle h_i,\lambda\rangle-2}\dots P_{i,2} P_{i,0}&\text{if }i\in I_1\text{ and }\langle h_i,\lambda\rangle\equiv 0\mod 2,\\
    P_{i,\langle h_i,\lambda\rangle}P_{i,\langle h_i,\lambda\rangle-2}\dots P_{i,3} P_{i,1}&\text{if }i\in I_1\text{ and }\langle h_i,\lambda\rangle\equiv 1\mod 2.\\
	\end{cases}
	\end{align*}
\end{definition}
\begin{remark} 
  For all $i\in I_\circ$ and $s_i=0$ the classical limit of the modified powers $q_{\lambda,i}(B_i)$ was introduced with the same notation by Kostant in \cite[{}1.10]{Kos04}, see also Section \ref{sec:mult-classical}.
\end{remark}
\begin{remark}\label{rem-modifiedcomparedtowat}
    The modified powers $q_{\lambda,i}(B_i)$ are particular cases of Watanabe's elements $\mathfrak{B}_{i,\overline{\lambda}}^{(\langle h_i,\lambda\rangle +1)}$ in \cite[{}4.1.1, 4.1.2, 4.1.3]{Wat25}. The element $\mathfrak{B}_{i,\overline{\lambda}}^{(\langle h_i,\lambda\rangle +1)}$ is obtained by multiplying the  modified power $q_{\lambda,i}(B_i)$ by a scalar and an idempotent.
\end{remark}
\begin{remark}\label{rem:field-cointains-sqrt}
	If $i\in I_1$ and $\sqrt{s_i(q_i-q_i)^2+4q_ic_i}\in \Fi$ then 
    \begin{align*}P_{i,l}=B_i^2-(q_i^l+q_i^{-l})s_iB_i+s_i^2-[l]_i^2c_i=(B_i-\chi_l(B_i))(B_i-\chi_{-l}(B_i)) \qquad \mbox{for $l\neq 0$,}\end{align*}
so that
\begin{align*}
    q_{\lambda,i}(B_i)=(B_{i}-\chi_{-\langle h_i , \lambda\rangle}(B_i))(B_i-\chi_{-\langle h_i , \lambda\rangle+2}(B_i))\dots (B_i-\chi_{\langle h_i , \lambda\rangle-2}(B_i))(B_{i}-\chi_{\langle h_i , \lambda\rangle}(B_i)).
\end{align*}
In any case, if $i\in I_1$ then $q_{\lambda,i}(B_i)$ is the characteristic polynomial of $B_i$ acting on the simple $\langle h_i,\lambda\rangle+1$-dimensional weight $\uq_{q_i}(\mathfrak{sl}_2)$-module, see Lemma \ref{lem:diagonalizable}. Note that by \cite[Proposition 4.2]{Mul99} the assumption $-s^2\neq q c\big(\frac{q^m+q^{-m}}{q-q^{-1}}\big)^2$ for all $m\in \N_0$ is not required for this fact.
\end{remark}
By \cite[Propositions 4.1.1, 4.1.3, 4.1.5]{Wat25} for any $\lambda \in X^+$ we have
\begin{align}\label{eq:annil-verma}
	q_{\lambda,i}(B_i)m_\lambda= F_i^{\langle h_i,\lambda\rangle +1}m_\lambda\qquad \text{for all }i\in I_\circ
\end{align}
where $m_\lambda \in M(\lambda)$ denotes the highest weight vector. 
As a consequence, the statement of \cite[Proposition 3.4.3]{Wat24a} can be extended to general parameters. We indicate the proof for the convenience of the reader.
\begin{proposition}\label{prop:presentation}
	Let $\lambda \in X^+$. Then, as a $\cB$-module, the highest weight module $L(\lambda)$ is isomorphic to
	\begin{align*}
		M(\lambda)/ \sum_{i\in I_\circ} \cB q_{\lambda,i}(B_i)m_\lambda+ \sum_{j\in I_\bullet} \cB F_j^{\langle h_i,\lambda\rangle +1}m_\lambda.
	\end{align*}
\end{proposition}
\begin{proof}
	Any Verma module for $\uq$ is generated as a $\cB$-module by the highest weight vector. As $L(\lambda)$ is the quotient of $M(\lambda)$ by its Verma submodules generated by $ F_i^{\langle h_i,\lambda\rangle +1}m_\lambda$ for all $i\in I$, the result follows from \eqref{eq:annil-verma}.
\end{proof}
\begin{remark}\label{rem:spherical}
    If $\lambda\in \breve{X}^+$ and $V=\Fi v$ is the trivial $\cB$-module then $q_{\lambda,i}(B_i)v=0$ for all $i\in I_1$, as $q_{\lambda,i}(B_i)$ has a factor $B_i-s_i$. Hence, Proposition \ref{prop:presentation} implies that $\dim \big(\Hom_\cB(L(\lambda),V)\big)=1$. This result also follows from \cite[Proposition 3.4.6]{Wat24a} for $\mu=0$. Hence, if $\lambda\in \breve{X}^+$ and $L(\lambda)$ is a semisimple $\cB$-module then the space of invariants
    \begin{align*}
        L(\lambda)^{\cB}=\{v\in L(\lambda)\,:\, xv=\epsilon(x)v\,\text{ for all  }x\in \cB\}
    \end{align*}
    is one dimensional. 
\end{remark}
\begin{remark}\label{rem-nosemisimpleinf}
If $0\neq \lambda\in X^+$ and $L(\lambda)$ contains a nonzero $\cB$-invariant vector then $L(\lambda)$ contains a lowest weight vector. Indeed, write $v=\sum_{\mu\in X} v_\mu$ for weight vectors $v_\mu\in L(\lambda)_\mu$. Now choose $\nu$ minimal such that $v_\nu\neq 0$. Then
\begin{align*}
    s_iv= \epsilon(B_i)v=B_iv=F_iv_\nu+\mathrm{h.o.t.}
\end{align*}
for all $i\in I$, where $\mathrm{h.o.t.}\in \bigoplus_{\mu\neq \nu-\alpha_i} L(\lambda)_\mu$. Then $F_i v_\nu=0$ for all $i\in I$ and $v_\nu$ is a lowest weight vector. In particular, the Cartan datum contains a component of finite type. Hence if the Cartan datum $(I,\cdot)$ is of irreducible infinite type, then Remark \ref{rem:spherical} implies that $L(\lambda)$ for $\lambda\in \breve{X}^+$ is not semisimple as a $\cB$-module.
\end{remark}
\begin{definition}[Integrable module]\label{def:integrable}
An $X_\imath$-weight module $V$ is called \emph{integrable} if it satisfies the following two properties:
\begin{enumerate}
  \item For all $v\in V$, $j\in I_\bullet$ there exist $a_j,b_j\in \N$ such that $E_j^{a_j}v=0=F_j^{b_j}v$.
  \item For all $\gamma\in X_\imath$, $i\in I_\circ$ there exists $\lambda\in X$ such that $\overline{\lambda}=\gamma$, $\langle h_i,\lambda\rangle \ge 0$ and $q_{\lambda,i}(B_i)V_\gamma{=}0$.
\end{enumerate}  
\end{definition}
\begin{remark}\label{rem:watint}
	The notion of integrability for $X_\imath$-weight modules was first defined by Watanabe in \cite[Definition 3.3.4]{Wat25}. By \cite[Corollary 4.2.7, Proposition 4.2.8]{Wat25} that definition is nearly equivalent to Definition \ref{def:integrable}, except that Property (ii) is replaced by the weaker property that for every $v\in V_\gamma$ and for each $i\in I_\circ$ there exists $N_i\in \N$ such that the element $\mathfrak{B}_{i,\gamma}^{(N_i)}$ from Remark \ref{rem-modifiedcomparedtowat} satisfies $\mathfrak{B}_{i,\gamma}^{(N_i)}v=0$, see property (ii) in Section \ref{sec:intro-integrable}. In view of Remark \ref{rem-modifiedcomparedtowat}, if $V$ has infinite-dimensional weight spaces then Definition \ref{def:integrable} may be slightly more restrictive. We need the stronger property  $\mathfrak{B}_{i,\gamma}^{(N_i)}V_\gamma=\{0\}$ in the proof of Theorem \ref{thm:stability}.
\end{remark}
\begin{remark}
  Lemma \ref{lem:assymweight} implies that for any $\gamma\in X_\imath$ there exists $\lambda\in X$ such that $\overline{\lambda}=\gamma$ and $\langle h_i,\lambda\rangle \ge 0$ for all $i\in I_\circ$.
\end{remark}
\begin{remark}
    It was shown in \cite[Proposition 4.3.2]{Wat25} that any integrable $\uq$-module is integrable as a $\cB$-module. In particular, the $\uq$-modules $L(\lambda)$ for $\lambda\in X^+$ are integrable as $\cB$-modules.
\end{remark}

\subsection{Asymptotic stability of intertwiners}\label{sec:stability}
The presentation of  $L(\lambda)$ given in Proposition \ref{prop:presentation}  suggests the study of vectors in an arbitrary $X_\imath$-weight module $V$, which satisfy the same relations as the highest weight vector of $L(\lambda)$.
\begin{definition}[Integrable vector]\label{def:integrable-vector}
	Let $V$ be a $X_\imath$-weight module and $\lambda \in X^+$. A vector $v\in V_{\overline{\lambda}}$ is called \emph{$\lambda$-integrable} if 
	\begin{align}\label{eq:lambdaintegrable}
	E_jv=0,\qquad F_j^{\langle h_j,\lambda\rangle +1 }v=0,\qquad q_{\lambda,i}(B_i)v=0
    \qquad \mbox{for all $j\in I_\bullet$, $i\in I_\circ$.}
	\end{align}
	 We write $\mathrm{Int}(V,\lambda)$ for the vector space of $\lambda$-integrable vectors in $V$.
\end{definition}
\begin{proposition}\label{prop:spaceofintertwiner}
	Let $V$ be a $X_\imath$-weight module and $\lambda\in X^+$. Then the map 
	\begin{align*}
	\pi: \Hom _{\cB, X_\imath}(L(\lambda),V)\to \mathrm{Int}(V,\lambda),\qquad f\mapsto f(v_\lambda)
	\end{align*}
	is an isomorphism of vector spaces. 
\end{proposition}
\begin{proof}
	Let $f\in \Hom _{\cB, X_\imath}(L(\lambda),V)$. Then Proposition \ref{prop:presentation} implies that $f(v_\lambda)\in \mathrm{Int}(V,\lambda)$. Conversely, for all $m\in \mathrm{Int}(V,\lambda)$ the $\cB$-module homomorphism 
    \begin{align*}
    f:L(\lambda)\to V,\qquad xv_\lambda\mapsto xm\qquad \text{for all }x\in\cB
    \end{align*} 
    is well-defined by Proposition \ref{prop:presentation}, as $L(\lambda)=\cB v_\lambda$. 
    Moreover, by construction, $f(L(\lambda)_\gamma)\subset V_\gamma$ for all $\gamma\in X_\imath$.
    This defines mutually inverse linear maps between $\Hom_{\cB, X_\imath}(L(\lambda),V)$ and $\mathrm{Int}(V,\lambda).$
\end{proof}
\begin{remark}
   Let $V$ and $W$ be integrable $\cB$-modules. We will see in Theorem \ref{thm:uniquegrading} that $\Hom_{\cB,X_\imath}(V,W)=\Hom_\cB(V,W)$ if the Cartan datum $(I,\cdot)$ is of finite type. 
\end{remark}
The description of $\Hom_{\cB,X_\imath}(L(\lambda),V)$ given in Proposition \ref{prop:spaceofintertwiner} allows us to show asymptotic stability of this space of intertwiners.
For any $X_\imath$-weight module $V$ and $\gamma\in X_\imath$ we define 
\begin{align}\label{eq:highest-weight}
    \hw (V,\gamma)=\{v\in V_\gamma: E_iv=0\text{ for all }i\in I_\bullet\}.
\end{align}
\begin{theorem}\label{thm:asymtotic}
    Let $V$ be an integrable $\cB$-module and let $\lambda\in X^+$. Then the following hold:
    \begin{enumerate}
      \item For all $\mu \in \breve{X}^+$ we have 
         \begin{align}\label{eq:asymptotic-bound}
            \dim \big(\Hom_{\cB,X_\imath}(L(\lambda),V)\big)\leq \dim \big(\Hom_{\cB,X_\imath}(L(\lambda+\mu),V)\big)\leq \dim \big(\hw(V,\overline{\lambda})\big).
        \end{align}
    \item If  $q_{\lambda+\mu,i}(B_i)V_{\overline{\lambda}}=\{0\}$ for some $\mu\in \breve{X}^+$ and all $i\in I_\circ$, then
        \begin{align}\label{eq:max}
            \dim\big(\Hom_{\cB,X_\imath}(L(\lambda+\mu),V)\big)= \dim \big(\hw(V,\overline{\lambda})\big).
        \end{align}
      \item For each $\lambda\in X^+$ there exists $\mu\in \breve{X}^+$ such that $q_{\lambda+\mu,i}(B_i)V_{\overline{\lambda}}=\{0\}$ for all $i\in I_\circ$ and hence Equation \eqref{eq:max} holds.
    \end{enumerate}
\end{theorem}
\begin{proof}
It follows from Definition \ref{def-modifiedpowers} and Lemma \ref{lem:assymweight}.(i) that $q_{\lambda,i}(B_i)$ is a factor of $q_{\lambda+\mu,i}(B_i)$ for each $i\in I_\circ$, $\mu\in \breve{X}^+$. Hence 
\begin{align*}
    \Int(V,\lambda)\subset \Int (V,\lambda+\mu)\subset \hw(V,\overline{\lambda}).
\end{align*}
 Thus Proposition \ref{prop:spaceofintertwiner} implies the first statement of the theorem. 
 
 If $\mu\in \breve{X}^+$ satisfies $q_{\lambda+\mu,i}(B_i)V_{\overline{\lambda}}=\{0\}$ for all $i\in I_\circ$, then $\Int (V,\lambda+\mu)= \hw(V,\overline{\lambda})$ so that part (ii) follows from Proposition \ref{prop:spaceofintertwiner}.

 Finally, by the definition of integrability, for each $i\in I_\circ$ there exists $\lambda_i\in X$ with $\overline{\lambda_i}=\overline{\lambda}$ and $\langle h_i,\lambda_i\rangle \ge 0$ such that $q_{\lambda_i,i}(B_i)V_{\overline{\lambda}}=0$. As $\lambda-\lambda_i\in \breve{X}$, Lemma \ref{lem:assymweight} implies that there exists $\mu\in \breve{X}^+$ such that
 \begin{align*}
    \langle h_i,\lambda + \mu \rangle \ge \langle h_i,\lambda_i\rangle \qquad \text{for all } i\in I_\circ.
 \end{align*}
 Then $q_{\lambda_i,i}(B_i)$ divides $q_{\lambda+\mu,i}(B_i)$ for all $i\in I_\circ$ and hence $q_{\lambda+\mu,i}(B_i) V_{\overline{\lambda}}=\{0\}$. Now part (ii) of the theorem implies part (iii).
\end{proof}
\begin{remark}\label{rem:stability}
  Let $V$ be an integrable $\cB$-module, $\lambda\in X^+$ and let $\mu\in \breve{X}^+$ be as in Theorem \ref{thm:asymtotic} (iii). Then the inequality \eqref{eq:asymptotic-bound} implies that
  \begin{align*}
      \dim (\Hom_{\cB,X_\imath}(L(\lambda+\mu),V)) =\dim (\Hom_{\cB,X_\imath}(L(\lambda+\mu+\nu),V) \qquad \mbox{for all $\nu\in \breve{X}^+$.}
  \end{align*}
  This expresses the desired asymptotic stability.
\end{remark}
The proof of the following theorem is inspired by the proof of \cite[Proposition 4.3.1]{Wat25}.
\begin{theorem}\label{thm:stability}
Let $V$ be a nonzero integrable $\cB$-module. Then there exists $\lambda\in X^+$ such that 
\begin{align*}
0\neq \dim (\Hom_{\cB,X_\imath}(L(\lambda),V))=\dim (\hw(V,\overline{\lambda})).
\end{align*}
\end{theorem}
\begin{proof}
    Let $v\in V_\nu$ be an $X_\imath$-weight vector. Set $\uq_\bullet^+=\cH_{\bullet,\tau}\cap \uq^+$. As $I_\bullet$ is of finite type $\uq^+_\bullet v$ is finite-dimensional. Moreover, as $\uq^+_\bullet v$ is $X_\imath$-graded there exists a nonzero homogeneous element $w\in \uq^+_\bullet v$ of weight $\gamma\in X_\imath$ such that $E_iw=0$ for all $i\in I_\bullet$. 
    By construction we have $w\in V_\gamma$ for some $\gamma\in X_\imath$ such that $\langle h_j,\gamma\rangle\ge 0$ for all $j\in I_\bullet$. Hence the surjection \eqref{eq:Xi-lift} and
    Lemma \ref{lem:assymweight} imply that there exists $\lambda\in X^+$ such that $\overline{\lambda}=\gamma$ and $q_{\lambda,i}(B_i)V_\gamma=\{0\}$ for all $i\in I_\circ$. By Definition \ref{def:integrable-vector} the vector $w$ is $\lambda$-integrable. Theorem \ref{thm:asymtotic} now implies that $\dim (\Hom_{\cB,X_\imath}(L(\lambda),V))=\dim (\hw(V,\overline{\lambda}))$. Moreover, $0\neq w \in \mathrm{Int}(V,\lambda)$ and hence $\Hom_{\cB,X_\imath}(L(\lambda),V)\neq \{0\}$.
\end{proof}
Recall Assumption \ref{ass:ss}. Combining Proposition \ref{prop:spaceofintertwiner} and Theorems \ref{thm:asymtotic}, \ref{thm:stability} we show that every integrable $\cB$-module is semisimple.
\begin{theorem}\label{thm:semisimple}
If Assumption \ref{ass:ss} holds, then every integrable $\cB$-module is isomorphic to a direct sum of simple $\cB$-modules.
\end{theorem}
\begin{proof}
  Let $V$ be an integrable $\cB$-module. Property (i) in Definition \ref{def:integrable} implies that $V=\bigoplus_{\ell\in \cL}V_\ell$ is a direct sum of finite-dimensional, simple $\cH_{\bullet, \tau}$-modules $V_\ell$. Moreover, we can choose the $\cH_{\bullet, \tau}$-submodules $V_\ell$ such that their highest weight vectors $v_\ell\in V_\ell$ are $X_\imath$-weight vectors of some weight $\gamma_\ell\in X_\imath$. By the surjectivity of the map \eqref{eq:Xi-lift} there exists $\lambda_\ell\in X^+$ with $\overline{\lambda_\ell}=\gamma_\ell$. Moreover, by Theorem \ref{thm:asymtotic}.(iii) we may assume that $q_{\lambda_\ell,i}(B_i) V_{\gamma_\ell}=\{0\}$ for all $i\in I_0$. Hence, $v_\ell\in \Int(V,\lambda_\ell)$ and Proposition \ref{prop:spaceofintertwiner} implies that there exists $f_\ell\in \Hom_{\cB,X_\imath}(L(\lambda_\ell),V)$ such that $f_\ell(v_{\lambda_\ell})=v_\ell$. By construction, the map
  \begin{align*}
     f:\bigoplus_{\ell\in \cL}L(\lambda_\ell) \rightarrow V
  \end{align*}
  given by $f|_{L(\lambda_\ell)}=f_\ell$ is a surjective homomorphism of $\cB$-modules. By Assumption \ref{ass:ss} the domain of $f$ is a semisimple $\cB$-module, hence, so is its image $V$. 
\end{proof}
\begin{remark}
   For QSP-subalgebras of type BII, a proof of Theorem \ref{thm:semisimple} based on Watanabe's initial definition of integrability \cite[Definition 3.3.4]{Wat25} first became clear to one of the authors in a conversation with Xinyang Liu. The statement of Theorem \ref{thm:semisimple} seems not to be explicitly made in \cite{Wat25}.
\end{remark}
\section{Integrable modules in finite type}\label{sec:fintype}
We aim to study branching rules, which requires us to assume semisimplicity of the highest weight $\uq$-modules $L(\lambda)$, $\lambda\in X^+$, as $\cB$-modules. In view of Remark \ref{rem-nosemisimpleinf}, for the remainder of the paper, we restrict to the case that the Cartan datum $(I,\cdot)$ is of finite type. Throughout this section we assume that Assumption \ref{ass:ss} holds. Moreover, in view of Remark \ref{rem:gensatake-novarrho}, we assume that $(I_\bullet,\tau)$ is a Satake diagram. To describe the structure of $Y^\theta$ and $X_\imath$, we furthermore assume that the root datum is simply connected, that is to say $Y=\mathrm{span}_\Z\{h_i:i\in I\}$ and $X=\Hom (Y,\Z)$ with the canonical pairing; see \cite[{}2.2.2]{Lus10}. For all $i\in I$, let $\varpi_i\in X$ denote the corresponding fundamental weight defined by $\langle h_j,\varpi_i\rangle=\delta_{i,j}$ for all $j\in I$.

Following \cite[(5.11)]{Kol14} we set
\begin{align}\label{eq:Sdef2}
    \cS=\{\bs\in \Fi^{I_\circ}\,:\, s_i\neq 0\implies\,i\in I_1\text{ and }a_{ji}\in 2\Z\,\text{ for all }j\in I_1\}.
\end{align}
By \cite[Theorem 7.1]{Kol14} we have $\cS\subset \cS_{\bc}$ for all $\bc\in \cC$. 
\subsection{The structure of $X_\imath$ and grading preserving projections}
Recall the pairing $\langle \,,\,\rangle:Y^\theta\times X_\imath\to \Z$ introduced in \eqref{eq:pairingXY-def}. We recall the description of $X_\imath$ from \cite{Wat24a} and describe its pairing with $Y^\theta$.
\begin{lemma}\label{lem:perfectpairing}
    We have 
    \begin{align*}
        X_\imath=\Z[\varpi_i\,:\, i\in I_\bullet]\oplus \Z[\varpi_i\,:\, i\in I_3]/\Z[\varpi_i+\varpi_{\tau(i)}\,:\, i\in I_3]\oplus \Z[\varpi_i\,:\, i\in I_1]/\Z[2\varpi_i\,:\, i\in I_1].
    \end{align*}
    Moreover, the $\Z$-modules $Y^\theta$ and 
    \begin{align*}
        X_\imath^{\mathrm{TF}}:=\Z[\varpi_i\,:\, i\in I_\bullet]\oplus \Z[\varpi_i\,:\, i\in I_3]/\Z[\varpi_i+\varpi_{\tau(i)}\,:\, i\in I_3]
    \end{align*}
    are perfectly paired.
\end{lemma}
\begin{proof}
    The first statement is established in the proof of \cite[Lemma 4.2.1]{Wat24a}. The second statement follows from the fact that $Y^\theta$ is the free abelian group generated by $\{h_i,h_j-h_{\tau(j)}\,:\, i\in I_\bullet,j\in I_3\}$.
\end{proof}
\begin{remark}
    The $\Z$-module $X_\imath^{\mathrm{TF}}$ is the torsion free part of $X_\imath$.
\end{remark}
Recall the operators $P_{i,l}$ defined by \eqref{eq:projection-def} for $i\in I_1$ and $l\in \Z$.
\begin{lemma}\label{lem-projweightinv}
    Let $\bc\in \cC$ and $\bs\in \cS$ and let $V$ be an $X_\imath$-weight $\cBs$-module. Then for all $i\in I_1$, $l\in \N_0$ and $\gamma\in X_\imath$, the operator $P_{i,l}^{1+\delta_{l,0}}$ satisfies $P_{i,l}^{1+\delta_{l,0}}V_\gamma\subset V_\gamma$.
\end{lemma}
\begin{proof}
Note that $P^{1+\delta_{l,0}}_{i,l}=B_i^2-(q_i^l+q_i^{-l})s_iB_i+s_i^2-[l]_i^2c_iq_i$.
    If $s_i=0$ then $P_{i,l}^{1+\delta_{l,0}}=B_i^2-[l]_i^2c_iq_i$. In this case, as $i\in I_1$ we have $B_i^2V_\gamma\subset V_{\gamma-2\overline{\alpha_i}}=V_\gamma$ and we obtain $P_{i,l}^{1+\delta_{l,0}}V_\gamma\subset V_\gamma$. If $i\in I_1$ and $s_i\neq0$ then it remains to show that $B_i V_\gamma\subset V_\gamma$ for all $\gamma\in X_\imath$. By definition of $I_1$ we have $\langle h,\alpha_i\rangle=0$ for all $h\in Y^\theta$. Hence $B_i$ does not change the $X_\imath^{\mathrm{TF}}$ component of $\gamma$. The element $B_i$ also leaves the torsion component of $\gamma$ invariant by definition of the parameter set $\cS$ in \eqref{eq:Sdef2}.
\end{proof}
\begin{remark}
    The proof of Lemma \ref{lem-projweightinv} crucially relies on the properties of the parameter set $\cS$. Whenever $\bs\notin \cS$ the operator $P_{i,l}^{1+\delta_{l,0}}$ does not preserve the $X_\imath$-grading.
\end{remark}
For the rest of the paper, we make the following assumption
which allows us to apply Lemma \ref{lem:diagonalizable} and Lemma \ref{lem:spectrum} (ii).
\begin{assumption}\label{asum:diagonal2}
The parameters $\bc\in \cC$ and $\bs\in \cS$ for the QSP-subalgebra $\cBs$ satisfy 
\begin{align*}
		\sqrt{s_i^2(q_i-q_i^{-1})^2+4q_ic_i}\in \Fi\qquad \text{and}\qquad-s_i^2\neq q_i c_i\big(\frac{q_i^m+q_i^{-m}}{q_i-q_i^{-1}}\big)^2\qquad \text{for all }m\in \N_0/2, i\in I_1.
	\end{align*}
\end{assumption}
Let $V$ be a weight $\uq$-module and let $i\in I_1$. We define 
\begin{align}
    V_{i,0}&=\mathrm{span}\{v\in V: K_iv=q_i^av,\,\text{where }a\in 2\Z\},\label{eq:even}\\
    V_{i,1}&=\mathrm{span}\{v\in V: K_iv=q_i^av,\,\text{where }a\in 2\Z+1\}\label{eq:odd}
\end{align}
and hence $V=V_{i,1}\oplus V_{i,0}$. Moreover, for any $i\in I_1$ and $\lambda\in X$ with $\langle h_i,\lambda\rangle\ge 0$ we define
\begin{align}
Q_{\lambda,i}(B_i)=\begin{cases}
P_{i,0}q_{\lambda,i}(B_i)&\text{if }\langle h_i,\lambda\rangle\equiv 0\mod 2\\
    q_{\lambda,i}(B_i)&\text{if }\langle h_i,\lambda\rangle\equiv 1\mod 2.
\end{cases}
\end{align}
We note that $q_{\lambda,i}(B_i)$ divides $Q_{\lambda,i}(B_i)$.
The operators $Q_{\lambda,i}(B_i)$ allow us to prove that $\cB$-submodules of $L(\lambda)$ are $X_\imath$-graded. The following lemma simplifies the proof.
\begin{lemma}\label{lem:projections}
    Let $V$ be a finite-dimensional weight $\uq$-module and $i\in I_1$. Then there exist $\lambda,\mu\in X^+$ with $\langle h_i,\lambda\rangle\equiv 0\mod2$ and $\langle h_i,\mu\rangle \equiv 1\mod2$ such that
    \begin{align*}
   Q_{\lambda,i}(B_i) V_{i,0}=\{0\},&&Q_{\lambda,i}(B_i) V_{i,1}=V_{i,1}\\
    Q_{\mu,i}(B_i) V_{i,0}=V_{i,0},&&Q_{\mu,i}(B_i) V_{i,1}=\{0\}.
    \end{align*}
    Moreover, for each $\nu\in X^+$ the operator $Q_{\nu,i}(B_i)$ preserves the $X_\imath$-grading of $V$.
\end{lemma}
\begin{proof}
Lemma \ref{lem-projweightinv} implies that for each $\lambda\in X^+$ the operator $Q_{\lambda,i}(B_i)$ preserves the $X_\imath$-grading on $V$. 
Decompose the $\uq_{q_i}(\mathfrak{sl}_2)$-module $V_{i,0}$ as
\begin{align*}
V_{i,0}=\bigoplus_{n=0}^N L_i(2n)^{a_n}
\end{align*}
for some multiplicities $a_n\in \N_0$. Pick $\lambda\in X^+$ so that $\langle h_i,\lambda\rangle= 2N$. As $q_{\lambda,i}(B_i)$ divides $Q_{\lambda,i}(B_i)$ we get by Remark \ref{rem:field-cointains-sqrt} that $Q_{\lambda,i} V_{i,0}=\{0\}$. On the other hand, by Assumption \ref{asum:diagonal2} and Lemma \ref{lem:spectrum} (ii) the operator $Q_{\lambda,i}(B_i)$ acts by a nonzero scalar on each $B_i$-eigenspace of $V_{i,1}$. Hence $Q_{\lambda,i}(B_i)|_{V_{i,1}}$ is a linear isomorphism. The statement about $Q_{\mu,i}(B_i)$ is proved analogously.
\end{proof}
\subsection{The uniqueness of the weight grading}\label{sec:unique-grading}
For the remainder of the section we write $\cB$ to denote $\cBs$ with $\bc\in \cC$ and $\bs\in \cS$. 
\begin{definition}[Weight submodule]
Let $M$ be a $X_\imath$-weight module and $V\subset M$ be a $\cB$-submodule. Then $V$ is called a \emph{$X_\imath$-weight submodule} if $V=\bigoplus _{\gamma\in X_\imath} V_\gamma$ where $V_\gamma= V\cap M_\gamma$ for all $\gamma\in X_\imath$.
\end{definition}
\begin{proposition}\label{prop:submod}
Let $\lambda\in X^+$ and let $V\subset L(\lambda)$ be a $\cB$-submodule. Then $V$ is a $X_\imath$-weight submodule of $L(\lambda)$.
\end{proposition}
\begin{proof}
By Assumption \ref{ass:ss} we may assume that $V$ is simple.
Recall from Lemma \ref{lem:perfectpairing} that $Y^\theta$ and $X_\imath^{\mathrm{TF}}$ are perfectly paired. Hence we have
\begin{align}\label{eq:coarse}
V=\bigoplus _{\nu\in X_\imath^{\mathrm{TF}}} V^{\mathrm{TF}}_\nu,\qquad\text{where}\qquad V^{\mathrm{TF}}_\nu=\{v\in V\,:\,K_h v=q^{\langle h,\nu\rangle}v\,\text{ for all }\,h\in Y^\theta\}.
\end{align}
As $V$ is simple, it suffices to find a homogeneously graded nonzero vector $w\in V\cap L(\lambda)_\gamma$ for some $\gamma\in X_\imath$. Let $v\in V^{\mathrm{TF}}_\nu$ where $\nu\in X_\imath^{\mathrm{TF}}$. Let $i_1,\dots i_k$ be the elements of $I_1$ in some order. By Lemma \ref{lem:projections} we can find a sequence of weights $\lambda_1,\dots \lambda_n\in X^+$ such that 
\begin{align*}
w:=Q_{\lambda_k,i_k}(B_{i_k})\dots Q_{\lambda_1,i_1}(B_{i_1})v
\end{align*}
is nonzero, $X_\imath$-homogeneous and $w\in V$.
\end{proof}
Proposition \ref{prop:submod} allows us to prove the following refinement of Theorem \ref{thm:semisimple}. Recall that Assumption \ref{ass:ss} is assumed throughout this section.
\begin{corollary}\label{cor:semisimple}
Let $V$ be an integrable $\cB$-module. Then $V=\oplus_\ell V_\ell$ where each $V_\ell$ is a simple $X_\imath$-weight submodule of $V$. In particular, each $V_\ell$ is a simple, integrable $\cB$-module. 
\end{corollary}
\begin{proof}
As shown in the proof of Theorem \ref{thm:semisimple}, there exists a surjective homomorphism of $X_\imath$-weight modules
\begin{align}\label{eq:f-surjection}
    f:\bigoplus_{\ell\in \cL}L(\lambda_\ell)\rightarrow V.
\end{align}
By Assumption \ref{ass:ss}, each $L(\lambda_\ell)$ for $\ell\in \cL$ decomposes into irreducible $\cB$-modules, which are $X_\imath$-weight submodules by Proposition \ref{prop:submod}. Hence we can choose irreducible, integrable $\cB$-submodules $W_{\ell,m}\subseteq L(\lambda_\ell)$ for $m=1,\dots,n_\ell$ such that the restriction of the map \eqref{eq:f-surjection} gives an isomorphism
\begin{align*}
  \bigoplus_{\ell\in \cL}\,\bigoplus_{m=1}^{n_\ell} W_{\ell,m}\rightarrow V
\end{align*}
of $X_\imath$-weight modules.
\end{proof}
 Our next aim is to prove that the $X_\imath$-weight grading of integrable $\cB$-modules is uniquely determined. The following proposition establishes this fact for submodules of simple $\uq$-modules.
\begin{proposition}
\label{prop:weightsubmodule}
Let $W=\oplus_{\gamma\in X_\imath}W_\gamma$ be an integrable $\cB$-module. Assume that $W$ is a $\cB$-submodule of $L(\lambda)$ for some $\lambda\in X^+$. Then $W_\gamma=W\cap L(\lambda)_\gamma$ for all $\gamma\in X_\imath$, that is, $W$ is a $X_\imath$-weight submodule of $L(\lambda).$
\end{proposition}
\begin{proof}
Consider an $X_\imath$-weight space $W_\nu$, where $\nu=\mu+\ba\in X_\imath^{\mathrm{TF}} \oplus \Z_2^{I_1}$ and $\ba=(a_i)_{i\in I_1}$. By integrability of $W$, for any $i\in I_1$, there exists $\kappa_i\in X$ with $\langle h_i,\kappa_i\rangle \geq0$ and $\langle h_i,\kappa_i\rangle\equiv a_i\mod 2$ such that $q_{\kappa_i,i}(B_i)w=0$. As $q_{\kappa_i,i}(B_i)$ divides $Q_{\kappa_i,i}(B_i)$, Lemma \ref{lem:projections} implies that $W_\nu\subset L(\lambda)_{i,a_i}$, where $L(\lambda)_{i,a_i}$ is defined by \eqref{eq:even}, \eqref{eq:odd}. As this is true for all $i\in I_1$, the torsion part of $\nu$ is induced by the weight grading of $L(\lambda)$. Furthermore, since $X_\imath^{\mathrm{TF}}$ and $Y^\theta$ are perfectly paired, $\mu$ is uniquely determined.
\end{proof}
Combining Corollary \ref{cor:semisimple} and Proposition \ref{prop:weightsubmodule}, we obtain the desired uniqueness of the $X_\imath$-weight grading for integrable $\cB$-modules.
\begin{theorem}\label{thm:uniquegrading}
Let $V,W$ be integrable $\cB$-modules and let $\phi: V\to W$ be an homomorphism of $\cB$-modules. Then $\phi(V_\gamma)\subseteq W_\gamma$ for all $\gamma\in X_\imath$ and hence $\Hom_{\cB,X_\imath}(V,W)=\Hom_{\cB}(V,W)$. 
\end{theorem}
\begin{proof}
By Corollary \ref{cor:semisimple} it suffices to consider the case where $V$ and $W$ are simple $\cB$-modules and $\phi$ is a $\cB$-module isomorphisms.
    Theorem \ref{thm:stability} implies the existence of a nonzero embedding $\psi: W\to L(\lambda)$, for some $\lambda\in X^+$. Let $\gamma\in X_\imath$, then by Proposition \ref{prop:weightsubmodule} it follows that $\psi(W_\gamma)=\psi(W)\cap L(\lambda)_\gamma$ and
    $\psi\circ \phi(V_\gamma)=\psi\circ \phi(V)\cap L(\lambda)_\gamma$. Hence, we conclude that $\phi(V_\gamma)= W_\gamma$ for all $\gamma\in X_\imath$.
This implies that $\Hom_{\cB,X_\imath}(V,W)=\Hom_{\cB}(V,W)$. 
\end{proof}
\begin{corollary}\label{cor:description}
Let $V$ be an integrable $\cB$-module then for all $\gamma=\mu+\ba\in X_\imath^{\mathrm{TF}}\oplus \Z_2^{I_1}=X_\imath$ we have
\begin{align}\label{eq:presentation}
V_\gamma=\{v\in \bigoplus_{\mathbf{b}\in \Z_2^{I_1}}V_{\mu+\mathbf{b}}\,:\, \forall i\in I_1\,\exists\,\nu\in X^+ \text{ with }q_{\nu,i}(B_i)v=0\text{ and }\langle h_i,\nu\rangle\equiv a_i\,\mathrm{mod}\,2\}.
\end{align}
\begin{proof}
By Corollary \ref{cor:semisimple} we may assume that $V$ is a simple integrable $\cB$-module.
    As in the proof of Theorem \ref{thm:uniquegrading} consider a nonzero embedding $\phi: V\to L(\lambda)$. Recall the notation $L(\lambda)_{i,a_i}$ from \eqref{eq:even}, \eqref{eq:odd} and
    note that
\begin{align*}
  &L(\lambda)_{\gamma}=   L(\lambda)_{\mu +\mathbf{a}}=\bigoplus_{\mathbf{b}\in \Z_2^{I_1}}L(\lambda)_{\mu +\mathbf{b}} \cap \bigcap _{i\in I_1}  L(\lambda)_{i,a_i} \\
  &=\{v\in \bigoplus_{\mathbf{b}\in \Z_2^{I_1}}L(\lambda)_{\mu+\mathbf{b}}\,:\, \forall i\in I_1 \,\exists\,\nu\in X^+ \text{ with }q_{\nu,i}(B_i)v=0\text{ and }\langle h_i,\nu\rangle\equiv a_i\,\mathrm{mod}\,2\}.
    \end{align*}
   By Proposition \ref{prop:weightsubmodule} we have $\phi(V_\gamma)=\phi(V)\cap L(\lambda)_\gamma$, and hence the equality \eqref{eq:presentation} follows.
\end{proof}
\end{corollary}
\begin{remark}
Solely requiring $V$ to be a $X_\imath$-weight module does not impose a unique structure of $X_\imath$-weight module on $V$.  As a counterexample consider the trivial $\cB$-module $V=\Fi v$ for the rank one QSP-subalgebra of split type. It has two possible structures as $X_\imath$-weight $\cB$-module, namely $V=V_{\overline{\omega_1}}$ or $V=V_{\overline{0}}$.  As $Y^\imath=\{0\}$ and $I=\{1\}$, the only condition to verify in Definition \ref{def:weightmod} is the tautological condition $B_1 V_a\subset V_{a+\overline{\alpha_1}}=V_a$ for $a\in \Z_2$.
\end{remark}
\begin{remark}
Let $V$ be a finite-dimensional irreducible $\cB$-module and assume that $I_1=\emptyset$. Then it follows by \cite[Lemma A.4.1]{AV25} over the field $\Fi$ that there exists an algebra automorphism $f$ of $\cB$ such that the twisted module $V^f$ has a basis which diagonalizes the action of $K_j$ and $K_iK_{\tau(i)}^{-1}$ for all $j\in I_\bullet$ and $i\in I_3$ with eigenvalues is $q^\Z$. In particular, as $V$ is assumed to be finite-dimensional, $V^f$ is an integrable $\cB$-module.
\end{remark}
Let $\mathcal O_{\mathrm{int}}^\cB$ denote the category whose objects are integrable $\cB$-modules and morphisms are morphisms of $X_\imath$-weight modules, and let $\mathcal C'_{\cB}$ denote the  category whose objects are $\cB$-submodules of integrable $\uq$-modules and morphisms are morphisms of $\cB$-modules.
\begin{theorem}\label{thm:quant-equivalence}
    The categories $\mathcal O_{\mathrm{int}}^\cB$ and $\mathcal C'_{\cB}$ are equivalent.
\end{theorem}
\begin{proof}
By Theorem \ref{thm:uniquegrading} the functor 
\begin{align*}
    \mathcal G: \mathcal C'_{\cB}\to \mathcal O_{\mathrm{int}}^\cB ,\qquad V\mapsto V,\qquad f\mapsto f,\qquad \text{for all }V,W\in \mathrm{Ob}( \mathcal C'_{\cB}), f\in\Hom_\cB(V,W)
\end{align*}
is well-defined. Using Theorems \ref{thm:stability} and \ref{thm:semisimple}, we note that each object $V\in O_{\mathrm{int}}^\cB$ is isomorphic to $\mathcal G(W)$ for
some $W\in \mathcal C'_{\cB}$. Therefore, it follows by \cite[Theorem IV.4.1]{Mac98} that $\mathcal G$ is an equivalence of categories.
\end{proof}
 \section{Multiplicities in the classical case}\label{sec:branch}
 We now formulate the classical counterpart of the main results of Sections \ref{sec:intmodule} and \ref{sec:fintype}. We work in the setting of symmetric pairs $(\gfrak,\kfrak)$ where $\gfrak$ is a split Lie algebra over $\K$. For $\K=\C$ this reproduces results due to Sato \cite{Sat93} and Kostant \cite{Kos04}.
 \subsection{Symmetric pairs for semisimple Lie algebras}\label{sec:sym-pair-classical}
Let $\mathfrak{g}$ be the split semisimple Lie algebra over a field $\K$ of characteristic zero associated to the Cartan datum $(I,\cdot)$, see \cite[Section 4]{Jac62}. Let $\{e_i,f_i,h_i\,:\,i\in I\}$ be the canonical generators of $\mathfrak{g}$ and let $\mathfrak{h}=\mathrm{span}_\K\{h_i:i\in I\}$ denote the Cartan subalgebra of $\mathfrak{g}$. Let $\Phi\subset Q$ be the root system for $\gfrak$ and let $\Phi^+=\big(\bigoplus_{i\in I}\N_0\alpha_i\big)\cap \Phi$ be the set of positive roots. For any $\alpha\in \Phi$ let $\gfrak_\alpha$ denote the corresponding root space. Following \cite{Dijkhuizen} we call an involutive automorphism $\theta:\mathfrak{g}\rightarrow \mathfrak{g}$ maximally split if $\theta(\mathfrak{h})=\mathfrak{h}$ and $\mathfrak{a}=\{h\in \mathfrak{h}:\theta(h)=-h\}$ is a maximally abelian subspace of $\mathfrak{p}=\{x\in \mathfrak{g}: \theta(x)=-x\}$. In this case $\mathfrak{a}$ is called a Cartan subspace for $(\mathfrak{g},\theta)$, see \cite[{}1.13.5]{b-Dixmier}.

To each Satake diagram $(I_\bullet,\tau)$ one associates a maximally split involutive automorphism $\theta_{\bullet, \tau}$ of $\mathfrak{g}$, see for example \cite[Theorem 2.5]{Kol14}. The involution $\theta_{\bullet,\tau}$ is conveniently written as the composition of four automorphisms which we recall to make some minor modifications on \cite{Kol14}.
\subsubsection{The Chevalley involution} 
Let $\omega:\mathfrak{g}\rightarrow\mathfrak{g}$ denote the Lie algebra automorphism defined by
\begin{align}\label{eq:chevq1}
  \omega(e_i)=f_i, \qquad \omega(f_i)=e_i, \qquad \omega(h_i)=-h_i \qquad \mbox{for all $i\in I$.}
\end{align}
\subsubsection{Diagram automorphisms}\label{sec:diag-auto}
Recall that a diagram automorphism of $(I,\cdot)$ is a map $\tau:I\rightarrow I$ which preserves the entries of the Cartan matrix, that is, $a_{\tau(i)\tau(j)}=a_{ij}$ for all $i,j\in I$. The group of diagram automorphisms $\mathrm{Aut}(A)$ acts on $\mathfrak{g}$ by Lie algebra automorphisms via  $\tau(e_i)=e_{\tau(i)}$, $\tau(f_i)=f_{\tau(i)}$, $\tau(h_i)=h_{\tau(i)}$ for all $i\in I$.
\subsubsection{Braid group action}\label{sec:braid}
Let $G$ be the Chevalley group associated to $(I,\cdot)$ and consider the elements
\begin{align*}
m_i=\exp(e_i)\exp(-f_i)\exp (e_i)\in G \qquad \mbox{for all $i\in I$}.
\end{align*}
The elements $m_i$ for $i\in I$ satisfy the braid relations of the Weyl group $W$, see \cite[Lemma 56]{b-Steinberg}. Hence the braid group $\mathrm{Br}(W)$ associated to $W$ acts on $\mathfrak{g}$ via the adjoint representation. We write $\mathrm{Ad}(m_i)$ to denote the action of $m_i$ on $\mathfrak{g}$ and $\mathrm{Ad}(w)=\Ad(m_{i_1})\dots\Ad(m_{i_t})$ if $w=s_{i_1}\dots s_{i_t}$ is a reduced expression of $w\in W$.
For later use, we note that
\begin{align}\label{eq:omAdw}
    \Ad(w)\circ \omega(x)=(-1)^{\mathrm{ht}(w(\alpha)-\alpha)}\omega \circ \Ad(w)(x) \qquad \mbox{for all $\alpha\in \Phi$, $x\in \gfrak_\alpha$, $w\in W$,}
\end{align}
see, for example, \cite[Proposition 2.2.(3)]{Kol14} which uses different conventions of $\omega$.

\subsubsection{Scaling}\label{sec:scaling}
For any group homomorphism $\eta\in \Hom(Q,\K^\times)$ define an automorphism $\Ad(\eta):\mathfrak{g}\rightarrow \mathfrak{g}$ by $\Ad(u)=\eta(\alpha)u$ for all $u\in \mathfrak{g}_\alpha$.

\medskip

For any Satake diagram $(I_\bullet, \tau)$ fix $\eta\in \Hom(Q,\K^\times)$ such that 
\begin{align}
  \eta(\alpha_i)&= -1 & &\mbox{for all $i\in I_\bullet$,}\nonumber\\
  \eta(\alpha_i)&=1&& \mbox{for all $i\in I_1$,}\nonumber\\
  \eta(\alpha_i)&\in\{\pm 1\}&& \mbox{for all $i\in I_2$,}\label{eq:eta-def}\\
  \frac{\eta(\alpha_i)}{\eta(\alpha_{\tau(i)})}&=(-1)^{\langle 2\rho_\bullet^\vee,\alpha_i\rangle}&& \mbox{for all $i\in I_3$.} \nonumber
\end{align}
For any Satake diagram $(I_\bullet, \tau)$ define
   \begin{align}\label{eq:theta}
      \theta=\theta_{\bullet,\tau}= \Ad(\eta)\circ \Ad(w_\bullet) \circ \tau\circ\omega
   \end{align}
and set $\mathfrak{k}=\{x\in \mathfrak{g}:\theta(x)=x\}$ and $\mathfrak{h}^\theta=\{h\in \mathfrak{h}:\theta(x)=x\}$. Let $\mathfrak{g}_\bullet$ denote the Lie subalgebra of $\mathfrak{g}$ generated by all $e_i,f_i,h_i$ for $i\in I_\bullet$.
The following proposition can be deduced from \cite[Theorem 2.5, Lemma 2.8]{Kol14}.
\begin{proposition}
   Let $(I_\bullet, \tau)$ be a Satake diagram.\\
   1) The Lie algebra automorphism $\theta=\theta_{\bullet,\tau}$ is a maximally split involutive automorphism of $\mathfrak{g}$.\\
   2) The fixed Lie subalgebra $\mathfrak{k}$ is generated by $\mathfrak{g}_\bullet$, $\mathfrak{h}^\theta$ and the elements 
   \begin{align*}
     b_i= f_i + \theta(f_i) \qquad \mbox{for all $i\in I_\circ$.}
   \end{align*}  
\end{proposition}
\begin{remark}\label{rem:integralspec}
The realization of $\theta_{\bullet,\tau}$ given by \eqref{eq:theta} and hence of $\mathfrak{k}$ differ slightly from the constructions in \cite[Theorem 2.5, Lemma 2.8]{Kol14} due to the different convention for the Chevalley involution \eqref{eq:chevq1}.
The current situation has the advantage that for all $i\in I_1$ the spectrum of $f_i+\theta(f_i)=f_i+e_i$ acting on finite-dimensional modules over $\mathfrak{sl}(2,\K)=\mathrm{span}_\K\{e_i,f_i,h_i\}$ is contained in $\Z\subset \K$, whereas in the conventions of \cite{Kol14} the spectrum of $f_i+\theta(f_i)$ is contained in $\sqrt{-1}\Z$.
\end{remark}
Let $\mathfrak{m}=Z_{\mathfrak{k}}(\mathfrak{a})$ be the centralizer of $\mathfrak{a}$ in $\mathfrak{k}$. The Lie subalgebra $\mathfrak{m}$ is generated by $\mathfrak{h}^\theta$ and $\mathfrak{g}_\bullet$.
We note that $\mathfrak{h}^\theta$ is a Cartan subalgebra of the reductive Lie algebra $\mathfrak{m}$. 
\subsection{The classical multiplicities}\label{sec:mult-classical}
As in Section \ref{sec:fintype} we choose $Y=\mathrm{span}_\Z\{h_i:i\in I\}$ and $X=\Hom(Y,\Z)$. As $\mathfrak{h}=\K\otimes_\Z Y$ and $\mathfrak{h}^\theta=\K\otimes_\Z Y^\theta$ it follows from Lemma \ref{lem:perfectpairing} that for each $\lambda\in X$ the element $\lambda|_{\mathfrak{h}^\theta}\in \Hom_\Z(Y^\theta, \Z)$ is identified with an element in $X_\imath^{\mathrm{TF}}$.
For all $\lambda\in X^+$ and all $i\in I_\circ$, following \cite[Section 1.10]{Kos04}, we define the polynomial $\overline{q}_{\lambda,i}(b_i)\in \K[b_i]$ as
\begin{align}
\overline{q}_{\lambda,i}(b_i)=\begin{cases}
b_i^{n_i(\lambda)+1}&\text{if }i\in I_2\sqcup I_3,\\
(b_i-n_i(\lambda))(b_i-(n_i(\lambda){-}2))\dots (b_i+(n_i(\lambda){-}2))(b_i+n_i(\lambda))&\text{if }i\in I_1\\
\end{cases}
\end{align}
where $n_i(\lambda)=\langle h_i,\lambda\rangle$.
For all $i\in I_1$ the element $b_i=f_i+e_i$ is conjugate to a Cartan element in $\mathfrak{sl}(2,\K)$. Hence, its spectrum acting on the $(n_i(\lambda)+1)$-dimensional simple $\mathfrak{sl}(2,\K)$-module is given by $\{-n_i(\lambda),-n_i(\lambda)+2,\dots n_i(\lambda)-2,n_i(\lambda)\}$ and its minimal polynomial is 
$\overline{q}_{\lambda,i}(b_i)$. As in Definition \ref{def:weightmod}, we introduce the notion of an \emph{$X_\imath$-weight module} for the fixed Lie subalgebra $\mathfrak{k}$. To unify notation, we write $b_j=f_j$ for $j\in I_\bullet$.
\begin{definition}[$X_\imath$-weight module]
    A $\mathfrak{k}$-module $V$ is called an $X_\imath$-\emph{weight module} if $V=\bigoplus_{\gamma\in X_\imath}V_\gamma$ with \emph{weight spaces} $V_\gamma\subset \{v\in V\,:\, h v={\langle h,\gamma\rangle}v\,\text{ for all } h\in \mathfrak{h}^\theta\}$
	such that
	\[e_i V_\gamma\subset V_{\gamma+\overline{\alpha_i}},\qquad \text{and}\qquad b_jV_\gamma\subset V_{\gamma-\overline{\alpha_j}},\qquad \text{for all  } \gamma\in X_\imath, i\in I_\bullet, j\in I.\]
    For any $X_\imath$-weight $\kfrak$-modules $V, W$ we write $\Hom_{\kfrak,X_\imath}(V,W)$ to denote the set of $\kfrak$-module homomorphisms $f:V\rightarrow W$ such that $f(V_\gamma)\subseteq W_\gamma$ for all $\gamma\in X_\imath$.\\
    Let $M$ be a $X_\imath$-weight $\kfrak$-module and $V
    \subseteq M$ a $\kfrak$-submodule. Then $V$ is called a \emph{$X_\imath$-weight submodule} of $M$ if $V=\bigoplus _{\gamma\in X_\imath} V_\gamma$ where $V_\gamma= V\cap M_\gamma$ for all $\gamma\in X_\imath$.
\end{definition}
Moreover, we formulate the classical analog of Definition \ref{def:integrable}, but we use the terminology \emph{strongly integrable} $\kfrak$-module to distinguish these modules from integrable modules for the reductive Lie algebra $\kfrak$. 
\label{def:strongint}\begin{definition}[Strongly integrable]
    An $X_\imath$-weight $\kfrak$-module $V$ is called \emph{strongly integrable} if it satisfies the following two properties:
\begin{enumerate}
  \item For all $v\in V$, $j\in I_\bullet$ there exist $a_j,b_j\in \N$ such that $e_j^{a_j}v=0=f_j^{b_j}v$.
  \item For all $\gamma\in X_\imath$, $i\in I_\circ$ there exists $\lambda\in X$ such that $\overline{\lambda}=\gamma$, $\langle h_i,\lambda\rangle \ge 0$ and $\overline{q}_{\lambda,i}(b_i)V_\gamma{=}0$.
\end{enumerate}
\end{definition}
\begin{remark}\label{rem:strongint}
   Let $V$ be a strongly integrable $\mathfrak{k}$-module and let $v\in V_\gamma$ for some $\gamma\in X_\imath$. Then, as in the proof of Corollary \ref{cor:semisimple}, one shows that there exists a surjective $\mathfrak{k}$-module homomorphism $\varphi:W\rightarrow U(\mathfrak{k})v$ from a finite-dimensional $\mathfrak{g}$-module $W$ onto the cyclic $\mathfrak{k}$-module generated by $v$. This implies in particular that $V$ is a semisimple $\mathfrak{k}$-module. Hence, any strongly integrable $\mathfrak{k}$-module is an integrable module for the reductive Lie algebra $\mathfrak{k}$. Moreover, this argument implies that any simple strongly integrable $\mathfrak{k}$-module is isomorphic to a submodule of a finite-dimensional simple $\mathfrak{g}$-module. 
\end{remark}
\begin{remark}
  Not every integrable $\mathfrak{k}$-module is strongly integrable. For example, consider the symmetric pair $(\gfrak,\kfrak)$ of type $\mathsf{AI}$, that is 
 $\mathfrak{g}=\mathfrak{sl}(n,\K)$ and $\theta=\omega$, so that $\mathfrak{k}\cong\mathfrak{so}(n,\K)$. In this case, the spin representations for $\mathfrak{k}$ do not appear as $\mathfrak{k}$-submodules of any finite-dimensional $\mathfrak{g}$-module.
\end{remark}
\begin{remark}\label{rem:dropXi}
    Analogously to Theorem \ref{thm:uniquegrading} one shows that if $V, W$ are strongly integrable $\kfrak$-modules, then $\Hom_{\kfrak,X_\imath}(V,W)=\Hom_{\kfrak}(V,W)$.
\end{remark}
The approach of Sections \ref{sec:intmodule} and \ref{sec:fintype} is not inherently quantum. All arguments remain valid in the classical case if we replace the polynomials $q_{\lambda,i}(B_i)$ by the polynomials $\overline{q}_{\lambda,i}(b_i)$. In this way, as an analog of Proposition \ref{prop:presentation}, we obtain the following theorem first proved for $\K=\C$ by Kostant \cite[Theorem 1.24]{Kos04}. We write $M(\lambda)^1$ to denote the Verma module corresponding to $\lambda\in X^+$ with highest weight vector $m_\lambda\in M(\lambda)^1_\lambda$. We write $L(\lambda)^1$ for the corresponding irreducible highest weight $\mathfrak{g}$-module.
\begin{theorem}\label{thm:presentationclass}
   Let $\lambda\in X^+$. As a $\mathfrak{k}$-module, the irreducible $\mathfrak{g}$-module $L(\lambda)^1$ is isomorphic to 
   \begin{align*}
      M(\lambda)^1/ \sum_{i\in I_\circ} U(\mathfrak{k}) \overline{q}_{\lambda,i}(b_i)m_\lambda+ \sum_{j\in I_\bullet} U(\mathfrak{k}) f_j^{\langle h_j,\lambda\rangle +1}m_\lambda.
   \end{align*}
\end{theorem}
In addition, we introduce the notion of a $\lambda$-integrable vector as a classical analog of Definition \ref{def:integrable-vector}.
\begin{definition}[Integrable vector]\label{def:intvectclas}
Let $V$ be an $X_\imath$-weight $\mathfrak{k}$-module and $\lambda \in X^+$. A vector $v\in V_{\overline{\lambda}}$ is called \emph{$\lambda$-integrable} if 
	\begin{align}\label{eq:lambdaintegrable}
	e_jv=0,\qquad f_j^{\langle h_j,\lambda\rangle +1 }v=0,\qquad \overline{q}_{\lambda,i}(b_i)v=0
	\qquad \mbox{for all $i\in I_\circ$, $j\in I_\bullet$.}\end{align}
	 We write $\mathrm{Int}(V,\lambda)$ for the vector space of $\lambda$-integrable vectors in $V$.
\end{definition}
For any $\kfrak$-module $Z$ and $\lambda\in X$ we write
\begin{align*}
   Z_{\lambda|_{\hfrak^\theta}}&=\{v\in Z: hv=\lambda(h)v  \text{ for all $h\in \hfrak^\theta$}\}. 
\end{align*}
For any subspace $W\subseteq Z$ we write
\begin{align*}
   W^{\mfrak^+} &= \{v\in W\,:\, e_iv=0 \text{ for all } i\in I_\bullet\}.
\end{align*}
Moreover, for $\lambda\in X^+$ we set
\begin{align*}
    Z^\lambda=\{v\in (Z_{\lambda|_{\hfrak^\theta}})^{\mfrak^+} \,:\,\overline{q}_{\lambda,i}(b_i) v=0\text{ for all }i\in I_\circ\}.
\end{align*}
For $\K=\C$ the following Theorem was proved by Kostant in \cite[Theorem 2.3]{Kos04}.
In view of Remark \ref{rem:dropXi}, the first equation in the following theorem is a direct classical analog of Proposition \ref{prop:spaceofintertwiner}. The second equation in the theorem follows from the classical analog of Corollary \ref{cor:description}.
\begin{theorem}\label{thm:branchingq=1}
Let $Z$ be a strongly integrable $\mathfrak{k}$-module and $\lambda\in X^+$. Then one has
\begin{align}
    \dim_\K\big(\Hom _\kfrak(L(\lambda)^1,Z)\big)
    =\dim_\K\big( \mathrm{Int}(Z,\lambda)\big)=\dim_\K (Z^\lambda).
\end{align}
\end{theorem}
Classically, the phenomenon of asymptotic stability remains valid, which shows that asymptotically the multiplicity of a $\mathfrak{k}$-module is given by the dimension of a space of $\mathfrak{m}$ highest weight vectors. The following proposition states the classical analog of Theorem \ref{thm:asymtotic}. Again, the proof in the quantum case directly translates into a proof in the classical case. The first inequality of \eqref{eq:asymptotic-bound-classic} was established by Kostant for $\K=\C$ in \cite[Theorem 3.4]{Kos04}.
\begin{proposition}\label{prop:asymclassical}
    Let $V$ be a strongly integrable $\mathfrak{k}$-module and let $\lambda\in X^+$. Then the following hold:
    \begin{enumerate}
      \item For all $\mu \in \breve{X}^+$ we have 
          \begin{align}\label{eq:asymptotic-bound-classic}
        \dim_\K \big(\Hom_{\mathfrak{k}}(L(\lambda)^1,V)\big)\leq \dim_\K \big(\Hom_{\mathfrak{k}}(L(\lambda+\mu)^1,V)\big)\leq \dim_\K\big((V_{\overline{\lambda}})^{\mathfrak{m}^+}\big).
    \end{align}
    \item If  $\overline{q}_{\lambda+\mu,i}(b_i)V_{\overline{\lambda}}=\{0\}$ for some $\mu\in \breve{X}^+$ and all $i\in I_\circ$, then
        \begin{align}\label{eq:maxq=1}
        \dim_\K \big(\Hom_{\mathfrak{k}}(L(\lambda+\mu)^1,V)\big)= \dim_\K\big((V_{\overline{\lambda}})^{\mathfrak{m}^+}\big).
    \end{align}
      \item For each $\lambda\in X^+$ there exists $\mu\in \breve{X}^+$ such that $\overline{q}_{\lambda+\mu,i}(b_i)V_{\overline{\lambda}}=\{0\}$ for all $i\in I_\circ$ and hence Equation \eqref{eq:maxq=1} holds.
    \end{enumerate}
\end{proposition}
\begin{remark}\label{rem:stabilityclas}
  Let $V$ be a strongly integrable $\mathfrak{k}$-module, $\lambda\in X^+$ and $\mu\in \breve{X}^+$ be as in Proposition \ref{prop:asymclassical}.(iii). Analogously to Remark \ref{rem:stability}, the inequality \eqref{eq:asymptotic-bound-classic} implies that
  \begin{align}\label{eq:stabilityclas}
      \dim_\K (\Hom_{\mathfrak{k}}(L(\lambda+\mu)^1,V) =\dim_\K\big((V_{\overline{\lambda}})^{\mathfrak{m}^+}\big)=\dim_\K (\Hom_{\mathfrak{k}}(L(\lambda+\mu+\nu)^1,V) 
  \end{align}
  \mbox{for all $\nu\in \breve{X}^+$.}
 This expresses the asymptotic stability of the space of intertwiners $\Hom_\kfrak(L(\lambda)^1,V)$.
 \end{remark}
In \cite[Theorems 1, 3]{Sat93} Sato provides an algebraic proof of the asymptotic stability of Equation \eqref{eq:stabilityclas} in the setting of reductive spherical pairs $(G,K)$. Here $G$ is a connected reductive algebraic group defined over $\C$ and $K$ is a spherical connected semisimple subgroup of $G$, see \cite[Section 2]{Sat93}. 
In \cite{Sat93}, Sato refers to the upper bound $\dim_\C\big((V_{\overline{\lambda}})^{\mathfrak{m}^+}\big) $ from Proposition \ref{prop:asymclassical} (i) as the \textit{stable branching coefficient}.
 \begin{remark}
 In this section we assumed the Cartan datum $(I,\cdot)$ to be of finite type to emphasize the connection of Proposition \ref{prop:asymclassical} and Remark \ref{rem:stabilityclas} to the literature and the independence of the field $\K$. The definitions of $X_\imath$-weight modules and strongly integrable modules extend to the Kac-Moody case. In addition, the results of Theorem \ref{thm:presentationclass}, Proposition \ref{prop:asymclassical}, and Remark \ref{rem:stabilityclas} remain valid in the Kac-Moody case provided that all morphisms are assumed to preserve the $X_\imath$-weight structure.
 \end{remark}
\section{A splitting Cartan subalgebra for $\kfrak$ and absolute simplicity}\label{sec:cartansub}
Let $V$ be a simple, strongly integrable $\kfrak$-module, and let $\lambda\in X^+$. The dimension of the intertwiner space $\Hom_\kfrak(L(\lambda)^1,V)$ in Proposition \ref{prop:asymclassical} coincides with the multiplicity of $V$ in $L(\lambda)^1$ only if $\End_\kfrak(V)=\K$. However, in our setting, the field $\K$ does not need to be algebraically closed. As a workaround, we show that for a suitable choice of homomorphism $\eta\in \Hom(Q,\K^\times)$ satisfying \eqref{eq:eta-def}, the Lie algebra $\kfrak$ is split with a Cartan subalgebra that acts diagonally on integrable $\gfrak$-modules. This allows us to identify $\dim(\Hom_\kfrak(L(\lambda)^1,V))$ with the multiplicity of $V$ in $L(\lambda)^1$, see Proposition \ref{prop:k-split-absolutely-simple}.

The situation in the quantum case is similar. Recall that a module $M$ over an $\Fi$-algebra $A$ is called absolutely simple if $\overline{\Fi}\ot_\Fi M$ is a simple module over $\overline{\Fi}\ot_\Fi A$. If $\dim_\Fi(M)<\infty$ then $M$ is absolutely simple if and only if $\End_A(M)=\Fi$, see, for example, \cite[Theorem 7.5]{b-Lam01}. In Sections \ref{sec:abs-simplicity}, \ref{sec:abs-simplicity-proof} we establish absolute simplicity of simple integrable $\cB_{\bc,\bs}$-modules for symmetric pairs of types $\mathsf{AI}, \mathsf{AII},\mathsf{DII}$ and quasi split types $\mathsf{AIII/IV}$. This allows us to identify $\dim(\Hom_{\cB_{\bc,\bs}}(L(\lambda),V))$ in Theorem \ref{thm:asymtotic} with the multiplicity of $V$ in $L(\lambda)$ in these cases. We conjecture that absolute simplicity holds in general under suitable assumptions, see Conjecture \ref{conj:absolutely}.
We retain the notation from Section \ref{sec:branch}.
\subsection{Lusztig's canonical Chevalley basis}
To find a splitting Cartan subalgebra for $\kfrak$, we will work with Lusztig's canonical Chevalley basis of $\gfrak$, see \cite{Lus17}. We follow the presentation in \cite[Section 2.7]{Geck2025}. For $i\in I$ and $\beta\in \Phi\setminus\{\pm \alpha_i\}$ let 
\begin{align*}
  \beta-q_{i,\beta}\alpha_i, \dots, \beta-\alpha_i, \beta, \beta+\alpha_i,\dots,\beta+p_{i,\beta} \alpha_i
\end{align*}
be the $\alpha_i$-string through $\beta$. Here 
\begin{align*}
    p_{i,\beta} = \max\{m\ge 0 : \beta + m \alpha_i\in \Phi\},\\
    q_{i,\beta} = \max\{m\ge 0 : \beta - m \alpha_i\in \Phi\}.
\end{align*}
We recall the defining properties of Lusztig's canonical Chevalley basis of $\gfrak$.
\begin{theorem}[{\cite[Theorem 0.6]{Lus17}, see also \cite{Geck17}, \cite[Theorem 2.7.2]{Geck2025}}] \label{thm:L-canonical}
  There exists a collection of elements $\{0\neq \be^+_\alpha\in \gfrak_\alpha:\alpha\in \Phi\}$ with the following properties:
  \begin{enumerate}
      \item[\upshape(L1)] $[f_i,\be^+_{\alpha_i}]=[e_i,\be^+_{-\alpha_i}]$ for all $i\in I$.
      \item[\upshape(L2)] $[e_i,\be^+_{\beta}]=(q_{i,\beta}+ 1) \be^+_{\beta+\alpha_i}$ if $i\in I, \beta\in \Phi$ and $\beta+\alpha_i\in \Phi$.
      \item[\upshape(L3)] $[f_i,\be^+_{\beta}]=(p_{i,\beta}+ 1) \be^+_{\beta-\alpha_i}$ if $i\in I, \beta\in \Phi$ and $\beta-\alpha_i\in \Phi$.
  \end{enumerate}
  Moreover, if the Cartan datum $(I,\cdot)$ is indecomposable, then the collection $\{0\neq \be^+_\alpha\in \gfrak_\alpha:\alpha\in \Phi\}$ is uniquely determined by the properties (L1), (L2), (L3) up to an overall constant.
\end{theorem}
For any $\alpha\in \Phi$ let $h_\alpha\in [\gfrak_\alpha,\gfrak_{-\alpha}]$ such that $\alpha(h_\alpha)=2$. Moreover, for $\alpha=\sum_{i\in I}n_i\alpha_i\in Q$ let $\hght(\alpha)=\sum_{i\in I}n_i$ denote the height of $\alpha$. We collect further properties of Lusztig's canonical Chevalley basis which will be needed in the sequel. We assume that $(I,\cdot)$ is indecomposable.
\begin{enumerate}
   \item[(1)] \cite[p.~101, Property (*)]{Geck2025} Up to an overall constant, we have 
   \begin{align}\label{eq:eeef}
       \be^+_{\alpha_i}=\pm e_i, \qquad \be^+_{-\alpha_i}=\mp f_i \qquad \mbox{for all $i\in I$.}
   \end{align}
   Moreover, if $\be^+_{\alpha_i}=c e_i$ and $(\alpha_i,\alpha_j)\neq 0$ then $\be^+_{\alpha_j}=-c e_j$.
   In the following, we will choose the overall constant to be $1$, so that \eqref{eq:eeef} holds. 
   \item[(2)] \cite[Corollary 2.7.11]{Geck2025} We have
   \begin{align}\label{eq:ealpha-sl2}
       [\be^+_\alpha, (-1)^{\mathrm{ht}(\alpha)} \be^+_{-\alpha}]= h_\alpha \qquad \mbox{for all $\alpha\in \Phi$.}
   \end{align}
   \item[(3)] \cite[Theorem 2.7.16]{Geck2025} We have
   \begin{align}\label{eq:ealpha-omega}
      \omega(\be^+_\alpha) = -\be^+_{-\alpha} \qquad \mbox{for all $\alpha\in \Phi$.}
   \end{align}
   \item[(4)] Recall the braid group action $\Ad: \mathrm{Br}(W)\rightarrow \mathrm{Aut}(\gfrak)$ discussed in \ref{sec:braid}. By \cite[Theorem 3.7.4]{Geck2025} we have
   \begin{align}\label{eq:ealpha-Adm}
      \Ad(m_i)\be^+_\alpha = (-1)^{q_{i,\alpha}} \be^+_{s_i(\alpha)} \qquad \mbox{for all $i\in I$, $\alpha\in \Phi$.}
   \end{align}
   \item[(5)] Let $\tau:I\rightarrow I$ be a non-trivial diagram automorphism as in Section \ref{sec:diag-auto} and also consider $\tau$ as an automorphism of $\gfrak$. Define $\be^\tau_{\alpha}=\tau^{-1}(\be^+_{\tau(\alpha)})$ for all $\alpha\in \Phi$. The collection 
   $\{\be^\tau_\alpha:\alpha\in \Phi\}$  satisfies the properties (L1), (L2), (L3) in Theorem \ref{thm:L-canonical}. Hence, by the uniqueness statement of Theorem \ref{thm:L-canonical}, there exists $\xi\in \K$ such that $\tau(\be^+_\alpha)=\xi \be^+_{\tau(\alpha)}$ for all $\alpha\in \Phi$. In particular, $\pm \tau(e_i)=\tau(\be^+_{\alpha_i})=\xi \be^+_{\alpha_{\tau(i)}}= \pm\xi e_{\tau{i}}$ up to a sign. By the sign property in (1), we see that
   \begin{equation}\label{eq:tau(e+)}
   \begin{aligned}
      \tau(\be^+_\alpha)&=\be^+_{\tau(\alpha)} \quad \mbox{for all $\alpha\in \Phi$}& &\mbox{if $(I,\cdot)$ is not of Dynkin type $\mathsf{A}_{2n}$,}\\
      \tau(\be^+_\alpha)&=- \be^+_{\tau(\alpha)} \quad\mbox{for all $\alpha\in \Phi$}& & \mbox{if $(I,\cdot)$ is of Dynkin type $\mathsf{A}_{2n}$.}
   \end{aligned}
   \end{equation}
\end{enumerate}

\subsection{A splitting Cartan subalgebra for $\kfrak$}\label{sec:splitting-for-k}
Recall that by construction $\mfrak$ is a split reductive Lie subalgebra of $\kfrak$ with splitting Cartan subalgebra $\hfrak^\theta$. We aim to extend $\hfrak^\theta$ to a Cartan subalgebra of $\kfrak$ following \cite[Theorems 2.5, 2.7]{Let19}. As in \cite[Section 2.2]{Let19} we write
\begin{align*}
  \Phi_\theta=\{\alpha\in \Phi^+:\theta(\alpha)=-\alpha\}.
\end{align*}
\begin{lemma}\label{lem:talpha=alpha}
    All $\alpha \in \Phi_\theta$ satisfy the relation $\tau(\alpha)=\alpha$.
\end{lemma}
\begin{proof}
   Write $\alpha\in \Phi_\theta$ as $\alpha= \alpha_\bullet+\alpha_\circ$ where $\alpha_\bullet\in \N_0 I_\bullet$ and $\alpha_\circ\in \N_0 I_\circ$. We have
   \begin{align}
       -\alpha_\bullet -\alpha_\circ =-\alpha =\theta(\alpha)=\theta(\alpha_\bullet)+\theta(\alpha_\circ)=\alpha_\bullet-w_\bullet \tau(\alpha_\circ).
   \end{align}
   Hence we get $w_\bullet\tau(\alpha_\circ)-\alpha_\circ=2\alpha_\bullet$ which implies $\tau(\alpha_\circ)=\alpha_\circ$ and then also $\tau(\alpha_\bullet)=\alpha_\bullet$.
\end{proof}
Recall from \cite[Definition 2.1]{Let19} that a subset $\Gamma\subseteq \Phi_\theta$ is called a strongly orthogonal system of positive roots associated to $\theta$ if it has the following property:
\begin{equation}
  (\alpha,\beta)=0 \quad \mbox{and} \quad \alpha+\beta\notin \Phi \qquad \mbox{for all $\alpha,\beta\in \Gamma$ \mbox{with} $\alpha\neq \beta$.}
\end{equation}
In the proof of \cite[Theorem 2.7]{Let19}, Letzter constructs a maximum strongly orthogonal system of positive roots $\Gamma$ associated to $\theta=\theta_{\bullet,\tau}$ for each Satake diagram $(I_\bullet,\tau)$. Here, \textit{maximum} means that 
\begin{align}\label{eq:|Gamma|}
    \rank(\kfrak)=\dim(\hfrak^\theta) + |\Gamma|.
\end{align}
In the following, $\Gamma$ will always denote Letzter's strongly orthogonal system corresponding to $(I_\bullet,\tau)$.
\begin{remark}\label{rem:diag}
  Consider the diagonal case $\gfrak=\gfrak'\oplus\gfrak'$ with $I_\bullet=\emptyset$ and $\tau$ interchanging the two copies of $\gfrak'$. In this case $\Gamma=\emptyset$ and $\hfrak^\theta$ is a splitting Cartan subalgebra for $\kfrak\cong \gfrak'$. 
\end{remark}
Recall Lusztig's canonical Chevalley basis $\{\be^+_\alpha:\alpha\in \Phi\}$ from the previous section, and recall that $\gfrak$ is a split semisimple Lie algebra defined over the field $\K$. 
\begin{proposition}\label{prop:k-K-split}
  If $\theta(\be^+_\alpha)=(-1)^{\hght(\alpha)} \be^+_{-\alpha}$ for all $\alpha\in \Gamma$, then $\kfrak=\gfrak^\theta$ is split over $\K$ with splitting Cartan subalgebra 
  \begin{align}\label{eq:Cartan-t}
    \mathfrak{t}:=\hfrak^\theta \oplus \bigoplus_{\alpha\in \Gamma}\K(\be^+_\alpha + (-1)^{\hght(\alpha)}\be^+_{-\alpha}).
  \end{align}  
\end{proposition}
\begin{proof}
  By relation \eqref{eq:ealpha-sl2} the set $\{\be^+_\alpha, (-1)^{\hght(\alpha)}\be^+_{-\alpha},h_\alpha\}$ is an $\mathfrak{sl}_2(\K)$-triple for any $\alpha\in \Phi$. For any $\mathfrak{sl}_2(\K)$-triple $\{e,f,h\}$ the element $e+f$ is conjugate to $h$ via the automorphism
  \begin{align*}
     e\mapsto \frac{1}{2}(-e+f+h), \quad f\mapsto  \frac{1}{2}(e-f+h), \quad h\mapsto e+f.
  \end{align*}
  Hence the elements 
  \begin{align}\label{eq:Cartan-element}
      \be^+_\alpha + (-1)^{\hght(\alpha)}\be^+_{-\alpha}
  \end{align}
  act on $\gfrak$ diagonalizably over $\K$ by the adjoint action. By assumption, for $\alpha\in \Gamma$, the elements \eqref{eq:Cartan-element} belong to $\kfrak$ and hence also act diagonalizably on $\kfrak$ by the adjoint action. As $\Gamma\subset \Phi_\theta$, the elements \eqref{eq:Cartan-element} for $\alpha\in \Gamma$ commute with $\hfrak_\theta$. Moreover, since $\Gamma$ is a strongly orthogonal system, the elements \eqref{eq:Cartan-element} for $\alpha\in \Gamma$ commute with each other. Hence $\mathfrak{t}$ is abelian. Now \eqref{eq:|Gamma|} implies that $\mathfrak{t}$ is a Cartan subalgebra of $\kfrak$.
\end{proof}
The main relevance of Proposition \ref{prop:k-K-split} for us lies in the following observation.
\begin{proposition}\label{prop:k-split-absolutely-simple}
   Assume that $\kfrak$ is split over $\K$ with splitting Cartan subalgebra $\mathfrak{t}$ given by \eqref{eq:Cartan-t}. For any $\lambda\in X^+$ we have
   \begin{align*}
      L(\lambda)^1 = \bigoplus_i N_i
   \end{align*}
   where $N_i$ are absolutely simple $\kfrak$-modules. In particular, for any simple $\kfrak$-submodule $N\subset L(\lambda)^1$ we have
   \begin{align}
       [L(\lambda)^1|_{\kfrak}:N]=\dim_\K \big(\Hom_\kfrak(L(\lambda)^1,N)\big)=\dim_\K\big(\Int(N,\lambda)\big).
   \end{align}
\end{proposition}
\begin{proof}
   As explained in the proof of Proposition \ref{prop:k-K-split}, the Cartan subalgebra $\mathfrak{t}$ acts diagonally on $L(\lambda)^1$, and hence so does the center $Z(\kfrak)$. Hence, any simple $\kfrak$-submodule  $N\subset L(\lambda)^1$ is an irreducible module over the split semisimple Lie subalgebra $[\kfrak,\kfrak]$ on which the center $Z(\kfrak)$ acts by a character, and therefore absolutely simple. Moreover, as $L(\lambda)^1$ is completely reducible as a $[\kfrak,\kfrak]$-module, $L(\lambda)^1$ is also completely reducible as a $\kfrak$-module. This proves the first statement of the proposition. The second statement follows from the absolute simplicity of $N$ and from Theorem \ref{thm:branchingq=1}.
\end{proof}
\subsection{The choice of $\eta$}
Recall from Section \ref{sec:scaling} that to each Satake diagram $(I_\bullet,\tau)$ we associate an involution $\theta=\Ad(\eta)\circ\Ad(w_\bullet)\circ\tau\circ \omega:\gfrak\to\gfrak$ of the split Lie algebra $\gfrak$ over $\K$. The involution $\theta$ depends on a homomorphism $\eta\in \Hom(Q,\K^\times)$. 
In this section, we show the existence of an $\eta\in \Hom(Q,\K^\times)$ satisfying the conditions \eqref{eq:eta-def} and  
\begin{equation}\label{eq:ChevCartan}
    \theta(\mathbf{e}^+_\alpha)=(-1)^{\mathrm{ht}(\alpha)}\mathbf{e}^+_{-\alpha}\qquad \text{ for all }\alpha\in \Gamma.
\end{equation}
This will allow us to apply Proposition \ref{prop:k-K-split} and hence Proposition \ref{prop:k-split-absolutely-simple}.
\begin{example}\label{ex:rankone}
    For the split rank one Satake diagram $(\emptyset,\mathrm{id})$ we have $\theta=\Ad(\eta)\circ\omega$ 
    and hence Equation \eqref{eq:ealpha-omega} gives
    \[\theta(\mathbf{e}^+_\alpha)=\Ad(\eta)\circ\omega(\mathbf{e}^+_\alpha)=-\eta(\alpha)\mathbf{e}^+_{-\alpha}.\]
    So, Equation \eqref{eq:ChevCartan} requires that $\eta(\alpha)=1$, which is consistent with the conventions in Remark \ref{rem:integralspec}.
\end{example}
For simply laced root systems the following observation, partially made in \cite[below (6.73)]{Knap02}, simplifies some computations.
\begin{lemma}\label{lem:simplylaced}
Assume that $\Phi$ is a simply laced root system. For any $\alpha,\beta\in \Phi$ with $\langle \alpha^\vee,\beta\rangle=0$ we have $\alpha+\beta\notin \Phi$. 
In particular, if $\langle h_i,\beta\rangle=0$ for some $i\in I$, then $\Ad(m_i)(\mathbf{e}^+_{\beta})=\mathbf{e}^+_{\beta}$.
\end{lemma}
\begin{proof}
For the first assertion, suppose by contradiction that $\alpha+\beta\in \Phi$. As $\langle \alpha^\vee,\beta\rangle=0$ we have $(\alpha+\beta,\alpha+\beta)=(\alpha,\alpha)+(\beta,\beta)>(\alpha,\alpha)$, which contradicts the assumption that $\Phi$ is simply laced. For the second assertion, we note that $\langle h_i,\beta\rangle=0$ now implies that $q_{i,\beta}=0$. Hence, Equation \eqref{eq:ealpha-Adm} implies that $\Ad(m_i)(\mathbf{e}^+_{\beta})=\mathbf{e}^+_{\beta}$.
\end{proof}
\begin{proposition}\label{prop:exist-eta}
    There exists a homomorphism $\eta:Q\to \{\pm1\}$ satisfying \eqref{eq:eta-def} for which the associated involution $\theta=\mathrm{Ad}(\eta)\circ \mathrm{Ad}(w_\bullet)\circ\tau\circ\omega:\gfrak\to\gfrak$ satisfies Equation \eqref{eq:ChevCartan}.
\end{proposition}
\begin{proof}
We prove the proposition by case work going through the list of Satake diagrams given in \cite{Araki}. We label the simple roots as in \cite[p.~58]{Hum72}. If necessary, we endow the labels of the Satake diagrams in \cite{Araki} with one or two additional subscripts: the first subscript indicates the rank of $\gfrak$, while the second subscript is the integer $p$ that occurs in the table \cite[p.~32/33]{Araki} and that coincides with the rank of the restricted root system. Recall that $\Gamma\subset \Phi_\theta$ denotes the maximum strongly orthogonal system of positive roots given in the proof of \cite[Theorem 2.7]{Let19}.
Following \cite[{}{2.1}]{Let19}, for $\alpha=\sum_{i\in I}m_i\alpha_i\in \Phi$ we set $\mathrm{Supp}(\alpha)=\{\alpha_i\,:\, m_i\neq0\}$ and for any subset $\Psi\subseteq \{\alpha_i\,:\,i\in I\}$ we write $w(\Psi)_0$ for the longest element in the parabolic subgroup generated by $\langle s_i : \alpha_i\in\Psi\rangle$.
\begin{description}
    \item[Quasi-split types] 
    If $(I_\bullet, \tau)=(\emptyset, \tau)$ is quasi-split then we set 
    $\eta(\alpha)=1$ for all $\alpha\in Q$ and hence $\theta=\tau\circ \omega$. For all $\alpha\in \Phi$, Equations \eqref{eq:ealpha-omega} and \eqref{eq:tau(e+)} imply
    \begin{align}\label{eq:tealph}
        \theta(\be^+_\alpha)=\begin{cases}
            \be^+_{-\tau(\alpha)} & \mbox{in quasi-split type $\mathsf{AIII/IV}_{2n}$,}\\
            -\be^+_{-\tau(\alpha)} & \mbox{in all other quasi-split types.}
        \end{cases}
    \end{align}
    On the other hand, by a case-by-case check, using the description of $\Gamma$ given in the proof of \cite[Theorem 2.7]{Let19}, we have for all $\alpha\in \Gamma$ that 
    \begin{align}\label{eq:-1ht}
        (-1)^{\mathrm{ht}(\alpha)}&=
        \begin{cases}
          1 & \mbox{in quasi-split type $\mathsf{AIII/IV}_{2n}$,}\\
          -1 & \mbox{in all other quasi-split types.}
        \end{cases}   
    \end{align}
    In view of Lemma \ref{lem:talpha=alpha}, Equations \eqref{eq:tealph} and \eqref{eq:-1ht} imply Equation \eqref{eq:ChevCartan} in all quasi-split cases.
    \item[Type $\mathsf{AII}$ $\dynkin A{II}$] Here $\Gamma=\emptyset$, hence we may set $\eta(\alpha_i)=\pm1$ for all $i\in I_\circ$.
    \item[Type $\mathsf{AIII}_{n,p}$ $\dynkin A{IIIa}$] We set $\eta(\alpha_i)=1$ for all $i\in I_\circ \setminus \{p\} $ and  $\eta(\alpha_p)=(-1)^n$. We have $\Gamma=\{\beta_1,\dots, \beta_p\}$ where $\beta_i=\alpha_i+\alpha_{i+1}\dots +\alpha_{n-i+1}$ for $1\leq i \leq p$. 
    By Lemma \ref{lem:simplylaced} we have $\Ad(w_\bullet)(\mathbf{e}_{-\beta_i}^+)=\mathbf{e}_{-\beta_i}^+$. Hence, using Equations  \eqref{eq:ealpha-omega}, \eqref{eq:tau(e+)} and $\eta(\alpha_i)=-1$ for $i\in I_\bullet$, we obtain
    \begin{align*}
    \theta(\mathbf{e}_{\beta_i}^+)=\Ad(\eta)\circ \Ad(w_\bullet) \circ \tau\circ\omega (\mathbf{e}_{\beta_i}^+)=(-1)^{n}\mathbf{e}_{-\beta_i}^+=(-1)^{\mathrm{ht}(\beta_i)}\mathbf{e}_{-\beta_i}^+,
    \end{align*}
     which concludes the case $\mathsf{AIII}_{n,p}$.
    \item[Type $\mathsf{BI}/\mathsf{BII}_{n,p}$ $\dynkin BI$]
    We set $\eta(\alpha_i)=1$ for all $i\in I_\circ\setminus\{p\}$ and $\eta(\alpha_p)=(-1)^{n-p}$.
    First consider the case that $p$ is even. By \cite[Theorem 2.7]{Let19} we have $\Gamma=\{\beta_1,\dots, \beta_p\}$ where $\beta_{2i-1}=\alpha_{2i-1}+2\alpha_{2i}\dots +2\alpha_{n}$, and $\beta_{2i}=\alpha_{2i-1}$ for $1\leq i \leq p/2$. For even $j=2i\le p$, Equations \eqref{eq:omAdw} and \eqref{eq:ealpha-omega} give us
    \begin{align*}
       \theta(\be^+_{\beta_j})=\Ad(w_\bullet)\circ \omega(\be^+_{\alpha_{2i-1}})=-\be^+_{-\beta_j}.
    \end{align*}
    For odd $j=2i-1<p$ set $w_j=w(\mathrm{Supp}(\beta_j)\setminus \{\alpha_j\})_0$. Then we have $\beta_j=w_j \alpha_j$. By Equation \eqref{eq:ealpha-Adm} we have $\pm\mathbf{e}_{\beta_j}^+=\Ad(w_j)(\mathbf{e}_{\alpha_j}^+)$. As $w_j$ and $w_\bullet $ commute in $\mathrm{Br}(W)$ we obtain 
    \begin{align*}
        \Ad(w_\bullet)(\Ad(w_j)(\mathbf{e}_{\alpha_j}^+))=\Ad(w_j)(\mathbf{e}_{\alpha_j}^+).
    \end{align*}
    Hence, Equation \eqref{eq:omAdw} gives us
     \begin{align*}
\theta(\mathbf{e}_{\beta_j}^+)
    &=\Ad(\eta)\circ\Ad(w_\bullet)\circ \omega(\mathbf{e}_{\beta_j}^+)
    =\Ad(\eta)\circ \omega (\mathbf{e}_{\beta_j}^+)
    =\omega(\mathbf{e}_{\beta_j}^+)=-\mathbf{e}_{-\beta_j}^+. 
    \end{align*}
    As $(-1)^{\mathrm{ht}(\beta_j)}=-1$ for all $1\leq j \leq p$ this concludes the case where $p$ is even. Consider the case that $p$ is odd. Here $\beta_p$ is replaced by $\beta_p=\alpha_p+\dots+\alpha_n$. Using \cite[Plate II]{Bour02} we find that $(-1)^{q_{\beta_p,i}}=1$ for all $p+1\leq i \leq n-1$ and $(-1)^{q_{\beta_p,n}}=-1$. Hence, using $s_i\beta_p=\beta_p$ for all $i\in I_\bullet$ and Equation \eqref{eq:ealpha-Adm} we conclude
    \begin{align*}
      \theta(\mathbf{e}^+_{\beta_p})=  \Ad(\eta)\circ\Ad(w_\bullet)\circ \omega(\mathbf{e}^+_{\beta_p})=(-1)^{n-p+1}\mathbf{e}^+_{-\beta_p}=(-1)^{\mathrm{ht}(\beta_p)}\mathbf{e}^+_{-\beta_p}.
    \end{align*}
    \item[Type $\mathsf{CII}_{n,p}$ $\dynkin C{IIa}$, $\dynkin C{IIb}$]
    We set $\eta(\alpha_i)=\pm1$ for all $i\in I_\circ$.
    Let $2\leq 2p\leq n-1$. 
    By \cite[Theorem 2.7]{Let19} we have $\Gamma=\{\beta_1,\dots \beta_p\}$ where $\beta_i=\alpha_{2i-1}+2\alpha_{2i}\dots +2\alpha_{n-1}+\alpha_{n}$, for $1\leq i \leq p$. Let $w_i=w(\mathrm{Supp}(\beta_i)\setminus \{\alpha_{2i-1}\})_0$, then we have $\beta_i=w_i \alpha_{2i-1}$. We note that $\pm\mathbf{e}_{\beta_i}^+=\Ad(w_i)(\mathbf{e}_{\alpha_{2i-1}}^+)$. Moreover, $w_i$ and $s_{2i-1}^{-1}w_\bullet $ commute in $\mathrm{Br}(W)$ so that
    \begin{align*}
    \Ad(w_\bullet)(\Ad(w_i)(\mathbf{e}_{-\alpha_{2i-1}}^+))&=\Ad(s_{2i-1})\Ad(s_{2i-1}^{-1}w_\bullet)(\Ad(w_i)(\mathbf{e}_{\alpha_{2i-1}}^+))\\
    &=\Ad(s_{2i-1})(\Ad(w_i)(\mathbf{e}_{\alpha_{2i-1}}^+)).
    \end{align*}
    Hence, Equation \eqref{eq:omAdw} gives us
    \begin{align*}
\theta(\mathbf{e}_{\beta_i}^+)
    &=\Ad(\eta)\circ\Ad(w_\bullet)\circ \omega(\mathbf{e}_{\beta_i}^+)\\
    &=\Ad(\eta)\circ \omega (\Ad(w_\bullet)(\mathbf{e}_{\beta_i}^+))\\
    &=\Ad(\eta)\circ \omega (\Ad(s_{2i-1})(\mathbf{e}_{\beta_i}^+))\\
    &=-\omega(\mathbf{e}_{\beta_i}^+)=\mathbf{e}_{-\beta_i}^+. 
    \end{align*}
    As $(-1)^{\mathrm{ht}(\beta_i)}=1$ for all $1\leq i \leq p$ this concludes the case that $2\leq 2p\leq n-1$.
    Next, consider $2p=n$. Set $\eta(\alpha_i)=1$ for all $i\in I_\circ\setminus\{n\}$ and $\eta(\alpha_n)=-1$.
  We have $\Gamma=\{\beta_1,\dots ,\beta_p\}$ where $\beta_i=\alpha_{2i-1}+2\alpha_{2i}\dots +2\alpha_{n-1}+\alpha_{n}$, for $1\leq i \leq p-1$ and $\beta_p=\alpha_{n-1}+\alpha_n$. The check for $\beta_i=\alpha_{2i-1}+2\alpha_{2i}\dots+2\alpha_{n-1} +\alpha_{n}$, for $1\leq i \leq p-1$ is the same as before. Using \cite[Plate III]{Bour02}, we see that $(-1)^{p_{\beta_p,n-1}}=-1$. Hence we obtain using Equation \eqref{eq:ealpha-Adm} that
  \begin{align*}
\theta(\mathbf{e}_{\beta_p}^+)=-\Ad(\eta)\circ \Ad(w_\bullet) (\mathbf{e}_{-\beta_p}^+)=\mathbf{e}_{-\beta_p}^+=(-1)^{\mathrm{ht}(\beta_p)}\mathbf{e}_{-\beta_p}^+.
  \end{align*}
  \item[Type $\mathsf{DI}_{n,p}$ $\dynkin D{Ia}$] Set $\eta(\alpha_i)=1$ for all $i\in I_\circ$. 
    We have $\Gamma=\{\beta_1,\dots \beta_{2t}\}$ where $\beta_{2i}=\alpha_{2i-e}$ and $\beta_{2i-1}=\alpha_{2i-e}+2\alpha_{2i-e+1}\dots +2\alpha_{n-2}+\alpha_{n-1}+\alpha_n$, for $1\leq i \leq \lfloor p/2\rfloor=t$, $e=0$ if $p$ is odd and $e=1$ if $p$ is even.
    By Lemma \ref{lem:simplylaced} we have $\Ad(w_\bullet)(\mathbf{e}_{-\beta_i}^+)=\mathbf{e}_{-\beta_i}^+$.
    Therefore, we obtain
    \begin{align*}
    \theta(\mathbf{e}_{\beta_i}^+)=\Ad(\eta)\circ \Ad(w_\bullet)\circ \omega(\mathbf{e}_{\beta_i}^+)=-\mathbf{e}_{-\beta_i}^+.
    \end{align*}
    As $(-1)^{\mathrm{ht}(\beta_i)}=-1$ for all $1\leq i \leq p$, this concludes type $\mathsf{DI}$.
    \item[Type $\mathsf{DIII}_{2p}$ 
    $\dynkin D{IIIa}$] 
    Set $n=2p$, $\eta(\alpha_i)=1$ for all $i\in I_\circ$. We have $\Gamma=\{\beta_1,\dots,\beta_p\}$, where $\beta_{i}=\alpha_{2i-1}+2\alpha_{2i}\dots +2\alpha_{n-2}+\alpha_{n-1}+\alpha_n$ for $1\leq i\leq p-1$ and $\beta_{p}=\alpha_n$. The check for $1\leq i \leq p-1$ is analogous to $\mathsf{DI}_{n,2p}$, and the check for $\beta_p$ follows as $\theta(\mathbf{e}^+_{\alpha_n})=-\mathbf{e}^+_{-\alpha_n}$ and $\mathrm{ht}(\alpha_n)=1$.
    \item[Type $\mathsf{DIII}_{2p+1}$ 
    $\dynkin D{IIIb}$]
    Set $\eta(\alpha_i)=1$ for all $i\in I_\circ\setminus\{n,n-1\}$ and $\eta(\alpha_n)=\pm1$, $\eta(\alpha_{n-1})=\mp1$. We have $\Gamma=\{\beta_1,\dots,\beta_p\}$, where $\beta_{i}=\alpha_{2i-1}+2\alpha_{2i}\dots +2\alpha_{n-2}+\alpha_{n-1}+\alpha_n$ for $1\leq i\leq p-1$, $\beta_{p}=\alpha_{n-2}+\alpha_{n-1}+\alpha_n$. The check for $1\leq i \leq p-1$ is analogous to $\mathsf{DI}_{n,p}$, and the check for $\beta_p$ is analogous to $\mathsf{AIII}_{3,1}$.
    \item[Type $\mathsf{EIII}$, $\mathsf{EIV}$,  $\mathsf{EVI}$, $\mathsf{EVII}$, $\mathsf{EIX}$ $\dynkin E{III}
\dynkin E{IV}
 \dynkin E{VI}
\dynkin E{VII} \dynkin E{IX}$]
    We note that the root system of type $E$ is simply laced. Let $\alpha\in \Gamma$ and $j\in I_\bullet$. We observe that $(-1)^{\mathrm{ht}(\alpha)}=-1$ and furthermore note that $\langle h_j,\alpha\rangle=0$. By Lemma \ref{lem:simplylaced}, it follows that $\Ad(w_\bullet)(\mathbf{e}_\alpha^+)=\mathbf{e}_\alpha^+$. Therefore, we obtain 
\begin{align}\theta(\mathbf{e}_\alpha^+)=\Ad(\eta)\circ \Ad(w_\bullet)\circ\omega(\mathbf{e}_\alpha^+)=-\eta(\alpha)\mathbf{e}_{-\alpha}^+.
    \end{align}
    For type $\mathsf{EIII}$, the choice $\eta(\alpha_1)=\pm1$, $\eta(\alpha_2)=1$ and $\eta(\alpha_6)=\mp1$ ensures that Equation \eqref{eq:ChevCartan} holds. For type $\mathsf{EIV}$, we have $\Gamma=\emptyset$.
    For type $\mathsf{EVI}$, $\mathsf{EVII}$ and $\mathsf{EIX}$ the choice $\eta(\alpha_i)=1$ for all $i\in I_\circ$ ensures that Equation \eqref{eq:ChevCartan} holds. 
    This concludes the remaining exceptional $\mathsf{E}$ cases.
    \item[Type $\mathsf{FII}$ $\dynkin F{II}$] We may take $\eta(\alpha_4)=\pm1$. We have $\Gamma=\{\beta\}$, where \[\beta=\epsilon_1=\varpi_4=\alpha_1+2\alpha_2+3\alpha_3+2\alpha_4.\] 
    Using \cite[Plate VIII]{Bour02}, we conclude that $(-1)^{q_{\beta,i}}=1$ for all $1\leq i \leq 2$ and $(-1)^{q_{\beta,3}}=-1$. As $s_3$ occurs $3$ times in the reduced expression $w_\bullet=s_1s_2s_3s_2s_1s_2s_3s_2s_3$, we have \begin{align*}
        \theta(\mathbf{e}_{\beta}^+)= \Ad(\eta)\circ\Ad(w_\bullet)\circ\omega(\mathbf{e}_{\beta}^+)\stackrel{\eqref{eq:ealpha-Adm}}{=}\mathbf{e}_{-\beta}^+.\end{align*}
        As $(-1)^{\mathrm{ht}(\beta)}=1$ this concludes type $\mathsf{FII}$.\qedhere
\end{description}
\end{proof}
\begin{remark}
Rather than a case-by-case verification, it would be of interest to have a conceptual interpretation of the map $\eta\in \Hom(Q,\K 
^\times)$ from Proposition \ref{prop:exist-eta}, in terms of representation theory or root systems.
\end{remark}
\subsection{Absolute simplicity of integrable $\cB_{\bc,\bs}$-modules}\label{sec:abs-simplicity}
 In the present section, our aim is to discuss absolute simplicity of simple integrable $\cB_{\bc,\bs}$-modules where $\bc\in \cC_\varrho\cap (\Q(q)^\times)^{I_\circ}$ and $\bs\in \cS_{\bc, \varrho}\cap \Q(q)^{I_\circ}$ as in Proposition \ref{prop:semisimplicity}. To achieve absolute simplicity when $\cB_{\bc,\bs}$ is defined over $\Q(q)$, we additionally want to assume that the eigenvalues $\chi_\ell(B_i)$ for $i\in I_1$ given by \eqref{eq:character-def} belong to $\Q(q)$. Hence, throughout this section, we make the following assumption.
\begin{assumption} \label{ass:cs}
   The parameters $\bc\in \cC_\varrho\cap (\Q(q)^\times)^{I_\circ}$ and $\bs\in \cS \cap \Q(q)^{I_\circ}$ have the following properties:
   \begin{enumerate}
       \item $c_i=q_i^{-1}$ for all $i\in I_1$.
       \item If $s_i\neq 0$ for some $i\in I_1$ then there exists \begin{align*}
           u_i\in \left\{\frac{f}{g}: f,g\in \Q[q], g(1)\neq 0 \right\}
       \end{align*}
       such that $u_i(1)=\pm 1$ and $s_i=\frac{u_i-u_i^{-1}}{q_i-q_i^{-1}}$. If $s_i=0$ then we set $u_i=1$.
       \item $c_i(1)=\eta(\alpha_{\tau(i)})$ for all $i\in I_\circ$, with $\eta:Q\to \{\pm1\}$ chosen as in Proposition \ref{prop:exist-eta}.
   \end{enumerate}
\end{assumption}
\begin{remark}
    If $c_i=q_i^{-1}$ for some $i\in I_1$ then by Equation \eqref{eq:character-def} the eigenvalues of $B_i$ on all $L(\lambda)$ for $\lambda\in X^+$ belong to $\Q(q)$ if and only if $s_i^2(q_i-q_i^{-1})^2+4=r_i^2$ for some $r_i\in \Q(q)$. Setting $u_i=(r_i+s_i(q_i-q_i^{-1}))/2$ we obtain $(r_i-s_i(q_i-q_i^{-1}))/2=u_i^{-1}$ and hence
    \begin{align*}
        s_i=\frac{u_i-u_i^{-1}}{q_i-q_i^{-1}}
    \end{align*}
    has the desired form.
    The additional assumption that $u_i(1)=\pm 1$ is needed to form the classical limit $s_i(1)$ in Section \ref{sec:specialization}. Note that Assumption \ref{ass:cs} subsumes Assumptions \ref{ass:ss} and \ref{asum:diagonal2}.
\end{remark}
\begin{remark}
    If Assumption \ref{ass:cs} holds, then Lemma \ref{lem:diagonalizable} implies that for any $i\in I_1$ the generator $B_i$ acts diagonally on the $(n+1)$-dimensional $U_q(\mathfrak{sl}_2)_i$-module $L(n)$ with eigenvalues
    \begin{align}\label{eq:chilBi-2}
        \chi_\ell(B_i)=\frac{q_i^\ell u_i-q_i^{-\ell}u_i^{-1}}{q_i-q_i^{-1}} \qquad \mbox{for $\ell\in \{-n,-n+2,\dots,n-2,n\}$.}
    \end{align}
\end{remark}
We are now ready to formulate our main goal.
\begin{conjecture}\label{conj:absolutely}
    Let $\Fi=\Q(q)$ and suppose that the parameters for $\cB=\cB_{\bc,\bs}$ satisfy Assumption \ref{ass:cs}. Then any simple, integrable $\cB$-module is absolutely simple.
\end{conjecture}
Extending our prior conventions, we write $\cB_{\Fi}$ to indicate that we consider $\cB$ defined over the field $\Fi$. Let $M_{\Fi}\subset L(\lambda)$ be a $\cB_{\Fi}$-submodule. We say that $M_{\Fi}$ is \emph{defined over $\Q(q)$} if there exists a $\cB_{\Q(q)}$-submodule $M_{\Q(q)}\subset L(\lambda)_{\Q(q)}$ such that $M_{\Fi}=\Fi\otimes_{\Q(q)} M_{\Q(q)}$ under the canonical identification $L(\lambda)_{\Fi}\cong \Fi\otimes_{\Q(q)}L(\lambda)_{\Q(q)}$. 
More generally, we say that that an $\Fi$-subspace $M_{\Fi}$ is \emph{defined over $\Q(q)$} if there exists a ${\Q(q)}$-subspace $M_{\Q(q)}\subset L(\lambda)_{\Q(q)}$ such that $M_{\Fi}=\Fi\otimes_{\Q(q)} M_{\Q(q)}$.

The importance of Conjecture \ref{conj:absolutely} for us, besides the fact that it allows us to describe branching coefficients using Proposition \ref{prop:spaceofintertwiner}, lies in the following lemma.
\begin{lemma}\label{lem:definedoverQ}
Assume that Conjecture \ref{conj:absolutely} holds and that the parameters for $\cB=\cB_{\bc,\bs}$ satisfy Assumption \ref{ass:cs}. Then, for each $\lambda\in X^+$ there is exists a decomposition $L(\lambda)_\Fi=\bigoplus_{i=1}^n M_i$ as a semisimple $\cB_\Fi$-module where $ M_i$ is a simple $\cB_{\Fi}$-module defined over $\Q(q)$ for each $1\leq i\leq n$.
\end{lemma}
\begin{proof}
Let $\lambda\in X^+$ and consider the decomposition of $L(\lambda)_{\Q(q)}=\bigoplus_{i=1}^n N_i$ as a semisimple $\cB_{\Q(q)}$-module. By absolute simplicity of integrable $\cB_{\Q(q)}$-modules we have
$L(\lambda)_{\Fi}=\bigoplus_{i=1}^n \Fi\otimes _{\Q(q)}N_i$ where each $\Fi\otimes _{\Q(q)}N_i$ is a simple $\cB_{\Fi}$-module. Setting $M_i=\Fi\otimes_{\Q(q)} N_i$ for each $1\leq i\leq n$ yields the desired decomposition.
\end{proof}
\subsection{Proof of Conjecture \ref{conj:absolutely} in type $\mathsf{AI},\mathsf{AII},\mathsf{DII}$ and quasi split types $\mathsf{AIII/IV}$} \label{sec:abs-simplicity-proof}
In the present section we will establish Conjecture \ref{conj:absolutely} for the example classes discussed in Watanabe's setting of classical weight-modules in \cite{Wat21}. We will hence consider symmetric pairs of types $\mathsf{AI}$, $\mathsf{AII}$ and quasi-split type $\mathsf{AIII/IV}$. Additionally, we will establish Conjecture \ref{conj:absolutely} for symmetric pairs of type $\mathsf{DII}$ following \cite{Kol25}.

Following \cite[Section 3.1]{Wat21}, we define $I_\otimes=\{i\in I:\alpha_i\in \Gamma\}$ where $\Gamma$ denotes Letzter's maximum set of strongly orthogonal roots discussed in Section \ref{sec:splitting-for-k}. Recall the definition of the overalgebra $\scrU\supset \uq$ from Section \ref{sec:U-integrable}. We keep Assumption \ref{ass:cs}, in particular the parameters $s_i$ are given in terms of $u_i$ for all $i\in I_\otimes$. For any $i\in I_\otimes$ let $l_i\in \scrU$ be the operator which acts by multiplication by $q_i^\ell u_i$ on the $B_i$-eigenspace corresponding to the eigenvalue $\chi_\ell(B_i)$ given by \eqref{eq:chilBi-2}. Observe that the operator $\{l_i;n\}_{q_i}\in \scrU$, defined for $i\in I_\otimes$ by 
\begin{align*}
  \{l_i;n\}_{q_i}= q_i^n l_i +q_i^{-n}l_i^{-1},
\end{align*}
is invertible for any $n\in \Z$. Let $\mathscr{B}=\mathscr{B}_{\bc,\bs}\subset \scrU$ be the subalgebra generated by $\cB$ and $l_i^{\pm 1}$, $\{l_i;n\}_{q_i}^{-1}$ for all $i\in I_\otimes$, $n\in \Z$. Any integrable $\cB$-module has a unique $\mathscr{B}$-module structure such that $l_i$ acts by $q_i^\ell u_i$ on the $B_i$-eigenspace corresponding to the eigenvalue $\chi_\ell(B_i)$ for all $\ell\in \Z$.  

In \cite[Sections 4.1-4.4]{Wat21}, Watanabe constructs explicit subsets $\cX, \cW,\cY\subset \mathscr{B}$ for standard symmetric pairs of types $\mathsf{AI}$, $\mathsf{AII}$ and quasi-split $\mathsf{AIII/IV}$. We will restrict ourselves to those types for now.
Watanabe works over the algebraic closure of $\C(q)$, but under Assumption \ref{ass:cs} the sets $\cX, \cW, \cY$ are up to a scalar multiple already contained in $\mathscr{B}$ defined over $\Q(q)$, see Corollary \ref{cor:defQ}. 

To understand Watanabe's construction of the sets $\cX, \cW,\cY\subset \mathscr{B}$ we need to introduce certain automorphisms of $\mathscr{B}$.
Set $I_{\circ,\mathrm{d}}=\{i\in I: \tau(i)\neq i,\,\langle h_i,w_\bullet \alpha_{\tau(i)}\rangle=0\}$. We note that for each $i\in I_{\circ,\mathrm{d}}$ the associated rank one diagram $(I_{\bullet,i},\tau|_{I_{\bullet,i}})$, defined in Section \ref{sec:gen-Satake}, is of diagonal type. 
Assumption \ref{ass:cs} together with Proposition \ref{prop:varrho-invariance} force the parameters $\bc$ to satisfy $c_i=1$ for each $i\in I_{\circ,\mathrm{d}}$. Among the types $\mathsf{AI}$, $\mathsf{AII}$ and quasi-split $\mathsf{AIII/IV}$ considered here, we have $I_{\circ,\mathrm{d}}=\emptyset$ unless $(I_\bullet,\tau)$ is of type $\mathsf{AIII/IV}$.

In the following, we recall certain braid group operators acting on integrable $\cB$-modules, see \cite{wang26}. 
As the construction of $\cW$ in quasi-split type $\mathsf{AIII/IV}$ only involves braid group operators $\bT_i$ with $i\in I_{\circ,\mathrm{d}}$ we restrict to this case.

Following \cite[Section 4]{wang26}, we define for each $i\in I _{\circ,\mathrm{d}}$ and each integrable $\cB_{\Q(q)}$-module $V$ mutually inverse linear operators $\bT_{i}$, $\bT_{i}^{-1}$ by
\begin{align}\label{eq:braidgrp}
\bT_{i}(v)&= (-1)^{\lambda_{i,\tau}/2}q_i^{-\lambda_{i,\tau}/2}\sum_{a-b=\lambda_{i,\tau}}\frac{(-1)^bq_i^{b}}{[a]_i![b]_i!}B_i^{a}B_{\tau(i)}^{b}v\\
\bT_{i}^{-1}(v)&= (-1)^{\lambda_{i,\tau}/2}q_i^{-\lambda_{i,\tau}/2}\sum_{a-b=\lambda_{i,\tau}}\frac{(-1)^bq_i^{-b}}{[a]_i![b]_i!}B_{\tau(i)}^{a}B_{i}^{b}v
\end{align}
for all $v\in V_{\overline{\lambda}}$, where $\lambda_{i,\tau}=\langle h_i-h_{\tau(i)},\overline{\lambda}\rangle$, $\lambda\in X$ and $[n]_i!=[n]_i[n-1]_i\dots [2]_i[1]_i$. 

We note that the operators $\bT_{i}$, $\bT_{i}^{-1}$ are only defined after a field extension to $\Q(\sqrt{-q_i})$.
We consider $V\subset V_{\Q(\sqrt{-q_i})}=V\otimes_{\Q(q)}\Q(\sqrt{-q_i})$ as a $\Q(q)$-subspace. Moreover, we say that an operator $W: V_{\Q(\sqrt{-q_i})}\to V_{\Q(\sqrt{-q_i})}$ is defined over $\Q(q)$ if $W(V)\subset V$. 

The operator $\bT_i$ is compatible with the automorphism $\bT_i:\cB_{\Q(\sqrt{-q_i})}\to \cB_{\Q(\sqrt{-q_i})}$, as defined in \cite[Section 9.4]{Wa23}, in the sense that
\begin{equation}\label{eq:compatible}
\bT_i(x)\bT_i(v)=\bT_i(xv)\qquad \text{for all }x\in\cB_{\Q(\sqrt{-q_i})},v\in V,
\end{equation}
see \cite[Theorem 4.11]{wang26}. 
Recall from Lemma \ref{lem:perfectpairing} that $X_\imath^{\mathrm{TF}}$ denotes the torsion free part $X_\imath$ and recall from Equation \eqref{eq:coarse} the possibly coarser grading
\begin{align}
    V=\bigoplus_{\mu\in X_\imath^{\mathrm{TF}}}V_\mu,\qquad \text{where}\qquad V_{\mu}=\{v\in V: K_hv=q^{\langle h,\mu\rangle}v,\,\,\text{for all }h\in Y^\theta\}.
\end{align}
It follows from \cite[Proposition 2.6(b) and Proposition 2.13]{wang26} that $\bT_{i}(K_h)=K_{s_is_{\tau(i)}h}$ for all $h\in Y^\theta$. Thus, Equation \eqref{eq:compatible} implies that
\begin{align}\label{eq:Titorsion}
    \bT_i: V_\mu\to V_{s_is_{\tau(i)}\mu},\qquad \text{for all }\mu \in X_\imath^{\mathrm{TF}}.
\end{align}
\begin{remark}
Let $V$ be an integrable $\cB$-module , $\lambda\in X$ and write $\overline{\lambda}=\mu+\ba\in X_\imath^{\mathrm{TF}}+\Z_2^{I_1}$. In the previous paragraph, we consider $X_\imath^{\mathrm{TF}}$ instead of $X_\imath$ because the definition of $\bT_i$ on $V_{\overline{\lambda}}$ depends only on $\mu\in X_\imath^{\mathrm{TF}}$. Moreover, the relative braid group action need not respect the $X_\imath$-grading of $V$, in the sense that the inclusion
$
\bT_i(V_{\overline{\lambda}})\subset V_{\overline{s_is_{\tau(i)}\lambda}}
$
does not hold in general. Indeed, $s_is_{\tau(i)}$ acts trivially on the torsion part of $X_\imath$, whereas $\bT_i$ changes the torsion component whenever $\lambda_{i,\tau}\equiv 1\mod 2$.
\end{remark}

One may check that the automorphism $\bT_i:\cB_{\Q(\sqrt{-q_i})}\to \cB_{\Q(\sqrt{-q_i})}$ coincides with the braid group operator constructed in \cite{Kol11} and used in \cite[Section 2.7]{Wat21}. This identification follows by comparing the explicit formulas in \cite[Table 4]{Wa23} with those in \cite[Section 2.7]{Wat21}, after matching the parameter. More precisely, one first specializes the formulas in \cite[Table 4]{Wa23} for the Drinfel'd double to the so called \emph{distinguished parameters} and then transports the resulting automorphisms to the parameters used here by conjugating with an isomorphism of QSP coideal subalgebras, as in \cite[Section 2.5]{Wa23}.
\begin{lemma}\label{lem:qdef}
Let $V$ be an integrable $\cB_{\Q(q)}$-module and let $L:V\to V$ be a linear map with $L(V_{\mu})\subset V_{\mu}$ for all $\mu\in X_\imath^{\mathrm{TF}}$. Then for each $i\in I _{\circ,\mathrm{d}}$ the operator $\bT_i L \bT_i^{-1}$ is defined over $\Q(q)$.
\end{lemma}
\begin{proof}
Recall from Equation \eqref{eq:Titorsion} that
\begin{align*}
    \bT_i: (V_{\mu})_{\Q(\sqrt{-q_i})}\to (V_{s_is_{\tau(i)}\mu})_{\Q(\sqrt{-q_i})},\qquad\qquad \text{for all }i\in I _{\circ,\mathrm{d}},\mu\in X_\imath^{\mathrm{TF}}.
\end{align*} 
Therefore,
it follows from Equation \eqref{eq:braidgrp} that
\begin{equation*}
(-1)^{-(s_is_{\tau(i)}\mu)_{i,\tau}/2}q_i^{-(s_is_{\tau(i)}\mu)_{i,\tau}/2}(-1)^{-\mu_{i,\tau}/2}q_i^{-\mu_{i,\tau}/2}\bT_i L \bT_i^{-1}(v)\in V.
\end{equation*}
Since $(s_is_{\tau(i)}\mu)_{i,\tau}=-\mu_{i,\tau}$, it follows that $\bT_i L \bT_i^{-1}(v)\in V$.
\end{proof}
Let $(I_\bullet, \tau)$ be of quasi-split type $\mathsf{AIII/IV}_n$ and let $n\geq 1$ with $n=2r$ or $n=2r+1$. In \cite[Section 4.4, 4.5]{Wat21} Watanabe defines elements $t_j\in \cW$ for $j=1,\dots, r$ by
\begin{align}\label{def:tj}
t_j=
    \begin{cases}
  \bT_j\dots \bT_{r-1}(B_r)  & \text{if } n=2r+1,\, 1\leq j < r,\\
  B_r&\text{if } n=2r+1,\, j=r, \\
  \bT_j\dots \bT_{r-1}([B_r,B_{r+1}]_q-[K_rK_{r+1}^{-1};0])& \text{if } n=2r,\, 1\leq j < r,\\
  [B_r,B_{r+1}]_q-[K_rK_{r+1}^{-1};0]&\text{if } n=2r,\, j=r.
    \end{cases}
\end{align}
\begin{corollary}\label{cor:defQ1}
 Let $(I_\bullet, \tau)$ be of quasi-split type $\mathsf{AIII/IV}_n$ then $t_j$ for $1\leq j\leq r-1$ is contained in $\mathscr{B}$ defined over $\Q(q)$.
\end{corollary}
\begin{proof}
Consider the case $n=2r+1$ and let $V$ be an integrable $\cB$-module.
As $B_r V_\mu\subset V_\mu$ for all $\mu\in X_\imath^{\mathrm{TF}}$ it follows from Lemma \ref{lem:qdef} that $\bT_{r-1}(B_r)=\bT_{r-1} B_r\bT_{r-1}^{-1}\in \End(V)$ is defined over $\Q(q)$. As this holds for each integrable $\cB$-module $V$ it follows that $\bT_{r-1}(B_r)$ is contained in $\mathscr{B}$ defined over $\Q(q)$. The proof for $t_j$ with $1\leq j <r-1$ follows by iterating this argument, and the proof for $n=2r$ is analogous.
\end{proof}
\begin{corollary}\label{cor:defQ}
 Let $(I_\bullet, \tau)$ be of type $\mathsf{AI}$, $\mathsf{AII}$ or quasi-split $\mathsf{AIII/IV}$.
Then the sets $\cX, \cW, \cY$ are contained in $\mathscr{B}$ defined over $\Q(q)$.
\end{corollary}
\begin{proof}
This is a case-by-case check done using Corollary \ref{cor:defQ1}. To be precise, for type $\mathsf{AI}$ the construction of $\cX, \cW, \cY$ is given in \cite[Sections 4.1-4.2]{Wat21}. We have $\cW\subset\{B_i:i\in I\}$, which is defined over $\Q(q)$. The elements in $\cX,\cY$ are polynomials in terms of $\{B_i,l_i^{\pm}:i\in I\}$ with coefficients in $\Q(q)$ and hence are defined over $\Q(q)$. For type $\mathsf{AII}$ it follows by \cite[Section 4.3]{Wat21} that all elements in $\cX, \cW, \cY$ lie in $\cB_{\Q(q)}$. For quasi split type $\mathsf{AIII}/\mathsf{AIV}$ it follows from Corollary \ref{cor:defQ1} that each element $x\in \mathcal W$ is in $\mathscr B$ defined over $\Q(q)$. All elements in $\cX$, $\cY$ are polynomials in $\{x,B_i: x\in \cW,i\in I\}$ with coefficients in $\Q(q)$ and hence are defined over $\Q(q).$
\end{proof}
Let $r\geq0$, then the quasi-split symmetric pair of type $\mathsf{AIII}_{2r+1}$ allows a nonzero $\bs\in \mathcal \cS$. By \cite[Theorem 7.1]{Kol14} there exists an algebra isomorphism $\varphi_\bs:\cB_\bc\to \cBs$ given by
\begin{align}\label{eq:shift}
B_i\mapsto B_i,\quad F_r+c_r E_rK_r^{-1}\mapsto F_r+c_r E_rK_r^{-1}+s_rK_r^{-1},\qquad K_iK_{\tau(i)}^{-1},\qquad \text{for }i\in I_\circ,
\end{align}
which we use to extend the definition of $\cX, \cW,\cY$ to non-standard quantum symmetric pairs of type $\mathsf{AIII}_{2n+1}$.

Crucially, the action of $\cW$ on integrable $\cB$-modules is diagonalizable.
\begin{proposition}\label{prop:W-diagonal}
 Suppose that Assumption \ref{ass:cs} holds.
 Let $(I_\bullet, \tau)$ be of type $\mathsf{AI}$, $\mathsf{AII}$ or quasi-split $\mathsf{AIII/IV}$ and let $V$ be an integrable $\cB$-module. Then each $x\in \mathcal W$ is diagonalizable on $V$ with eigenvalues in $\Q(q)$.
\end{proposition}
\begin{proof}
\begin{description}
    \item[$\mathsf{AI}$] By \cite[Sections 4.1-4.2]{Wat21} we have $x=B_i$ for some $i\in I_\otimes$. Since $V$ is an integrable $\cB$-module the action of $B_i$ is diagonalizable on $V$, moreover its eigenvalues are in $\Q(q)$ by Equation \eqref{eq:chilBi-2}.
    \item[$\mathsf{AII}$] By \cite[Section 4.3]{Wat21} we have $x=[K_h;0]$ for some $h\in Y^\theta$ and note that $x$ acts diagonally on each $X_\imath$-weight space of $V$ with eigenvalues in $\Q(q)$.
\item[$\mathsf{AIII}_{2r+1}$] By \cite[Section 4.4]{Wat21} we either have $x=[K_h;0]$ for some $h\in Y^\theta$, or $x=t_j$ for some $1\leq j \leq r$. The eigenvalues the semisimple operator $x=[K_h;0]$ lie in $\Q(q)$ by an argument analogous to type $\mathsf{AII}$. 
By Corollary \ref{cor:defQ1} the element $x=t_j$ is defined over $\Q(q)$. Over $\Q(\sqrt{-q})$ we have $x=\bT_{j}\dots \bT_{r-1}(B_r)=\bT_{j}\dots \bT_{r-1} B_r \big(\bT_{j}\dots \bT_{r-1}\big)^{-1}\in \End(V)$. Hence $t_j$ is diagonalizable with the same spectrum as $B_r\in \End(V)$, that lies in $\Q(q)$ by Assumption \eqref{ass:cs} and Equation \eqref{eq:chilBi-2}.
\item[$\mathsf{AIII}_{2r}$/$\mathsf{AIV}_{2}$] By \cite[Section 4.5]{Wat21} we either have $x=[K_iK_{\tau(i)}^{-1};0]$ or $x=t_j$
for some $i\in I$ and $1\leq j \leq r$. Again, the eigenvalues of the semisimple operator $x=[K_iK_{\tau(i)}^{-1};0]$ lie in $\Q(q)$ by an argument analogous to type $\mathsf{AII}$. 
By Corollary \ref{cor:defQ1} the element $x=t_j$ is defined over $\Q(q)$. Over $\Q(\sqrt{-q})$, we have
\begin{align*}
    x&=t_j=\bT_j\dots \bT_{r-1}([B_r,B_{r+1}]_q-[K_rK_{r+1}^{-1};0])\\
    &=(\bT_j\dots \bT_{r-1} )([B_r,B_{r+1}]_q-[K_rK_{r+1}^{-1};0])(\bT_j\dots \bT_{r-1})^{-1}\in \End(V).
\end{align*}
Hence, $t_j$ is diagonalizable over $\Q(\sqrt{-q})$ with spectrum equal to the spectrum of $t_r=[B_r,B_{r+1}]_q-[K_rK_{r+1}^{-1};0]\in \End(V)$.
It follows from \cite[Corollary 3.3]{Ald17} (although they work over $\C$) that $t_r$ and thus $t_j$ acts diagonally on each $X_\imath$-weight space with eigenvalues in $\Q(q)$.\qedhere
\end{description}
\end{proof}
Let $\mathscr{B}^+, \mathscr{B}^0$ and $\mathscr{B}^-$ be the $\Q(q)$-subalgebras of $\mathscr{B}$ generated by $\cX, \cW$ and $\cY$, respectively. The following proposition is proved in \cite[Sections 4.1-4.4]{Wat21} over the field $\overline{\C(q)}$ by application of explicitly given straightening relations. As all coefficients of the straightening relations are contained in $\Q(q)$, the result also holds over the smaller field. 
\begin{proposition}\label{prop:triang-surjective}
    Let $(I_\bullet, \tau)$ be of type $\mathsf{AI}$, $\mathsf{AII}$ or quasi-split $\mathsf{AIII/IV}$, and let $\Fi=\Q(q)$. The multiplication map
    \begin{align*}
        \mathscr{B}^-\otimes \mathscr{B}^0\otimes \mathscr{B}^+\rightarrow \mathscr{B}
    \end{align*}
    is surjective.
\end{proposition}
We keep the restriction to types $\mathsf{AI}$, $\mathsf{AII}$ and quasi-split $\mathsf{AIII/IV}$, and to $\Fi=\Q(q)$. In \cite[Definition 3.1.3]{Wat21} the notion of modules of classical weight is introduced. If Assumption \ref{ass:cs} holds, then all integrable $\cB$-modules are modules of classical weight. In this case, it follows from \cite[Sections 4.1-4.4]{Wat21} and the discussion after \cite[Corollary 3.3.11]{Wat21} that any integrable $\cB$-module $M$ can be uniquely written as $M=\bigoplus_{\mu\in (\tfrak')^\ast} M_\mu$ for some partially ordered abelian group $(\tfrak')^\ast$, such that for all $\mu\in (\tfrak')^\ast$ we have
\begin{align}
    x M_\mu &\subseteq \bigoplus_{\nu >\mu} M_\nu &&\mbox{for all $x\in \cX$,} \nonumber\\
    y M_\mu &\subseteq \bigoplus_{\nu <\mu} M_\nu &&\mbox{for all $y\in \cY$,} \label{eq:weight-shift}\\
    w M_\mu &\subseteq M_\mu &&\mbox{for all $w\in \cW$.}  \nonumber
\end{align}
In view of Proposition \ref{prop:W-diagonal}, we obtain that any finite-dimensional, integrable $\cB$-module $M\neq \{0\}$ contains a nonzero element $m_\mu\in M_\mu$ for some $\mu\in (\tfrak')^\ast$ such that
\begin{align*}
   x m_\mu =0 \quad \mbox{and} \quad wm_\mu\subseteq \Q(q)m_\mu \qquad \mbox{for all $x\in \cX$, $w\in \cW$.}
\end{align*}
By Proposition \ref{prop:triang-surjective} and \eqref{eq:weight-shift} we then know that over $\Q(q)$ any simple integrable $\cB$-module is generated by an (up to a scalar factor) uniquely determined highest weight vector. Hence, we obtain the desired absolute simplicity in the cases discussed in \cite{Wat21}.
\begin{proposition}\label{prop:absimple}
    Suppose that Assumption \ref{ass:cs} holds. Let $(I_\bullet, \tau)$ be of type $\mathsf{AI}$, $\mathsf{AII}$, quasi-split $\mathsf{AIII/IV}$ or $\mathsf{DII}$, and let $\Fi=\Q(q)$. Then any simple integrable $\cB$-module is absolutely simple and hence Conjecture \ref{conj:absolutely} holds in these cases.
\end{proposition}
\begin{proof}
  In types $\mathsf{AI}$, $\mathsf{AII}$ and quasi-split $\mathsf{AIII/IV}$ the claim follows from the discussion preceding the proposition. In type $\mathsf{DII}$ the claim follows from \cite[Theorem 5.22]{Kol25}.
\end{proof}
\begin{remark}
   The representation theory of $\cB$ in general type $\mathsf{AIII/IV}$ has been very recently developed in \cite{HW26}. By \cite[Corollary 4.31]{HW26}, Conjecture \ref{conj:absolutely} also holds in this case. Interestingly, the argument in \cite{HW26} does not rely on the operators \ref{eq:braidgrp} but is based on a rank reduction. As \cite{HW26} appeared while we were in the final stages of completing this manuscript and both approaches may be of interest to the reader, we have not changed the exposition in Section \ref{sec:abs-simplicity-proof}. 
\end{remark}
\section{The specialization of integrable $\cB$-modules} \label{sec:specialization}
We now return to our initial motivation to formulate and describe the classical limit of integrable $\cB_{\bc,\bs}$-modules and to compare branching rules in the classical and quantum case. In the case that Conjecture \ref{conj:absolutely} holds, we obtain an isomorphism between classical and quantum Grothendieck groups, see Theorem \ref{thm:Grothendieck}. The asymptotic stabilities of Sections \ref{sec:stability}, \ref{sec:mult-classical} and the uniqueness of the weight grading of Section \ref{sec:unique-grading} are main ingredients of the proof.
\subsection{Specialization of $\cB_{\bc,\bs}$}
We recall specialization of $\uq$ and its integrable modules following  \cite[Sections 3.3, 3.4]{HK02}. As in Sections \ref{sec:fintype} and \ref{sec:branch}, we assume that the Cartan datum $(I,\cdot)$ is of finite type. Throughout this section, we always consider $\uq$ defined over $\Fi=\K(q)$ where $\K$ denotes a field of characteristic zero. Let 
    \begin{align}\label{eq:AK-def}
    \mathbf{A}_\K=\left\{\frac{f}{g}\,:\, f,g\in \K[q]\,\text{ and }g(1)\neq0\right\}
    \end{align} 
    denote the ring of rational functions regular at $q=1$. When the field of definition is clear from the context, we simply write $\A=\A_\K$. By definition, the $\A$-form $\uq_\A$ of $\uq$ is the  $\mathbf{A}$-subalgebra of $\uq$ generated by $E_i,F_i$ and $\frac{K_h-1}{q-1}$ for all $i\in I$ and $h\in Y$. Consider $\K$ as an $\A$-module via evaluation at $q=1$. The algebra
    \begin{align*}
       \uq_1=\K\ot_\A \uq_\A 
    \end{align*}
    is called the specialization of $\uq$ at $q=1$. Let $\J=(q-1)$ denote the maximal ideal of the local ring $\A$ and note that $\uq_1\cong\uq_\A\big/\J \uq_\A$; see, for example, \cite[Lemma 10.5]{Kol14}. Let $\A^\times$ denote the set of invertible elements in $\A$. As $\A$ is a local ring with maximal ideal $\J$ we can identify $\A^\times$ as the complement of $\J$ in $\A$.
    For any $x\in \uq_\A$ we write $\overline{x}$ to denote its image in $\uq_1$. There exists an isomorphism of algebras $U(\gfrak)\rightarrow \uq_1$ such that
    \begin{align}\label{eq:spec-iso}
        e_i \mapsto \overline{E_i}, \quad  f_i \mapsto \overline{F_i}, \quad 
         h \mapsto \overline{\frac{K_h-1}{q-1}}, \qquad \text{ for all } i\in I, h\in Y, 
    \end{align}
    see \cite[Theorem 3.4.9]{HK02}. For any subspace $W\subseteq \uq$ we define $W_\A=W\cap \uq_\A$ and 
    $$\overline{W}=\K\ot_\A W_\A= W_\A\big/W_\A \cap \J \uq_\A \subseteq \uq_1$$
    and we call $\overline{W}$ the specialization of $W$ at $q=1$. By \cite[Proposition 3.3.3]{HK02} the multiplication map
    \begin{align}\label{eq:UA-triang}
        \uq_\A^- \otimes_\A \uq_\A^0 \otimes_\A \uq^+_\A \rightarrow \uq_\A
    \end{align}
    is an isomorphism of $\A$-modules.

    We are particularly interested in the specialization of $\cB=\cB_{\bc,\bs}$ at $q=1$. A meaningful specialization of $\cB$ requires a suitable choice of parameters $(\bc, \bs)$. Recall the homomorphism $\eta:Q\rightarrow \K^\times$ defined by \eqref{eq:eta-def}.
    \begin{definition}[Specializable]\label{def:specializable}
A tuple of parameters $(\bc,\bs)\in \cC\times \cS$ is called specializable if $c_i,s_i\in \A$ and $c_i\equiv  \eta(\alpha_{\tau(i)}) \mod\J$ for all $i\in I_\circ$.
\end{definition}
    By \cite[Theorem 10.8]{Kol14} we have $\overline{\cBs}\cong U(\mathfrak{k})$ if $(\bc,\bs)$ are specializable parameters.

    In the following, we aim to show that the simple integrable $\cB$-modules are in one-to-one correspondence with the simple $\mathfrak{k}$-modules that occur as submodules of finite-dimensional $\mathfrak{g}$-modules. Our methods rely on specialization, semisimplicity and the bilinear form \eqref{eq:bilinear}. We thus make Assumption \ref{ass:cs} in Section \ref{sec:spec-intmod}. Note that Assumption \ref{ass:cs} implies that the tuple of parameters $(\bc,\bs)$ is specializable.
\subsection{Specialization of simple $\uq$-modules}
    For any $\lambda\in X^+$ we define $L(\lambda)_{\mathbf{A}}=\uq_\A v_\lambda$. The triangular decomposition \eqref{eq:UA-triang} implies that $L(\lambda)_\A=\uq_\A^- v_\lambda$. As $(\uq^-_\A)_\mu=\uq_\A^-\cap \uq^-_\mu$ is a finitely generated $\A$-module for any $\mu\in Q$ it follows that $L(\lambda)_\A$ is a free $\A$-module with
    \begin{align}\label{eq:rankA-dimKq}
      \rank_\A \big(L(\lambda)_\A\big)= \dim_{\K(q)}\big( L(\lambda)\big),
    \end{align}
    see \cite[Proposition 3.3.7]{HK02}.
    Via the isomorphism \eqref{eq:spec-iso} the specialization
    \begin{align*}
      \K\ot_\A L(\lambda)_\A \cong L(\lambda)_\A\big/ \J L(\lambda)_\A
    \end{align*}
    is a left $U(\gfrak)$-module isomorphic to the simple module $L(\lambda)^1$, see \cite[Theorem 3.4.6]{HK02}. For any $v\in L(\lambda)_\A$ we write $\overline{v}$ to denote the image of $v$ in $L(\lambda)^1=\K\otimes_\A L(\lambda)_\A$. For any subspace $M\subseteq L(\lambda)$ we define $M_\A=M\cap L(\lambda)_\A$ and set 
    \begin{align}\label{eq:Mbar}
    \overline{M}=\K\ot_\A M_\A= M_\A\big/M_\A \cap \J L(\lambda)_\A \subseteq L(\lambda)^1.
    \end{align}
    Again, we call $\overline{M}$ the specialization of $M$ at $q=1$. The following proposition summarizes essential properties of $M_\A$ and $\overline{M}$.
\begin{proposition}\label{prop:LM}
  Let $L_\A$ be a finitely-generated, free $\A$-module and set $L_{\K(q)}=\K(q)\otimes_\A L_\A$. Let $M\subseteq L_{\K(q)}$ be a $\K(q)$-subspace and set $M_\A=M\cap L_\A$. Then the following hold:
  \begin{enumerate}
     \item $M_\A$ is a free $\A$-module.
     \item Any $\A$-basis of $M_\A$ is a $\K(q)$-basis of $M$, in particular  $\rank_\A(M_\A)=\dim_{\K(q)}(M)$.
     \item Any $\A$-basis of $M_\A$ gives rise to a $\K$-basis of $\overline{M}=M_\A\big/(M_\A\cap \J L_\A)$.
     \item Assume that $M=\bigoplus_{\gamma\in \Gamma} W_\gamma$ and $\overline{M}=\bigoplus_{\gamma\in \Gamma} V_\gamma$ are graded by an abelian group $\Gamma$. If $\overline{W_\gamma}\subset V_\gamma$ for all $\gamma\in \Gamma$ then $\overline{W_\gamma}=V_\gamma$ for all $\gamma\in \Gamma$.
  \end{enumerate}
\end{proposition}
\begin{proof}
  (i) As $\A$ is Noetherian, the submodule $M_\A$ of $L_\A$ is also finitely generated. Moreover, $M_\A$ is torsion free and $\A$ is a principal ideal domain, hence $M_\A$ is a free $\A$-module.\\
  (ii) Let $M_{\K(q)}$ denote the $\K(q)$-subspace of $M$ generated by $M_\A$. By \cite[Lemma 10.6]{Kol14} the map $\K(q)\otimes_\A M_\A \rightarrow M_{\K(q)}$ is a linear isomorphism of $\K(q)$-vector spaces. As $M_\A$ is a free $\A$-module by (i), any $\A$-basis of $M_\A$ is a $\K(q)$-basis of $M_\K(q)$. We claim that $M_{\K(q)}=M$. Indeed, otherwise we can find $m\in M\setminus M_{\K(q)}$. As $m\in L_{\K(q)}=\K(q)\otimes_\A L_\A$ there exists $a\in \A\setminus\{0\}$ such that $am\in L_\A\cap M=M_\A$. But this is a contradicition to $m\notin M_{\K(q)}$.\\
  (iii) Let $\{f_j:1\le j\le n\}$ be any $\A$-basis of $M_\A$. We claim that $f_j \notin \J L_\A$ for all $j$. Indeed, if $f_j \in \J  L_\A$ for some $j$ then there exists $m \geq 1$ such that $\frac{1}{(1-q)^m}f_j\in L_\A$ and hence $\frac{1}{(1-q)^m}f_j\in M_\A$. This is a contradition to the assumption that $\{f_j: 1\leq j \leq n\}$ is a basis of $M_\A$.
  
  Next, we claim that $\{\overline{f_j} : 1\leq j\leq n\}$ is a $\K$-linearly independent set in $L_\A/\J L_\A$. Indeed, otherwise there exists a linear combination $\sum_{j=1}^{n}a_j f_j\in \J L_\A$ with $a_j\in \A$ and at least one $a_j\notin \J$. Without loss of generality we assume $a_1\notin \J$ and hence $a_1\in \A^\times$. But then $f_1\in \mathrm{span}_\A\{f_j:2\le i\le n\}+\J L_\A$. This means that we can replace the basis element $f_1$ by an element in $\J L_\A$ to obtain a new basis of $M_\A$. This contradicts the fact that $f_j \notin \J L_\A$ for all basis elements.\\
   (iv) By statements (ii) and (iii) we know that $\dim_{\K(q)}(M)=\dim_\K(\overline{M})$ and $\dim_{\K(q)}(W_\gamma)=\dim_\K(\overline{W_\gamma})$ for all $\gamma\in \Gamma$. Hence
  \begin{align}\label{eq:dim-sum}
    \sum_{\gamma\in \Gamma}\dim_\K(\overline{W_\gamma})= \sum_{\gamma\in \Gamma}\dim_{\K(q)}(W_\gamma)=\dim_{\K(q)}(M)=\dim_\K(\overline{M})=\sum_{\gamma\in \Gamma}\dim_\K(V_\gamma).
  \end{align}
  Now assume that $\overline{W_\gamma}\subseteq V_\gamma$ for all $\gamma\in \Gamma$. Then \eqref{eq:dim-sum} implies that $\dim_\K(\overline{W_\gamma})=\dim_\K(V_\gamma)$ and hence $\overline{W_\gamma}=V_\gamma$.
\end{proof}
  For later use we also record the behavior of $L(\lambda)_\A$ under field extension from $\Q(q)$ to $\K(q)$. Recall the definition of $\A_\Q$ and $\A_\K$ from \eqref{eq:AK-def}. Similarly, we write $L(\lambda)_{\Q(q)}$ and $L(\lambda)_{\K(q)}$ to indicate the field over which $L(\lambda)$ is defined.
\begin{lemma}\label{lem:LAK}
  For any $\lambda\in X^+$ the canonical map
  \begin{align*}
     \A_\K \ot_{\A_\Q} L(\lambda)_{\A_\Q} \rightarrow L(\lambda)_{\A_\K}
  \end{align*}
  is an $\A_\K$-linear isomorphism.
\end{lemma}
\begin{proof}
  The Poincar\'e-Birkhoff-Witt Theorem for $\uq^-$ \cite[Theorem 8.24]{Jan96} gives a basis of $\uq_{\A_\K}^-$ which is independent of $\K$. Hence
  \begin{align*}
      \uq_{\A_\K}^- = \A_\K\otimes_{\A_\Q} \uq_{\A_\Q}^-.
  \end{align*}
  As $L(\lambda)_{\K(q)}\cong \K(q)\ot_{\Q(q)} L(\lambda)_{\Q(q)}$ we obtain
  \begin{align*}
    L(\lambda)_{\A_\K}=\uq_{\A_\K}^-v_\lambda=  (\A_\K\ot_{\A_\Q}\uq^-_{\A_\Q})(1\otimes v_\lambda) = \A_\K\ot_{\A_\Q} \uq^-_{\A_\Q}v_\lambda=\A_\K\ot_{\A_\Q} L(\lambda)_{\A_\Q}
  \end{align*}
  which proves the desired formula.  
\end{proof}

\subsection{Decomposing $L(\lambda)_\A$ into $\cB_\A$-modules}
In the present section we show that taking $\A$-forms is compatible with the decomposition of $L(\lambda)$ into irreducible $\cB$-modules.
 Recall the bilinear form $(,): L(\lambda)\otimes L(\lambda)\rightarrow \K(q)$ defined by \eqref{eq:bilinear} for any $\lambda\in X^+$. As preparation we formulate some properties of the restriction of $(,)$ to $L(\lambda)_\A\otimes_\A L(\lambda)_\A$.
\begin{lemma}\label{lem:inA}
For any $\lambda \in X^+$ the following hold:
\begin{enumerate}
  \item If $v,w\in L(\lambda)_\A$ then $(v,w)\in \A$.
  \item If $v,w\in L(\lambda)_\A$ and one of $v,w$ lies in $\J L(\lambda)_\A$ then $(v,w)\in \J$.
  \item If $\K=\Q$ and $v\in L(\lambda)_\A\setminus \J L(\lambda)_\A$ then $(v,v)\in \A^\times$.
\end{enumerate}  
\end{lemma}
\begin{proof}
(i) Write $v=x_1v_\lambda$ and $w=x_2v_\lambda$ for some $x_1,x_2\in \uq_\A$. As the algebra anti-automorphism $\varrho$ defined by \eqref{eq:varrho-def} preserves $\uq_\A$, we have
\[\varrho(x_2)x_1 v_\lambda\in L(\lambda)_\A= \A v_\lambda \oplus \bigoplus_{\mu<\lambda}(L(\lambda)_\mu)_\A.\]
From \eqref{eq:varro-equivariant} and orthogonality of weight spaces it follows that
\[(v,w)=(x_1v_\lambda,x_2v_\lambda)=(\varrho(x_2)x_1 v_\lambda,v_\lambda)\in \A.\]

\noindent (ii) This follows from (i) as the pairing is bilinear and $\J$ is an ideal in $\A$.

\noindent (iii) Assume that $\K=\Q$. By (i) and (ii) the bilinear form \eqref{eq:bilinear} gives rise to a bilinear form
\[S^\lambda: L(\lambda)_\A/ \J L(\lambda)_\A\times L(\lambda)_\A/ \J L(\lambda)_\A\to \Q\]
defined by
\[ S^\lambda(v\mod \J L(\lambda)_\A, w\mod \J L(\lambda)_\A)=(v,w)\mod\J, \qquad \mbox{for all $v,w\in L(\lambda)_\A$}.\]
As $L(\lambda)_\A/ \J L(\lambda)_\A=L(\lambda)^1$ and $\A/\J=\Q$ we obtain a bilinear form $S^\lambda: L(\lambda)^1_\Q\otimes L(\lambda)^1_\Q\rightarrow \Q$ which by construction coincides with the Jantzen-Shapovalov form on $L(\lambda)^1$, and hence is positive definite, see  \cite[Theorem 11.7]{Kac}. Hence, if $v\in L(\lambda)_\A\setminus \J L(\lambda_\A)$ then $(v,v)\notin \J$ and therefore $(v,v)\in \A^\times$.
\end{proof}
With these preparations we are ready to formulate and prove the main result of this section. 
\begin{proposition}\label{prop:linindependent}
Let $\lambda\in X^+$ and let
\begin{align}\label{eq:LM-sum}
  L(\lambda)=\bigoplus_{i=1}^N M_i
\end{align}
be a decomposition of $L(\lambda)$ into a direct sum of 
subspaces which are defined over $\Q(q)$ and orthogonal with respect to the bilinear form \eqref{eq:bilinear}. Let $\pi_{M_i}:L(\lambda)\to M_i$ denote the canonical projection.  Then $\pi_{M_i}(L(\lambda)_\A)=(M_i)_\A$ and
\begin{align} \label{eq:LA=sumMA}
 L(\lambda)_\A=\bigoplus_{i=1}^N (M_i)_\A.
\end{align} 
\end{proposition}
\begin{proof}
We first prove the proposition for $\K=\Q$. We write $\A=\A_\Q$ for now.
By Proposition \ref{prop:LM}.(i) each $(M_i)_\A$ is a finitely generated free $\A$-module. Set $n_i=\rank_\A((M_i)_\A)$ and let $\{f_j^i:1\leq j\leq n_i\}$ be an $\A$-basis of $(M_i)_\A$. By Proposition \ref{prop:LM} we have $n_i=\dim_{\Q(q)}(M_i)$ and $\{\overline{f^i_j}:1\le j\le n_i\}$ is a basis of $\overline{M_i}=(M_i)_\A\big/((M_i)_\A\cap \J L_\A)$ for each $i=1,\dots,N$.

We now apply the Gram-Schmidt procedure with respect to the bilinear form \eqref{eq:bilinear} to turn $\{f^i_1,\dots,f^i_{n_i}\}$ into an orthogonal basis $\{g^i_1,\dots,g^i_{n_i}\}$ of $(M_i)_\A$:
\begin{align}
g^i_1&=f^i_1, &
g^i_2&=f_2^i-\frac{(g^i_1,f_2^i)}{(g^i_1,g^i_1)}g^i_1,&
&\cdots,& 
g^i_{n_i}&=f_{n_i}^i-\sum_{k=1}^{n_i-1}\frac{(g^i_k,f_{n_i}^i)}{(g^i_k,g^i_k)}g^i_{k}. \label{eq:gram}
\end{align}
Note that in each step $\{g^i_1,\dots,g^i_\ell,f^i_{\ell+1},\dots, f^i_{n_i}\}$ is an $\A$-basis of $(M_i)_\A$ and hence $g^i_\ell\notin \J L(\lambda)$. By Lemma \ref{lem:inA}.(iii) this implies that $(g^i_\ell,g^i_\ell)\in \A^\times$ and hence all coefficients in the definition of $g^i_{\ell+1}$ lie in $\A$.

Now define a $\Q(q)$-linear map
\begin{align*}
  \pi_{M_i}: L(\lambda)\rightarrow M_i, \qquad \pi_{M_i}(v)=\sum_{k=1}^{n_i} \frac{(g_k^i,v)}{(g_k^i,g_k^i)} g_k^i
\end{align*}
and note that $\pi_{M_i}(g_k^i)=g_k^i$ for $k=1,\dots,n_i$ while $\pi_{M_i}(v)=0$ for all $v\in M_j$ for $j\neq i$ by orthogonality of the direct sum decomposition \eqref{eq:LM-sum}. Hence $\pi_{M_i}$ is nothing but the canonical projection onto $M_i$. Moreover, as $\{g^i_1,\dots,g^i_{n_i}\}$ is a basis of $(M_i)_{\A}$, Lemma \ref{lem:inA}.(i) implies that $\pi_{M_i}(L(\lambda)_\A)=(M_i)_\A$.

We claim that $\{\overline{g_j^i}:1\leq i \leq N,1\leq j\leq n_i\}$ is a $\Q$-linearly independent set in $L(\lambda)_\A/\J L(\lambda)_\A$. Indeed, if we are given a non-trivial linear relation between the elements of $\{\overline{g_j^i}: 1\le i\le N, 1\le j\le n_i\}$ then we can apply one of the $\pi_{M_i}$ to obtain a non-trivial $\Q$-linear relation between the elements of $\{\overline{g_j^i}:1\leq j\leq n_i\}$ for some $i$. However, we have already shown that this set is $\Q$-linearly independent in $L(\lambda)_\A/\J L(\lambda)_\A$.

Now we see that the set $\{\overline{g^i_j}: 1\le i\le N, 1 \le j\le n_i\}$ is a basis of $L(\lambda)_\A\big/\J L(\lambda)_\A$ because
\begin{align*}
  \dim_\Q\big(L(\lambda)_\A\big/\J L(\lambda)_\A)=\dim_{\Q(q)}(L(\lambda))=\sum_{i=1}^N\dim_{\Q(q)}(M_i)=\sum_{i=1}^N n_i.
\end{align*}
Hence $(\bigoplus_{i=1}^N (M_i)_\A)\big/ (\bigoplus_{i=1}^N (M_i)_\A)\cap \J L(\lambda)_\A = L(\lambda)_\A\big/ \J L(\lambda)_\A$. It then follows that  
$$\bigoplus_{i=1}^N (M_i)_\A + \J L(\lambda)_\A=L(\lambda)_\A.$$
Using Nakayama's lemma \cite[Section 9.3 Theorem 2]{Bour05}, we obtain $L(\lambda)_\A=\bigoplus_{i=1}^N (M_i)_\A$. This concludes the proof of the proposition for $\K=\Q$. 

For a general field $\K$ and irreducible components $M_i=\K(q)\ot_{\Q(q)}(M_i)_{\Q(q)}$ defined over $\Q(q)$, Lemma \ref{lem:LAK} gives us
\begin{align*}
  L(\lambda)_{\A_\K}=\A_\K\ot _{\A_\Q}L(\lambda)_{\A_\Q}=\A_\K\ot _{\A_\Q}\bigoplus_{i=1}^N ((M_i)_{\Q(q)})_{\A_\Q}
  =\bigoplus_{i=1}^N \A_\K\ot _{\A_\Q}((M_i)_{\Q(q)})_{\A_\Q}
\end{align*}
This implies that $(M_i)_{\A_\K} =\A_\K\ot _{\A_\Q}((M_i)_{\Q(q)})_{\A_\Q}$ and hence the desired decomposition also holds in this case.
\end{proof}
Assume that the parameters $(\bc,\bs)\in \mathcal C\times \mathcal S_\bc$ are specializable in the sense of Definition \ref{def:specializable}.
  By \cite[Theorem 10.7 (3)]{Kol14} there exists a subspace $\cB_{\mathcal{J}}\subset \cB$ such that multiplication gives rise to an isomorphism of $\A$-modules
  \begin{align*}
      (\cB_{\mathcal{J}})_\A \otimes_\A \uq^0_\A \otimes_\A \uq^+_\A \cong \uq_\A.
  \end{align*}
  This implies that 
  \begin{align}\label{eq:LA=BAv}
       L(\lambda)_\A={\cB}_\A v_\lambda,
  \end{align}
for specializable parameters $(\bc,\bs)\in \mathcal C\times \mathcal S_\bc$.
\begin{corollary}\label{cor:decompositionq=1}
Assume that the parameters $(\bc,\bs)\in \cC\times \cS_{\bc}$ are specializable.
Let $\lambda\in X^+$ and let
\begin{align*}
  L(\lambda)=\bigoplus_{i=1}^N M_i
\end{align*}
be a decomposition of $L(\lambda)$ into a direct sum of simple $\cB$-submodules which are defined over $\Q(q)$ and orthogonal with respect to the bilinear form \eqref{eq:bilinear}. Let $\pi_{M_i}:L(\lambda)\to M_i$ denote the canonical projection. Then the following three statements hold:
    \begin{enumerate}
        \item 	\label{lem:cyclicAmod} 
           $(M_i)_\A=\pi_{M_i}(L(\lambda)_\A)=\cB_\A\pi_{M_i}(v_\lambda)$;
	\item $L(\lambda)^1=\bigoplus_{i=1}^N \overline{M}_i$;
	\item For each simple $U(\mathfrak{k})$-submodule $N\subset \overline{M}_i$ we have $[L(\lambda)|_\cB: M_i]\leq [L(\lambda)^1|_{U(\mathfrak{k})}: N].$
    \end{enumerate}
\end{corollary}
\begin{proof}
 The first equation in (i) follows from \eqref{eq:LA=sumMA}, and the second equation follows from \eqref{eq:LA=BAv} and the fact that $\pi_{M_i}$ is a $\cB$-linear map. Statement (ii) follows from \eqref{eq:Mbar}, and statement (iii) is a direct consequence of (ii).
\end{proof}

\subsection{Specialization of integrable $\cB$-modules}\label{sec:spec-intmod}
Throughout this section we assume that the parameters $\bc,\bs$ for $\cB=\cB_{\bc, \bs}$ are chosen to satisfy Assumption \ref{ass:cs}.
Recall from Example \ref{eg:U-mod-integrable} that $L(\lambda)$ is an $X_\imath$-weight $\cB$-module for any 
$\lambda\in X^+$. Similarly, $L(\lambda)^1$ is an $X_\imath$-weight $\kfrak$-module. Moreover, as $\overline{L(\lambda)_\mu}=L(\lambda)^1_\mu$ for all $\mu\in X$, we have 
\begin{align}\label{eq:weightspace-specialization}
   \overline{L(\lambda)_\gamma}= L(\lambda)^1_\gamma \qquad \mbox{for all $\gamma\in X_\imath$.}
\end{align}
Now let $V\subseteq L(\lambda)$ be a $\cB$-submodule for some $\lambda\in X^+$. Recall from Proposition \ref{prop:submod} that $V$ is an $X_\imath$-weight submodule of $L(\lambda)$ and hence integrable. As the parameters satisfy $c_i,s_i\in \A$ for all $i\in I_\circ$ we get that $V_\A$ is a $\cB_\A$-module. Moreover, as the parameters are specializable, $\overline{V}\subseteq L(\lambda)^1$ is a $U(\kfrak)$-module. By the classical version of Proposition \ref{prop:submod} the $U(\kfrak)$-module $\overline{V}$ is strongly integrable.

Let $\uq_\bullet\subset \uq$ be the subalgebra generated by $F_i, E_i, K_{\pm h_i}$ for all $i\in I_\bullet$. We note that
\begin{align*}
  \overline{\uq_\bullet} = U([\mfrak,\mfrak])=\langle e_i, f_i, h_i^{\pm} : i\in I_\bullet \rangle \subset U(\gfrak).
\end{align*}
For any subspace $V\subseteq L(\lambda)$ we define
\begin{align*}
  \hw(V)=\{v\in V: E_iv=0 \, \text{ for all }\, i\in I_\bullet\}.
\end{align*}
\begin{lemma}\label{lem:IntBarInt}
Assume that Assumption \ref{ass:cs} holds.
  Let $\lambda, \mu\in X^+$, let $V\subseteq L(\mu)$ be a $\cB$-submodule and let $\gamma\in X_\imath$. The following hold:
  \begin{enumerate}
    \item $\overline{V_\gamma}=\overline{V}_\gamma$.
    \item $\overline{\hw(V)} = \overline{V}^{\mathfrak{m}^+}$.
    \item If $q_{\lambda,i}(B_i)V_{\overline{\lambda}}=\{0\}$ for all $i\in I_\circ$ then $\overline{\mathrm{Int}(V,\lambda)}=\mathrm{Int}(\overline{V},\lambda)$.
  \end{enumerate}
\end{lemma}
\begin{proof}
  (i) By Proposition \ref{prop:weightsubmodule} and its classical analog we have the $X_\imath$-weight decompositions $V=\bigoplus_{\gamma\in X_\imath} V_\gamma$ and  $\overline{V}=\bigoplus_{\gamma\in X_\imath} \overline{V}_\gamma$. Moreover, Equation \eqref{eq:weightspace-specialization} implies that
  \begin{align*}
    \overline{V_\gamma}\subseteq \overline{V}\cap \overline{L(\lambda)_\gamma} = \overline{V}\cap L(\lambda)^1_\gamma=\overline{V}_\gamma
  \end{align*}
  Hence, Proposition \ref{prop:LM}.(iv) implies that $\overline{V_\gamma}=\overline{V}_\gamma$ for all $\gamma\in X_\imath$.\\
  (ii) We may assume that $I_\bullet \neq \emptyset$. As $V$ is a finite-dimensional $\uq_\bullet$-module, it is a semisimple $\uq_\bullet$-module. Similarly, $\overline{V}$ is a semisimple $U([\mfrak,\mfrak])$-module. Moreover, by statement (i) the dimensions of $X_\bullet$-weight spaces in $V$ and in $\overline{V}$ coincide. Hence, the multiplicities of simple $\uq_\bullet$-modules in $V$ coincide with the multiplicities of the corresponding simple $U([\mfrak,\mfrak])$-modules in $\overline{V}$. Hence $\dim_{\K(q)}(\hw(V))=\dim_\K(\overline{V}^{\mfrak^+})$. Moreover, $\overline{\hw(V)}\subseteq \overline{V}^{\mfrak^+}$ by definition of the $\gfrak$-action on $\overline{L(\lambda)}$. On the other hand, Proposition \ref{prop:LM} gives us
  $\dim_{\K(q)}(\hw(V))=\dim_\K(\overline{\hw(V)})$ and hence we must have $\overline{\hw(V)}=\overline{V}^{\mfrak^+}$.\\
  (iii) If $q_{\lambda,i}(B_i)V_{\overline{\lambda}}=\{0\}$ for all $i\in I_\circ$ then
  \begin{align}\label{eq:IntHW}
    \mathrm{Int}(V,\lambda) = \hw(V,\overline{\lambda})=\hw(V)\cap V_{\overline{\lambda}}.
  \end{align}
  By \eqref{eq:projection-def}, for all $i\in I_1$ and $l\in \N$ we have $\overline{P_{i,l}}=b_i^2-l^2$ and $\overline{P_{i,0}}=b_i$. Hence, statement (i) implies that
  \begin{align*}
     \overline{q}_{\lambda,i}(b_i) \overline{V}_{\overline{\lambda}} =   \overline{q_{\lambda,i}(B_i)} \, \overline{V_{\overline{\lambda}}}=\{0\} \qquad \text{for all } i\in I_\circ
  \end{align*}
  and hence
  \begin{align}\label{eq:IntVm}
     \mathrm{Int}(\overline{V},\lambda)=\overline{V}^{\mathfrak{m}^+} \cap \overline{V}_{\overline{\lambda}}.
  \end{align}
  As $\hw(V)=\bigoplus_{\gamma\in X_\imath}\hw(V,\gamma)$ and $\overline{V}^{\mfrak^+}=\bigoplus_{\gamma\in X_\imath}\overline{V}^{\mfrak^+}\cap V_\gamma$, Proposition \ref{prop:LM}.(iv) implies that $\overline{\hw(V,\overline{\lambda})}=\overline{V}^{\mfrak^+}\cap V_{\overline{\lambda}}$. In view of Equation \eqref{eq:IntHW} and \eqref{eq:IntVm} we obtain the desired relation.
\end{proof}
We are now ready to investigate the behavior of the multiplicities of simple $\cB$-submodules of $L(\lambda)$ under specialization. Recall from Theorem \ref{thm:stability} that for any simple integrable $\cB$-module $V$ there exists $\lambda\in X^+$ such that $[L(\lambda)|_{\cB}:V]\neq 0$. Moreover, by the proof of Theorem \ref{thm:asymtotic}.(iii), we can choose this $\lambda$ such that $q_{\lambda,i}(B_i)V_{\overline{\lambda}}=\{0\}$ for all $i\in I_\circ$.

Throughout the remaining results, we will assume that Conjecture \ref{conj:absolutely} holds and that the parameters satisfy Assumption \ref{ass:cs}. By Lemma \ref{lem:definedoverQ}, this implies that any simple integrable $\cB$-module is defined over $\Q(q)$ and therefore allows us to apply Proposition \ref{prop:linindependent} and Corollary \ref{cor:decompositionq=1}.
 \begin{lemma}\label{lem:simplemod}
     Assume that Conjecture \ref{conj:absolutely} holds and that the parameters $\bc,\bs$ for $\cB=\cB_{\bc, \bs}$ are chosen to satisfy Assumption \ref{ass:cs}.
     Let $V\subset L(\lambda)$ be a simple $\cB$-submodule for some $\lambda\in X^+$ with $q_{\lambda,i}(B_i)V_{\overline{\lambda}}=\{0\}$ for all $i\in I_\circ$. Then $\overline{V}$ is a simple $U(\mathfrak{k})$-module and 
     $[L(\lambda)|_\cB:V]=[L(\lambda)^1|_{U(\mathfrak{k})}:\overline{V}].$
 \end{lemma}%
\begin{proof}
Fix a simple $U(\mathfrak{k})$-module $N\subset \overline{V}$. Then we have $\mathrm{Int}(N,\lambda)\subset \mathrm{Int}(\overline{V},\lambda)$ and Corollary \ref{cor:decompositionq=1}.(iii) gives us $[L(\lambda)^1|_{U(\mathfrak{k})}:N]\geq [L(\lambda)|_\cB:V]$. By Theorem \ref{thm:uniquegrading} and Lemma \ref{lem:IntBarInt}.(iii) we hence obtain
\begin{align}
    [L(\lambda)|_\cB:V] &= \dim_{\K(q)} \big(\mathrm{Int}(V,\lambda)\big) 
     =\dim_\K\big(\mathrm{Int}(\overline{V},\lambda) \big) \nonumber\\
     &\ge \dim_\K\big(\mathrm{Int}(N,\lambda)\big) 
     = [L(\lambda)^1|_{U(\mathfrak{k})}:N]
     \ge [L(\lambda)|_\cB:V]. \label{eq:multiplicity-sandwich}
\end{align}
It follows that all inequalities in \eqref{eq:multiplicity-sandwich} are equalities and hence $\mathrm{Int}(N,\lambda)=\mathrm{Int}(\overline{V},\lambda)$. This implies in particular $N=\overline{V}$ and hence $\overline{V}$ is a simple $U(\mathfrak{k})$-module. Moreover, the equalities \eqref{eq:multiplicity-sandwich} give us $[L(\lambda)|_\cB:V]=[L(\lambda)^1|_{U(\mathfrak{k})}:\overline{V}].$
\end{proof}
Let $V$ be a simple integrable $\cB$-module and let $\phi:V\to L(\mu)$ be a nonzero homomorphism of $\cB$-modules for some $\mu\in X^+$. Then we set $V^\phi_\A=\phi^{-1}\big(L(\mu)_\A\cap \phi(V)\big)$ and define
\begin{align}\label{eq:oVphi-def}
  \overline{V^\phi}:= V^\phi_\A/ \J V^\phi_\A.
\end{align}  
By construction, $\overline{V^\phi}$ is a $U(\mathfrak{k})$-module with action defined by
\[\overline{x}\, \overline{v}:=\overline{xv},\qquad\qquad x\in \cB_\A, v\in V_\A^\phi.\]
We now employ Lemma \ref{lem:simplemod} to show that $\overline{V^\phi}$ is simple and independent of the choices of $\mu$ and the embedding $\phi$.
\begin{theorem}\label{thm:mainthm}
    Assume that Conjecture \ref{conj:absolutely} holds and that the parameters $\bc,\bs$ for $\cB=\cB_{\bc, \bs}$ are chosen to satisfy Assumption \ref{ass:cs}.
	Let $V$ be simple integrable $\cB$-module and let $\phi: V\to L(\mu)$ be an embedding for some $\mu\in X^+$. Then the following two statements hold:
		\begin{enumerate}
			\item The $U(\mathfrak{k})$-module $\overline{V^\phi}$ is simple.
			\item The $U(\mathfrak{k})$-module $\overline{V^\phi}$ is up to isomorphism independent of the embedding $\phi$.
		\end{enumerate}
\end{theorem}
\begin{proof}
Let $\lambda\in X^+$ be as in Lemma \ref{lem:simplemod} and consider an embedding $\psi: V\to L(\lambda)$. Recall from Corollary \ref{cor:decompositionq=1} $(i)$
 that there exists $v\in V_\A^\psi$ that generates $V_\A^\psi$ as a $\cB_\A$-module. Consider a $\cB$-module isomorphism $\xi: V\to V$ so that $\xi(v)\in V^\phi_\A$ and $\xi(v)\notin \J V^\phi_\A$. This assures that $\xi$ descends to a nonzero $U(\mathfrak{k})$-module homomorphism $\overline{\xi}: \overline{V^\psi}\to \overline{V^\phi}$. 
Recall from Lemma \ref{lem:simplemod} that $\overline{V^\psi}$ is a simple $U(\mathfrak{k})$-module. By Proposition \ref{prop:LM} we know that 
\begin{align*}
    \dim_\K \big(\overline{V^\psi}\big)=\dim_{\K(q)}(V)=\dim_\K \big(\overline{V^\phi}\big).
\end{align*}
As $\overline{V^\psi}$ is simple it follows that $\overline{\xi}$ is an isomorphism of $U(\mathfrak{k})$-modules. This shows that $U(\mathfrak{k})$-module $\overline{V^\phi}$ is simple and $\overline{V^\phi}$ is up to isomorphism independent of the embedding $\phi$.
\end{proof}
Let $V$ be a simple integrable $\cB$-module. By Theorem \ref{thm:stability} there exists a nonzero embedding $\phi:V\to L(\mu)$ for some $\mu\in X^+$. By Theorem \ref{thm:mainthm} the $U(\kfrak)$-module $\overline{V^\phi}$ defined by \eqref{eq:oVphi-def} is independent of the embedding up to isomorphism. Therefore, from now on, we drop the superscript $\phi$ from the notation and write $\overline{V}$ to denote the $U(\kfrak)$-module defined by \eqref{eq:oVphi-def}. We refer to $\overline{V}$ as the specialization of the simple $\cB$-module $V$. More generally, consider any integrable $\cB$-module $W$. By Theorem \ref{thm:semisimple} we know that $W$ is a semisimple $\cB$-module. Using a decomposition $W=\oplus_i W_i$ into simple $\cB$-modules, we define the specialization of $W$ to be the $\mathfrak{k}$-module $\overline{W}=\oplus_i \overline{W_i}$.
\begin{proposition}\label{prop:brancq=1}
Assume that Conjecture \ref{conj:absolutely} holds and that the parameters $\bc,\bs$ for $\cB=\cB_{\bc, \bs}$ are chosen to satisfy Assumption \ref{ass:cs}.
Let $\mu\in X^+$ and let $V$ be a simple integrable $\cB$-module. Then we have $[L(\mu)|_\cB:V]=[L(\mu)^1|_{U(\mathfrak{k})}:\overline{V}].$
\end{proposition}
\begin{proof}
It follows from Corollary \ref{cor:decompositionq=1} and Theorem \ref{thm:mainthm} that 
\begin{align}\label{eq:estVVbar}
  [L(\mu)|_\cB:V]\leq [L(\mu)^1|_{U(\mathfrak{k})}:\overline{V}].
\end{align}
Indeed, if $[L(\mu)|_\cB:V]=0$ then there is nothing to show, and otherwise we may assume that $V\subset L(\mu)$ is defined over $\Q(q)$ which allows us to apply Corollary \ref{cor:decompositionq=1}.(iii). Suppose that the inequality \eqref{eq:estVVbar} is strict. Then there exists a simple integrable $\cB$-module $W\subset L(\mu)$ such that 
$V\not\cong W$ and $\overline{V}\cong \overline{W}$.
We claim that there exists $\lambda\in X^+$ such that $V$ and $W$ are both submodules of $L(\lambda)$ and $q_{\lambda_i}(B_i)V_{\overline{\lambda}}=\{0\}=q_{\lambda_i}(B_i)W_{\overline{\lambda}}$ for all $i\in I_\circ$. Indeed, by Lemma \ref{lem:IntBarInt}.(i) and the assumption $\overline{V}\cong\overline{W}$ we have $\dim_{\K(q)}(V_\gamma)=\dim_{\K(q)}(W_\gamma)$ for all $\gamma \in X_\imath$. Hence, there exists $\gamma\in X_\imath^{\bullet,+}$ maximal with respect to the dominance order on $X$ with respect to $I_\bullet$ such that $V_\gamma\neq\{0\}\neq W_\gamma$. By surjectivity of the map \eqref{eq:Xi-lift} we can find $\lambda\in X^+$ such that $\overline{\lambda}=\gamma$. Replacing $\lambda$ by $\lambda+\mu$ for a sufficiently large $\mu\in \breve{X}^+$, we may assume that 
\begin{align}\label{eq:qVqW}
  q_{\lambda_i}(B_i)V_{\overline{\lambda}}=\{0\}=q_{\lambda_i}(B_i)W_{\overline{\lambda}} \qquad \mbox{for all $i\in I_\circ$,} 
\end{align}  
  see Corollary \ref{cor:description}. Hence, we have found $\lambda\in X^+$ such that $\mathrm{Int}(V,\lambda)\neq \{0\}\neq \mathrm{Int}(W,\lambda)$. By Proposition \ref{prop:spaceofintertwiner} this implies that $V$ and $W$ are $\cB$-submodules of $L(\lambda)$. Using the relation \eqref{eq:qVqW}, Lemma \ref{lem:simplemod} and $\overline{V}\cong \overline{W}$, we obtain
  \begin{align*}
    0\neq[L(\lambda)|_\cB:V] = [L(\lambda)^1|_{U(\mathfrak{k})}:\overline{V}]
=[L(\lambda)^1|_{U(\mathfrak{k})}:\overline{W}]
=[L(\lambda)|_\cB:W].
\end{align*}
contradicting the assumption $V\not\cong W$.
\end{proof}
 Recall the category of integrable $\cB$-modules $\mathcal O_{\mathrm{int}}^\cB$ introduced at the end of Section \ref{sec:fintype}. Let $\mathcal{O}_{\mathrm{int},\mathfrak{k}}$ denote the category of $\mathfrak{k}$-submodules of integrable $\mathfrak{g}$-modules.
By Proposition \ref{prop:k-split-absolutely-simple}, any $\mathfrak{k}$-module in $\mathcal{O}_{\mathrm{int},\mathfrak{k}}$ is a direct sum of absolutely simple $\mathfrak{k}$-modules. We write $K_0(\mathcal{O}_{\mathrm{int}}^\cB)$ and $K_0(\mathcal O_{\mathrm{int},\mathfrak{k}})$ for the associated Grothendieck groups.
\begin{theorem}\label{thm:Grothendieck}
Assume that Conjecture \ref{conj:absolutely} holds and that the parameters $\bc,\bs$ for $\cB=\cB_{\bc, \bs}$ are chosen to satisfy Assumption \ref{ass:cs}.
Then the map 
\begin{align*}
\Psi: K_0( \mathcal O_{\mathrm{int}}^\cB)\to K_0(\mathcal O_{\mathrm{int},\mathfrak{k}}),\qquad[V]\mapsto [\overline{V}]
\end{align*}
defines an isomorphism abelian groups.
\end{theorem}
\begin{proof}
Theorem \ref{thm:quant-equivalence} implies that $K_0(\mathcal O_{\mathrm{int}}^\cB)$ is the free abelian group generated by the isomorphism classes of simple $\cB$-submodules that occur in the restrictions of integrable highest weight $\uq$-modules $L(\lambda)$ for $\lambda\in X^+$. Theorem \ref{thm:mainthm}.(ii) implies that the map $\Psi$ is well-defined.
Corollary \ref{cor:decompositionq=1}.(ii) and Theorem \ref{thm:mainthm}.(i) imply that the homomorphism $\Psi$ is surjective. Finally, the map $\Psi$ is also injective by Proposition \ref{prop:brancq=1}.
\end{proof}

   \printbibliography
       \Addresses

\end{document}